\documentclass[11pt,reqno]{amsart}
\usepackage[T1]{fontenc}
\usepackage{lmodern}
\usepackage{amsmath,amssymb,mathtools}
\usepackage{graphicx}
\usepackage{microtype}
\usepackage{geometry}
\usepackage{booktabs,tabularx}
\usepackage{xcolor}
\usepackage{hyperref}
\hypersetup{colorlinks=true,linkcolor=blue!50!black,citecolor=blue!50!black,urlcolor=blue!50!black}
\newtheorem{theorem}{Theorem}[section]
\newtheorem{proposition}[theorem]{Proposition}
\newtheorem{lemma}[theorem]{Lemma}
\newtheorem{corollary}[theorem]{Corollary}
\theoremstyle{definition}

\theoremstyle{remark}

\newcommand{\R}{\mathbb R}
\newcommand{\Sph}{\mathbb S^2}
\newcommand{\E}{\mathcal E}
\newcommand{\X}{\mathcal X}
\newcommand{\Y}{\mathcal Y}

\newcommand{\dd}{\,\mathrm d}
\newcommand{\ip}[2]{\langle #1,#2\rangle}
\newcommand{\norm}[1]{\left\|#1\right\|}
\newcommand{\id}{\operatorname{Id}}
\newcommand{\Tr}{\operatorname{Tr}}
\newcommand{\diver}{\operatorname{div}}

\newcommand{\diag}{\operatorname{diag}}

\newcommand{\eps}{\varepsilon}
\allowdisplaybreaks[2]
\usepackage{booktabs}

\usepackage{color}

\usepackage{hyperref}

\newcommand{\N}{{\mathbb N}}

\usepackage{tikz}

\title{A smooth Jordan curve spanning infinitely many embedded minimal surfaces}
\author{J\"urgen Jost}
\begin{document}

\begin{abstract}
  It is an old problem in the theory of minimal surfaces in $\R^3$ whether Jordan curves can bound infinitely many minimal surfaces. Examples have been constructed of single Jordan curves that are smooth except at one point, and of configurations of several smooth Jordan curves that bound infinitely many embedded  minimal surfaces. The first class of examples of such single Jordan curves depended on the bridge principle, while the examples for several Jordan curves used symmetries of the boundary configuration not shared by minimal surfaces with that boundary. Also, a recent example of Luo and Wan constructs a smooth Jordan curve bounding infinitely many minimal disks that have a branch point at the boundary. \\
We construct a smooth Jordan curve in Euclidean three-space bounding infinitely many compact \emph{embedded} minimal surfaces of unbounded genus. We start with an example with several smooth Jordan curves and connect them by bridges to obtain a single smooth Jordan curve. Since this necessarily destroys the symmetries on which the original examples depended, the construction then requires very delicate glueing arguments that use some sophisticated techniques developed by White and Kapouleas. 
\end{abstract}
\maketitle
\tableofcontents

\section{Introduction}
A famous problem in the theory of minimal surfaces asks: \emph{Can a smooth closed Jordan curve in $\R^3$ span infinitely many embedded minimal surfaces?} Prior to the current contribution, several relaxed versions of this problem had been solved.
In some cases, continuous families of minimal surfaces were produced, and in other cases infinite discrete families.

\subsection{Discrete families of minimal surfaces spanning a single Jordan curve that is smooth except at one point}

Such an idea was first proposed by Richard Courant \cite{Courant37,Courant50} and Paul L\'evy \cite{Levy47,Levy48}. The idea is to start with a smooth closed Jordan curve spanning more than one minimizing, stable  minimal surface (and then, by the mountainpass theorem, there also has to exist an unstable minimal surface with that boundary, \cite{Shiffman39,Courant41}). One then connects two such Jordan curves by a sufficiently small bridge, so that a single Jordan curve is formed. The bridge can connect the original curves in such a way that this Jordan curve is smooth. This then bounds configurations of minimal surfaces that are close to combinations of the original ones. Thus, we obtain at least four stable minimal surfaces. Iterate the construction, but let the Jordan curves successively shrink by a factor of $\frac{1}{2}$ at each step. Then in the limit we get a single closed Jordan curve that is smooth except at one singular point, and that Jordan curve then spans infinitely many stable minimal surfaces.
This is the idea, and here are some more details: The bridge principle says that two minimal surfaces can be joined along a thin strip, changing each of them only slightly.

Let $\Gamma_1,\Gamma_2\in\R^3$ be disjoint Jordan curves bounding disk-type minimal surfaces $\Sigma_1,\Sigma_2$. 
Let $\alpha$ be an embedded arc from a point of $\Gamma_1$  to a point of $\Gamma_2$, otherwise disjoint from both curves. It should not leave $\Gamma_1$ in a direction that folds back onto $\Sigma_i$.
Let $P_\epsilon$ be a strip of width $\epsilon$ around $\alpha$, meeting $\Gamma_1 \cup \Gamma_2$  exactly in its two short ends.
Let $\Gamma_\epsilon$ be the Jordan curve obtained from $\Gamma_1 \cup \Gamma_2$  by deleting those short ends and adding the two long sides of $P_\epsilon$.
The heuristic form (Courant, L\'evy) then says that 

for all sufficiently small $\epsilon$, $\Gamma_\epsilon$ bounds a disk-type minimal surface $\Sigma_\epsilon$ close to $\Sigma_1 \cup P_\epsilon \cup \Sigma_2$. As  $\epsilon\to 0$, $\Sigma_\epsilon$ converges to $\Sigma_1 \cup \alpha \cup \Sigma_2$, and $\mathrm{Area}\Sigma_\epsilon \to  \mathrm{Area}\Sigma_1 + \mathrm{Area}\Sigma_2$. Without further hypotheses, however, this is not a theorem.

A  rigorous form is as follows:
Suppose $\Sigma_1$ and $\Sigma_2$  are smooth up to the boundary and strictly stable, meaning the second variation of area is positive definite for normal variations vanishing on the boundary. Then, for suitable arbitrarily thin strips along $\alpha$ (with rounded corners),  $\Gamma_\epsilon$ bounds a strictly stable minimal disk  $\Sigma_\epsilon$  with the properties above.

The idea is that strict stability makes each $\Sigma_i$ an isolated local minimum of area. A thin strip adds area of order $\epsilon$, so minimizing area near  $\Sigma_1 \cup P_\epsilon \cup \Sigma_2$  gives a surface that stays close to it.
Such a  bridge principle was proved in \cite{Meeks/Yau82b}. A general form of the bridge principle that rigorously supports the constructions of L\'evy and Courant and others was provided by Brian White (see \cite{White94a,White94b}, where also  references to other versions of the bridge theorem are provided). The detailed technical results will also be decisive for our applications below. 

The bridge theorem  then  gives the example: 
Take a smooth Jordan curve $\Gamma$ bounding two different strictly stable minimal disks, $G_1$ and $G_2$.
Take scaled copies $\Gamma_n$ of $\Gamma$, with sizes $2_n$, shrinking to a point $p$.
Join $\Gamma_n$ to $\Gamma_{n+1}$ by a strip. At each stage only finitely many surfaces have been built, so one strip can be chosen thin enough for all of them. Choose the widths so that the total error stays small.
The limit curve is rectifiable and smooth except at $p$. For each sequence in $\{G_1,G_2\}^\N$, it bounds a minimal disk close to the chosen surface in every link. This gives $2^{\aleph_0}$ different minimal disks.\\

Importantly, the bridge principle of White \cite{White94a,White94b} also works for unstable minimal surfaces. Essentially, it says, according to  White: Let $S$ be a two dimensional minimal surface in $\R^N$ (here, we are interested in  the case $N=3$), and let $p\subset \R^N$ be  a thin
curved rectangle whose two short sides lie along $\partial S$, the
angle between $P$  and $S$ being strictly between 0 and $2\pi$  and that is otherwise disjoint
from $S$. Then it
should  be possible to deform $S\cup P$ to obtain  a minimal surface
with boundary $\partial(S\cup P)$. In \cite{White94a}, this is established for strictly stable minimal surfaces, and in \cite{White94b} extended to unstable minimal surfaces of nullity 0; the latter condition is shown by examples to be necessary. \\

\begin{figure}[ht]
  \centering
  \setlength{\tabcolsep}{2pt}
  \begin{tabular}{ccc}
    \includegraphics[width=.31\linewidth]{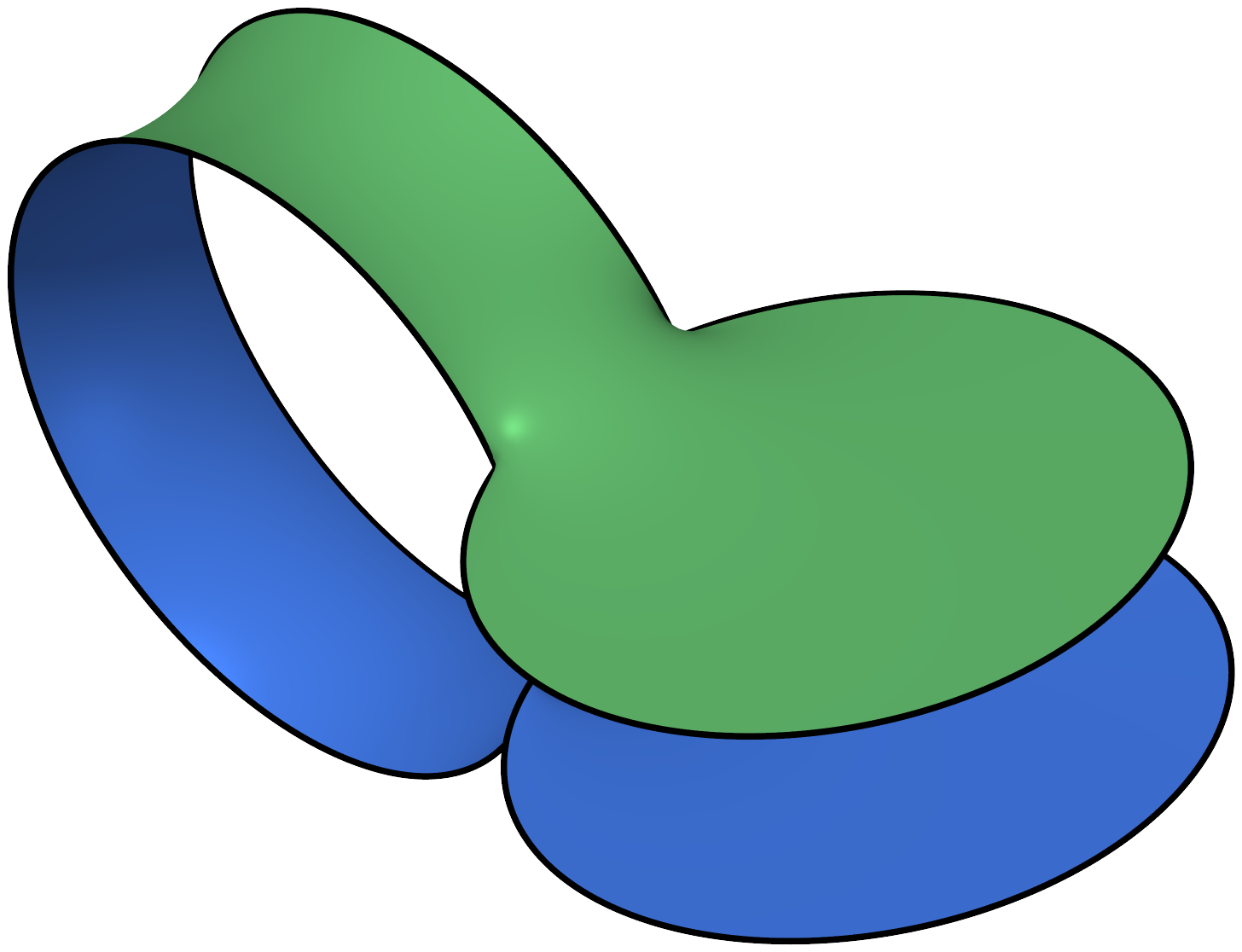} &
    \includegraphics[width=.31\linewidth]{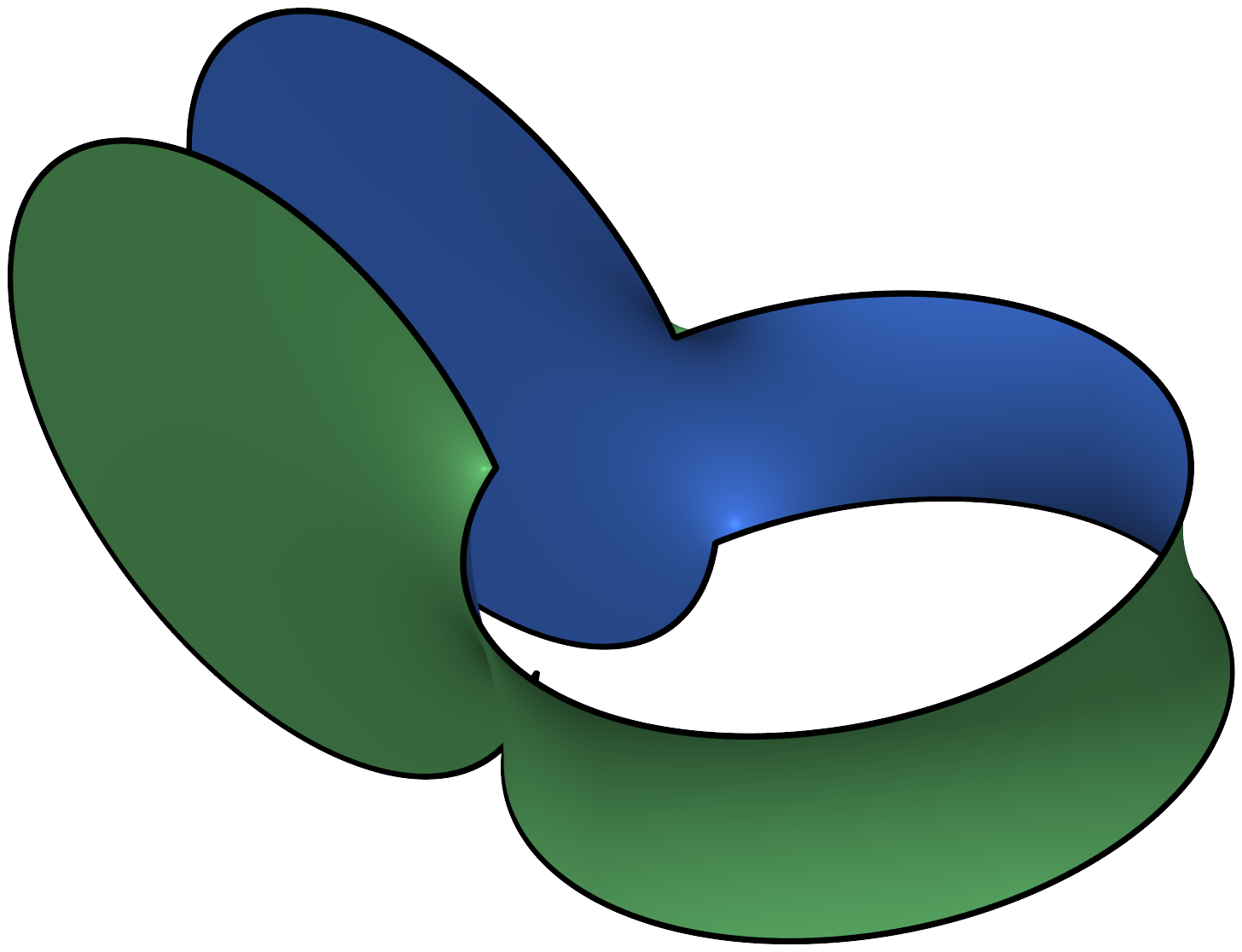} &
    \includegraphics[width=.31\linewidth]{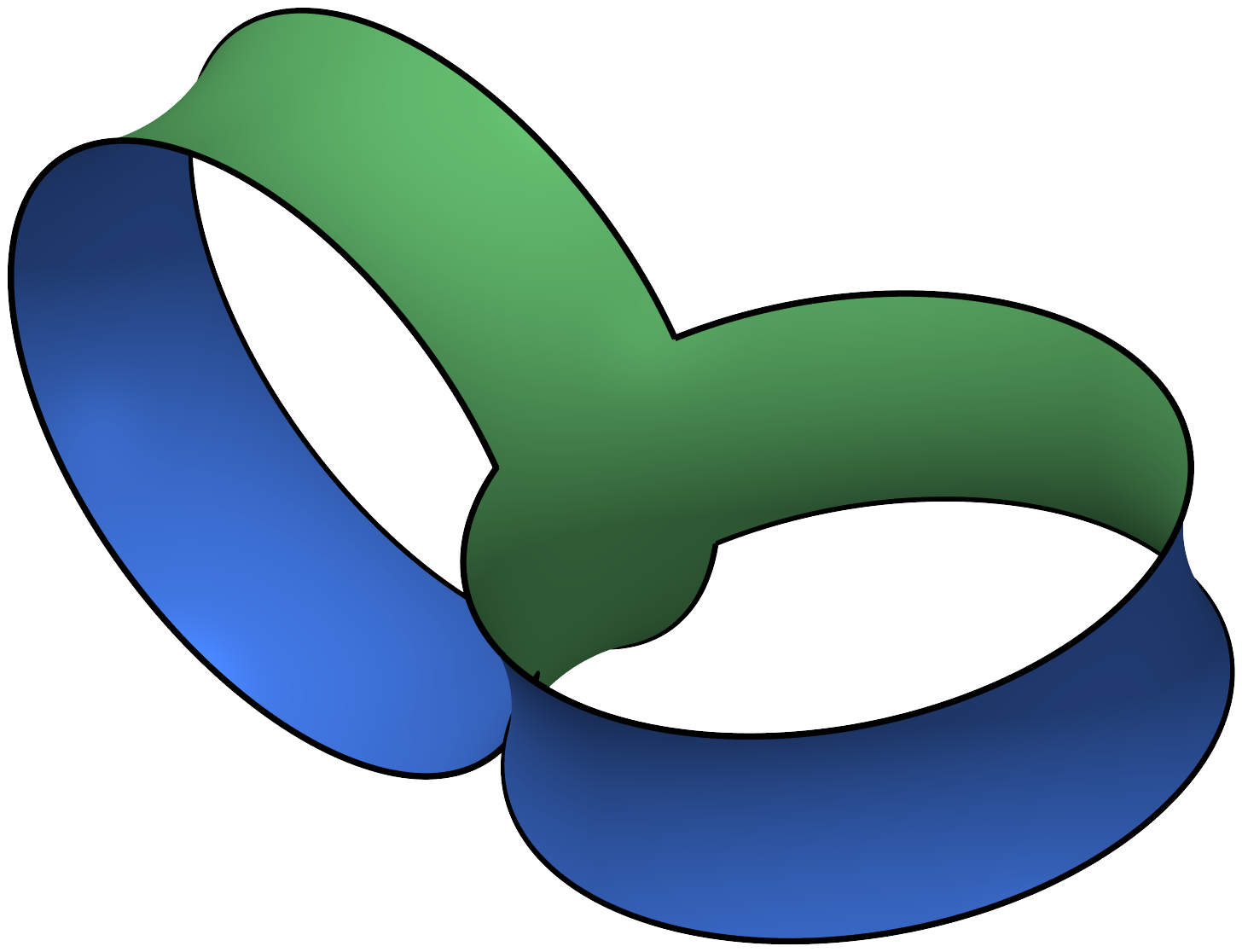} \\[4pt]
    \includegraphics[width=.27\linewidth]{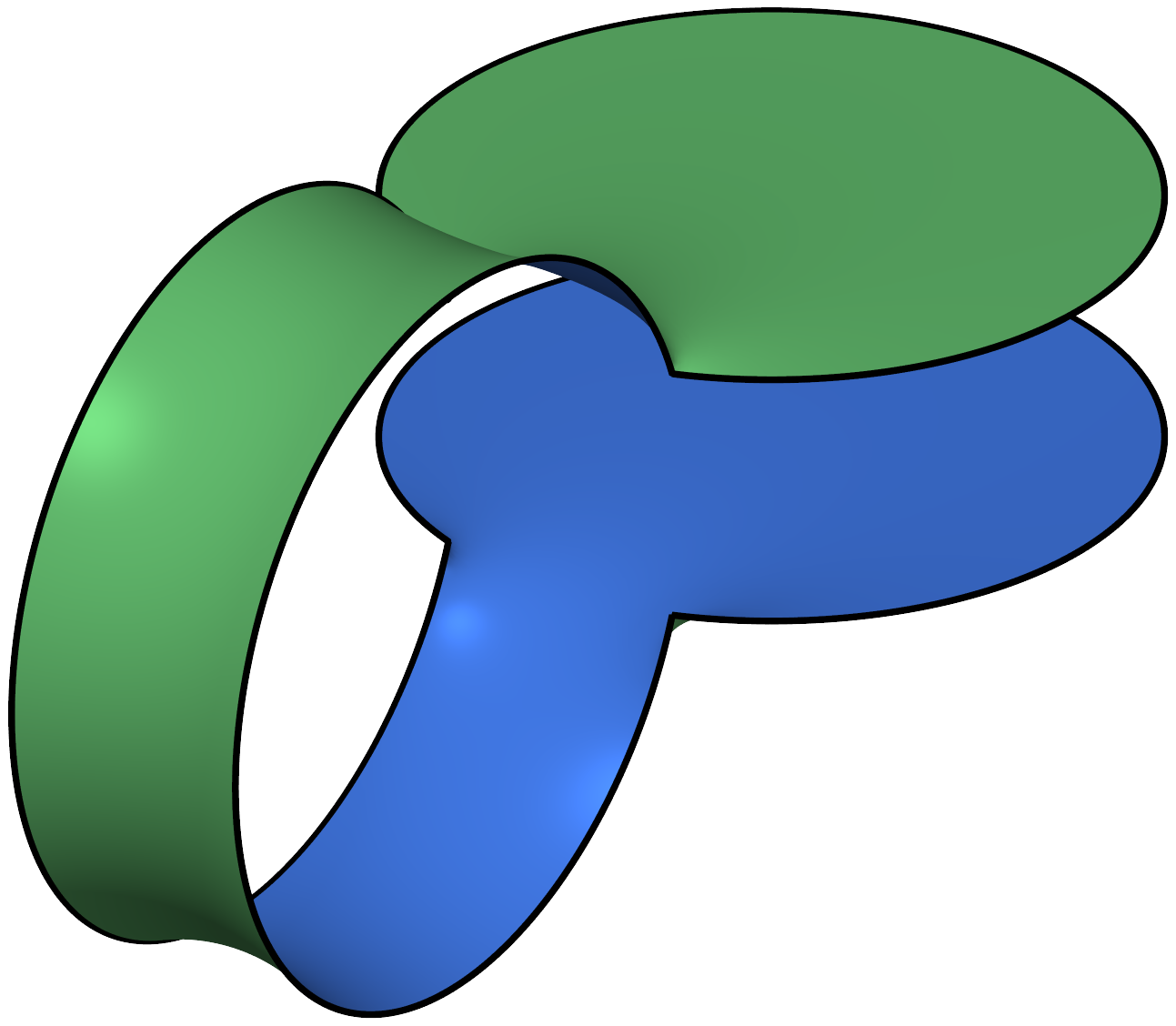} &
    \includegraphics[width=.27\linewidth]{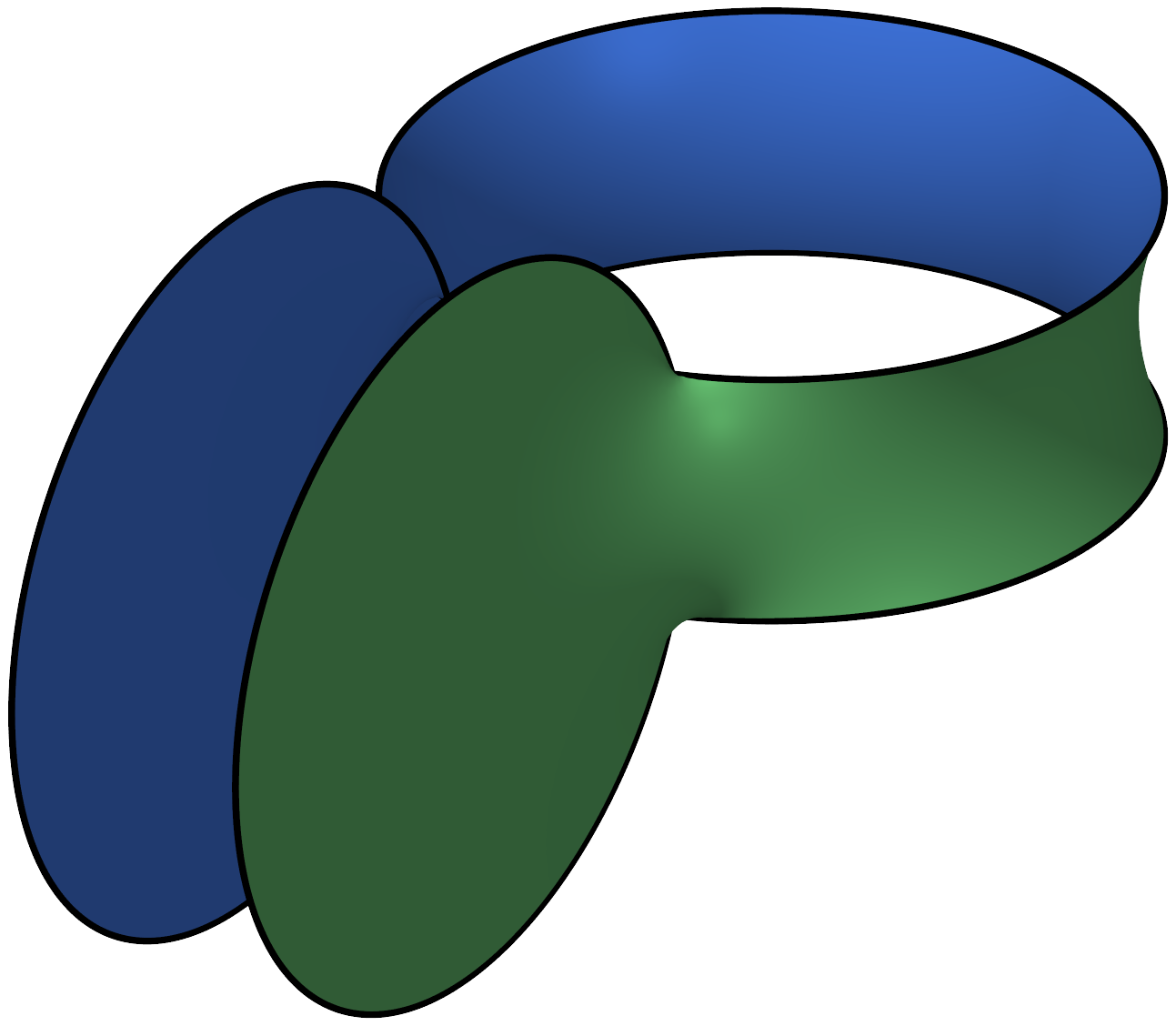} &
    \includegraphics[width=.27\linewidth]{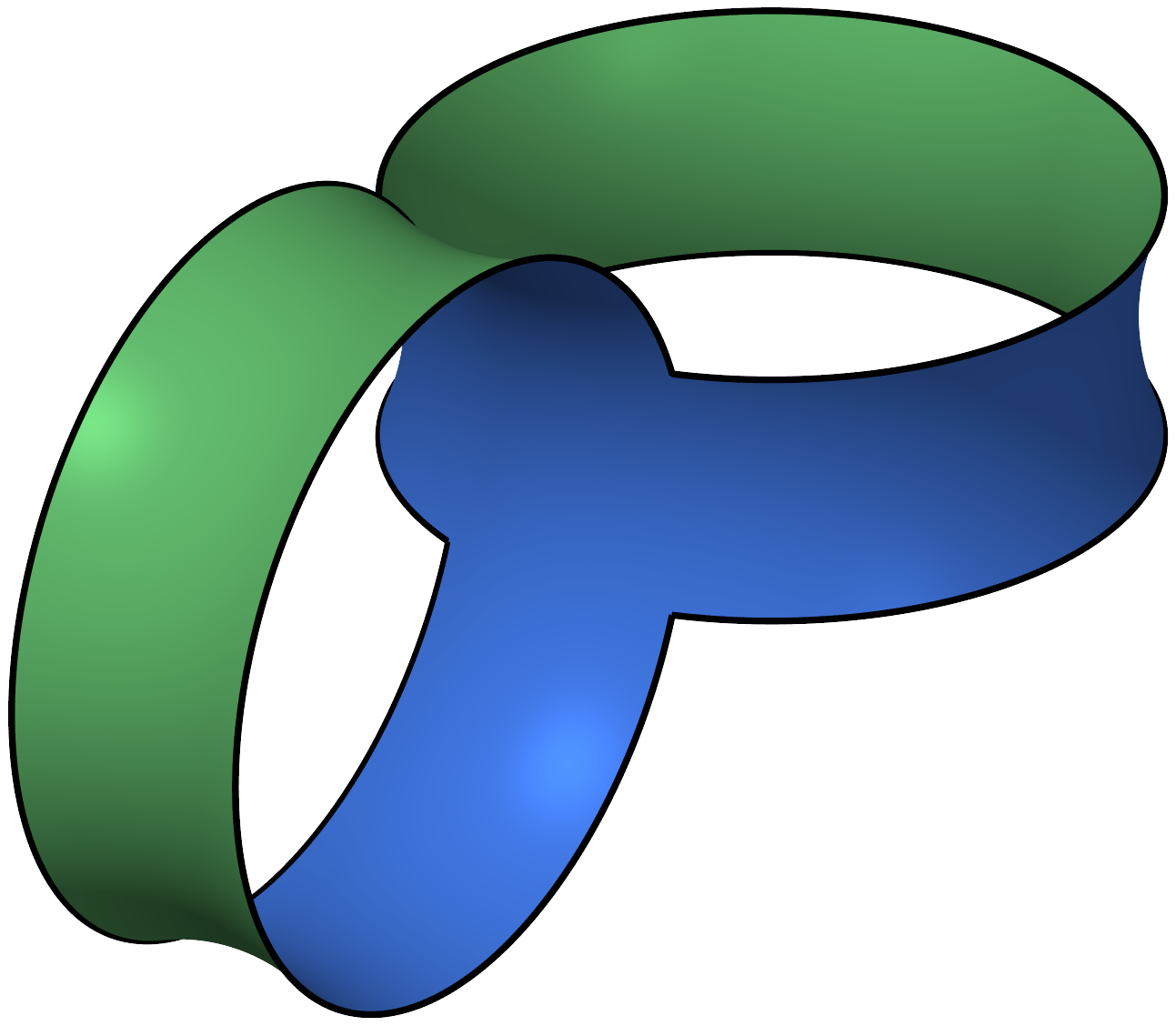} \\[2pt]
    (a) disc, area $\approx 9.94$ & (b) disc, area $\approx 9.94$ & (c) genus one, area $\approx 8.05$
  \end{tabular}
  \caption{Three minimal surfaces spanned by the same closed curve, each seen from two directions:
    two congruent ones of disc type (a), (b), and a torus with a hole (c), which has the smallest area.
    All four circles have radius~$1$.}
  \label{torus}
\end{figure}

A similar construction that does not need the bridge principle, but depends on the existence of higher genus minimal surfaces can be obtained from a construction of Fleming \cite{Fleming56}. To see the idea, look at the configuration of 4 circles in the figure below. We have two pairs of parallel circles in two orthogonal planes, again connected so as to form a single Jordan curve. By smoothing the corners, we can assume that the Jordan curve is smooth. This bounds not only two minimal disks, but also a surface of genus 1 (a torus with a hole) that has smaller area than either disk, see Fig. \ref{torus}.

%
\begin{tikzpicture}[line cap=round, line join=round]
  \tikzset{scale=.3, 
    boundary/.style   = {draw=black, line width=0.9pt},         
    gap/.style        = {draw=white, line width=3.4pt, line cap=butt}, 
  }
  \def\unitlen{3}        
  \def\h{0.3477}         
  \def\w{0.3477}         
  \def\r{1}         
  \def\az{-38.51}        
  \def\el{35.42}         
  \def\roll{11.22}        
  \pgfmathsetmacro\c{-sqrt(1-\w*\w)-sqrt(\r*\r-\h*\h)}
  \pgfmathsetmacro\A{180-asin(\w)}   
  \pgfmathsetmacro\B{asin(\h/\r)}    
  \pgfmathsetmacro\xx{\unitlen*(-cos(\roll)*sin(\az)+sin(\roll)*sin(\el)*cos(\az))}
  \pgfmathsetmacro\xy{\unitlen*(-sin(\roll)*sin(\az)-cos(\roll)*sin(\el)*cos(\az))}
  \pgfmathsetmacro\yx{\unitlen*( cos(\roll)*cos(\az)+sin(\roll)*sin(\el)*sin(\az))}
  \pgfmathsetmacro\yy{\unitlen*( sin(\roll)*cos(\az)-cos(\roll)*sin(\el)*sin(\az))}
  \pgfmathsetmacro\zx{-\unitlen*sin(\roll)*cos(\el)}
  \pgfmathsetmacro\zy{ \unitlen*cos(\roll)*cos(\el)}
  \begin{scope}[x={(\xx cm,\xy cm)}, y={(\yx cm,\yy cm)}, z={(\zx cm,\zy cm)},
                variable=\t, samples=121]
    \draw[boundary] plot[domain=\B:360-\B] ({\c+\r*cos(\t)},{\w},{\r*sin(\t)});     
    \foreach \g in {96}
      \draw[gap] plot[domain=\g-5:\g+5, samples=9] ({\c+\r*cos(\t)},{-\w},{\r*sin(\t)});
    \draw[boundary] plot[domain=\B:360-\B] ({\c+\r*cos(\t)},{-\w},{\r*sin(\t)});    
    \foreach \g in {-141.1}
      \draw[gap] plot[domain=\g-5:\g+5, samples=9] ({cos(\t)},{sin(\t)},{-\h});
    \draw[boundary] plot[domain=-\A:\A]    ({cos(\t)},{sin(\t)},{-\h});             
    \foreach \g in {-124.8,22.2}
      \draw[gap] plot[domain=\g-5:\g+5, samples=9] ({cos(\t)},{sin(\t)},{\h});
    \draw[boundary] plot[domain=-\A:\A]    ({cos(\t)},{sin(\t)},{\h});              
  \end{scope}
\label{4circles}
\end{tikzpicture}

We then iterate the construction with eight circles, as shown in the figure. 
\begin{tikzpicture}[line cap=round, line join=round]
  \tikzset{scale =.3, 
    boundary/.style = {draw=black, line width=0.9pt},
    gap/.style      = {draw=white, line width=3.2pt, line cap=butt}, 
  }
  \def\unitlen{1.7}      
  \def\h{0.3477}         
  \def\w{0.3477}         
  \def\r{1}              
  \def\az{-70}           
  \def\el{42}           
  \pgfmathsetmacro\c{sqrt(1-\w*\w)+sqrt(\r*\r-\h*\h)}
  \pgfmathsetmacro\A{asin(\w)}
  \pgfmathsetmacro\B{asin(\h/\r)}
  \pgfmathsetmacro\xx{-\unitlen*sin(\az)}
  \pgfmathsetmacro\xy{-\unitlen*sin(\el)*cos(\az)}
  \pgfmathsetmacro\yx{ \unitlen*cos(\az)}
  \pgfmathsetmacro\yy{-\unitlen*sin(\el)*sin(\az)}
  \pgfmathsetmacro\zy{ \unitlen*cos(\el)}
  \def\Ver#1#2#3#4#5{\draw[#1] plot[domain=#4:#5] ({#2*\c+\r*cos(\t)},{#3*\w},{\r*sin(\t)});}
  \def\Hor#1#2#3#4#5{\draw[#1] plot[domain=#4:#5] ({#2*\c+cos(\t)},{sin(\t)},{#3*\h});}
  \def\over#1#2#3#4{%
    \pgfmathsetmacro\ta{#4-5}\pgfmathsetmacro\tb{#4+5}%
    \pgfmathsetmacro\tc{#4-7}\pgfmathsetmacro\td{#4+7}%
    #1{gap,samples=9}{#2}{#3}{\ta}{\tb}#1{boundary,samples=13}{#2}{#3}{\tc}{\td}}
  \begin{scope}[x={(\xx cm,\xy cm)}, y={(\yx cm,\yy cm)}, z={(0cm,\zy cm)},
                variable=\t, samples=101]
    \foreach \s in {1,-1} {
      \Ver{boundary}{0}{\s}{\B}{360-\B}         
      \Hor{boundary}{1}{\s}{\A}{180-\A}         
      \Hor{boundary}{1}{\s}{180+\A}{360-\A}
      \Ver{boundary}{2}{\s}{\B}{180-\B}         
      \Ver{boundary}{2}{\s}{180+\B}{360-\B}
      \Hor{boundary}{3}{\s}{-180+\A}{180-\A}    
    }
    \over{\Ver}{0}{-1}{138.36}
    \over{\Hor}{1}{1}{223.02}
    \over{\Ver}{2}{-1}{140.32}
    \over{\Hor}{3}{1}{-137.07}
    \over{\Hor}{3}{1}{-2.66}
  \end{scope}
\end{tikzpicture}

We obtain several minimal surfaces, the smallest one being of genus 2. 
\begin{figure}[ht]
  \centering
  \setlength{\tabcolsep}{4pt}
  \begin{tabular}{cc}
    \includegraphics[width=.47\linewidth]{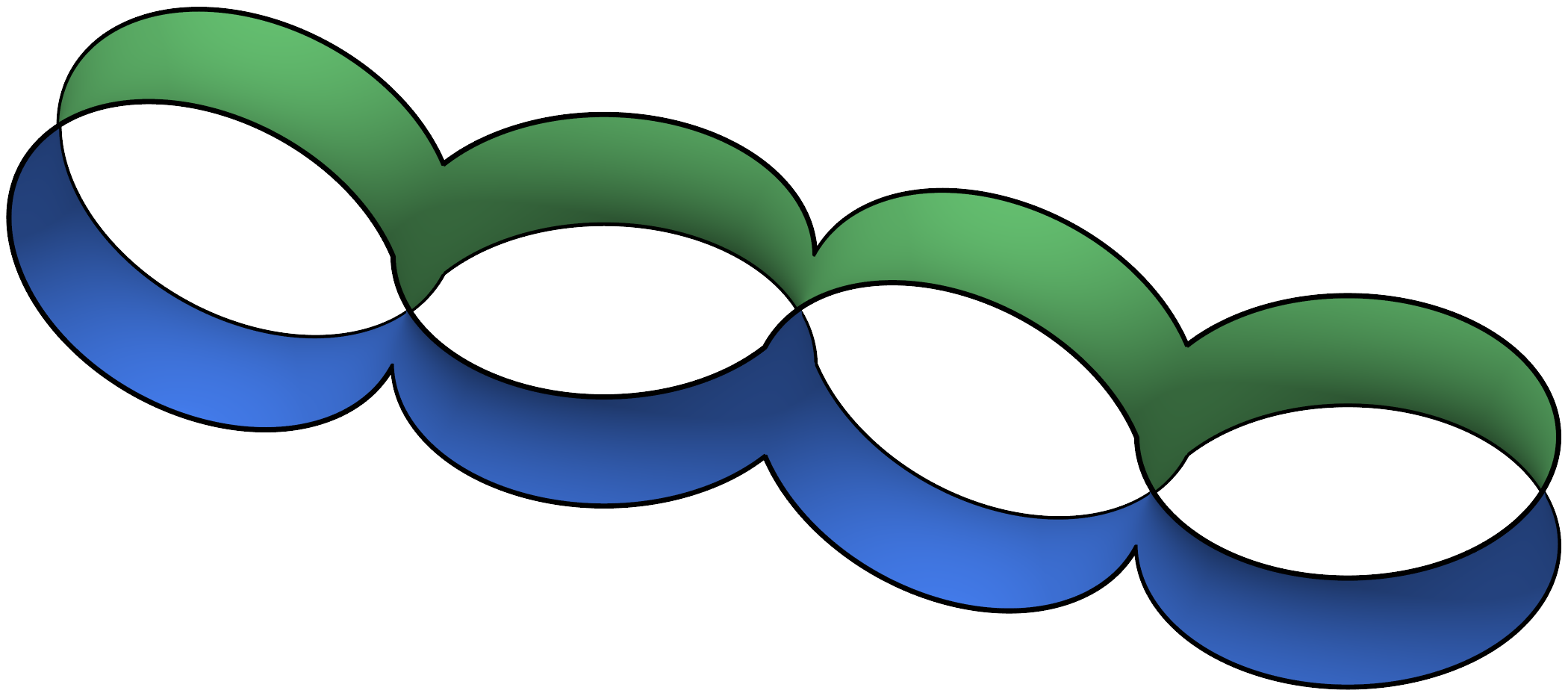} & \includegraphics[width=.47\linewidth]{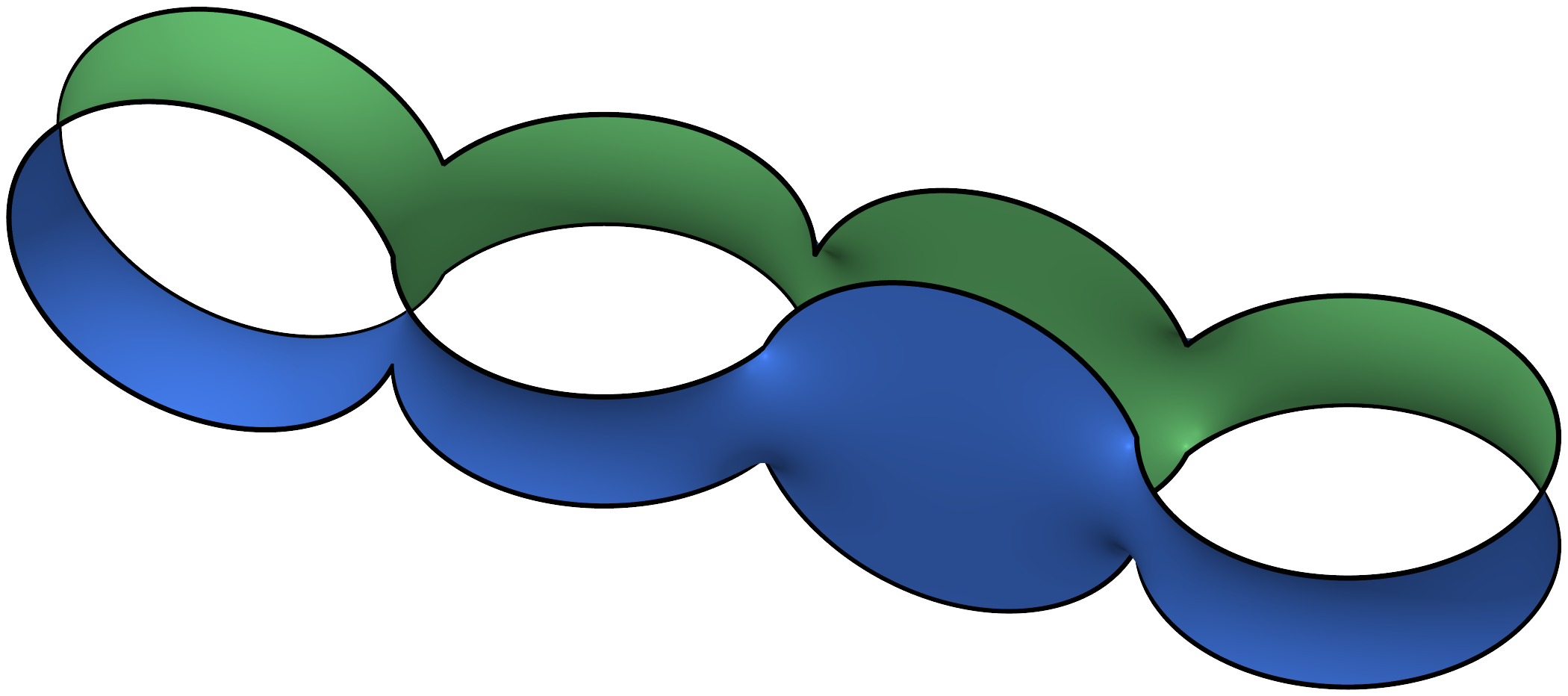} \\
    BBBB: genus 2, area $\approx 15.60$ & BBDB: genus 1, area $\approx 17.37$ \\[8pt]
    \includegraphics[width=.47\linewidth]{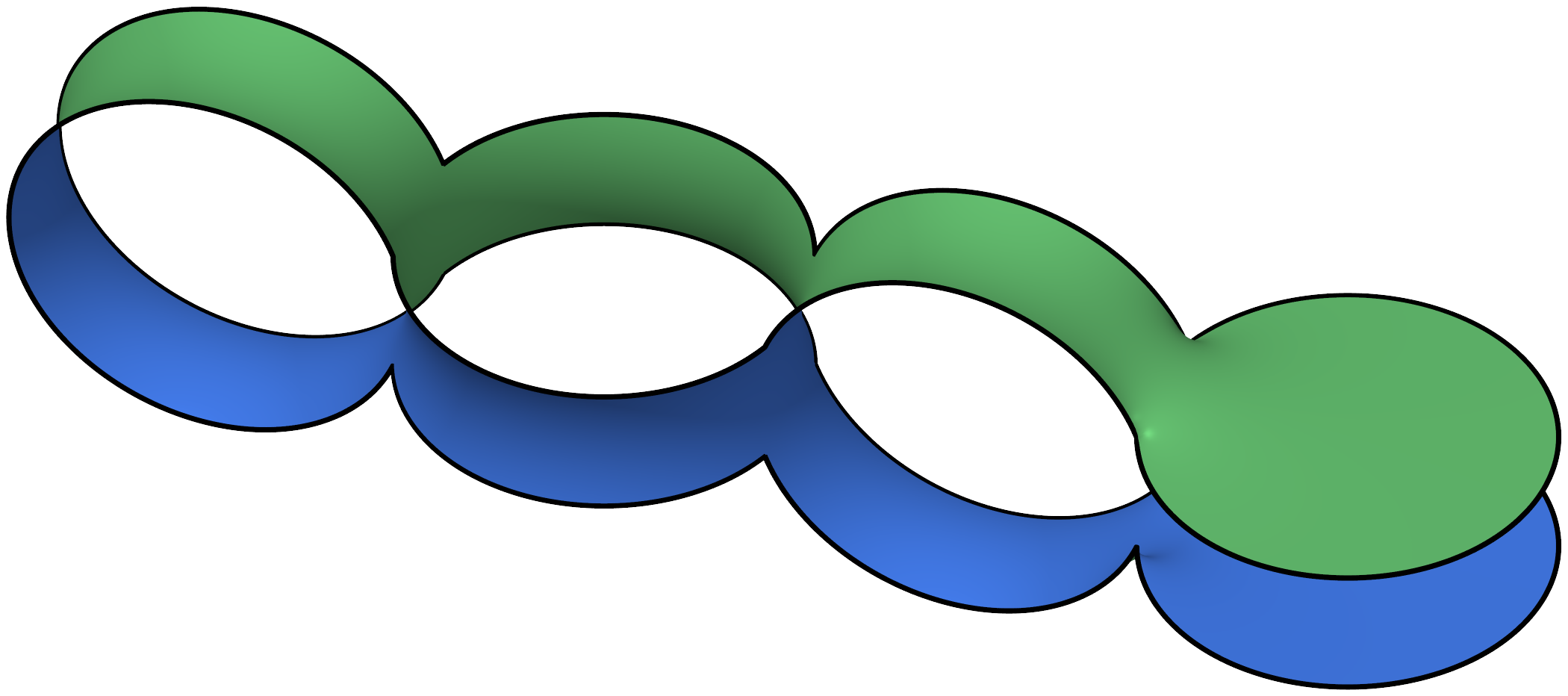} & \includegraphics[width=.47\linewidth]{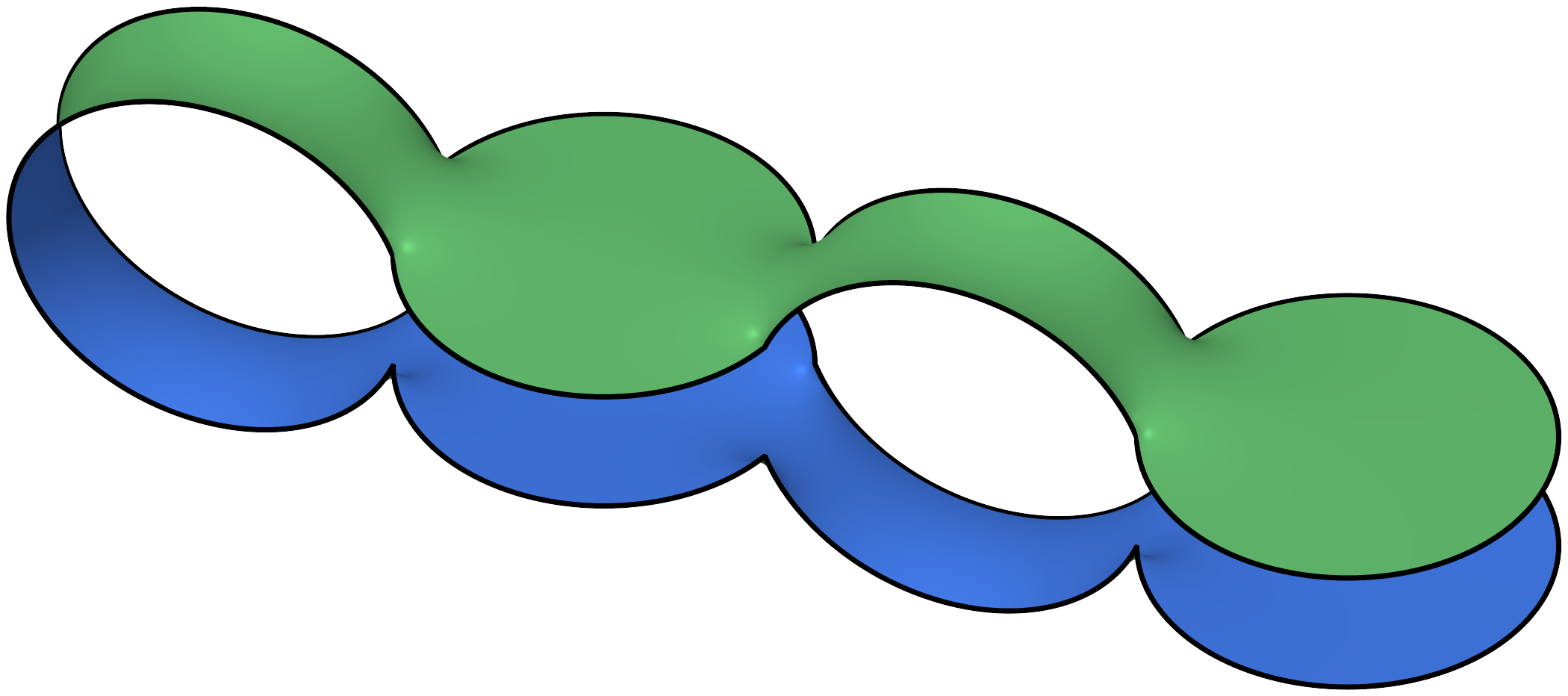} \\
    BBBD: genus 1, area $\approx 17.49$ & BDBD: genus 0, area $\approx 19.25$ \\[8pt]
    \multicolumn{2}{c}{\includegraphics[width=.47\linewidth]{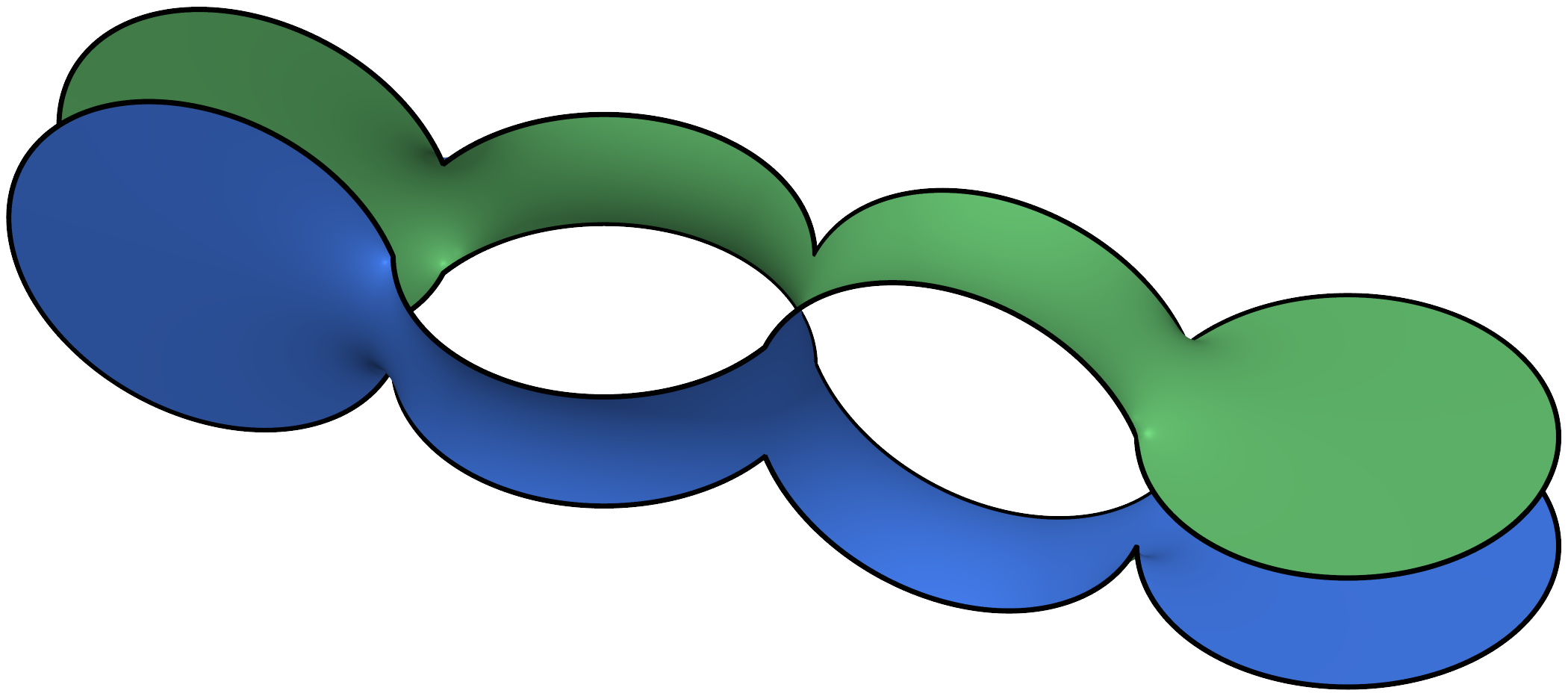}} \\
    \multicolumn{2}{c}{DBBD: genus 0, area $\approx 19.37$} \\[8pt]
  \end{tabular}
  \caption{Stable minimal surfaces of genus two, one and zero spanned by the same Jordan curve. For each of the four pairs of circles, B stands for a band and D for two discs. BBDB, BBBD and BDBD also have a mirror image (BDBB, DBBB, DBDB) of the same area.}\label{chain1}
\end{figure}
\begin{figure}[ht]
  \centering
  \setlength{\tabcolsep}{4pt}
  \begin{tabular}{cc}
    \includegraphics[width=.47\linewidth]{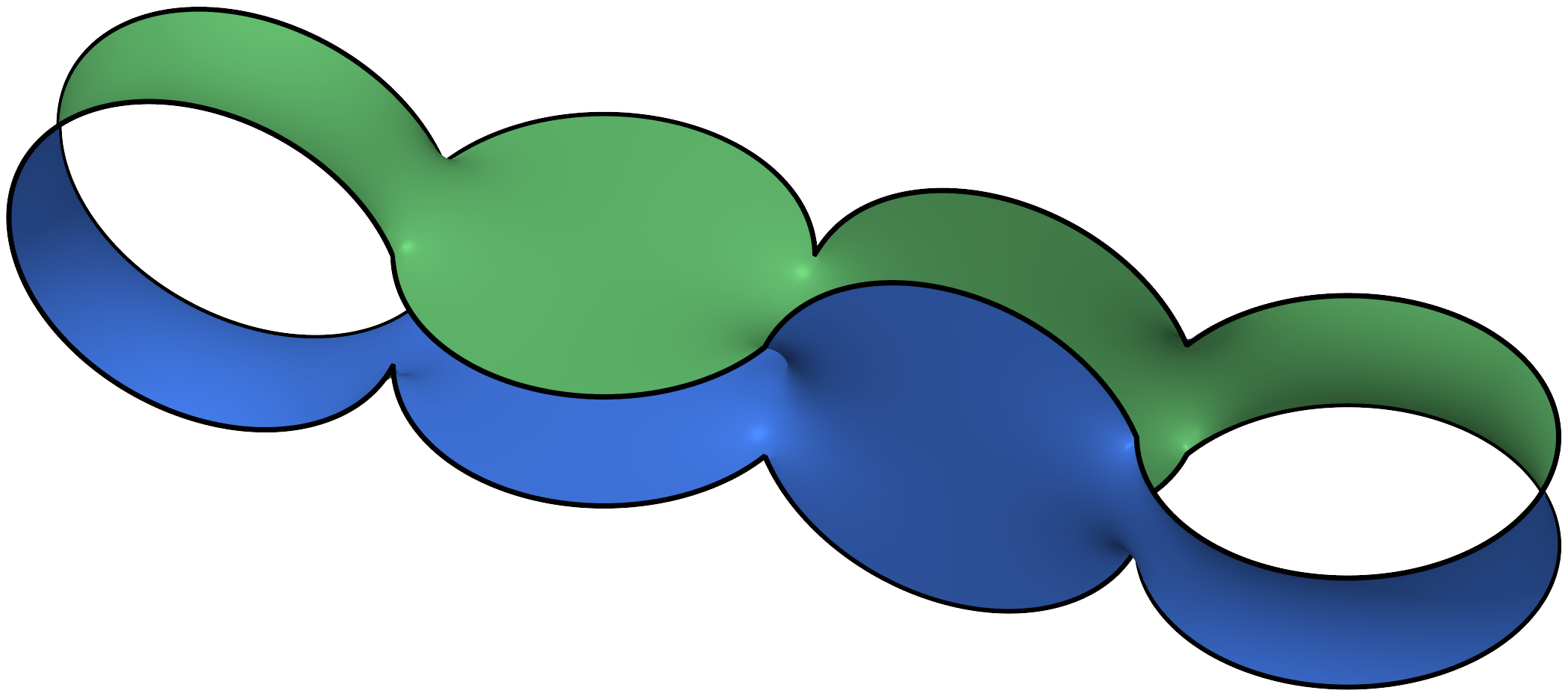} & \includegraphics[width=.47\linewidth]{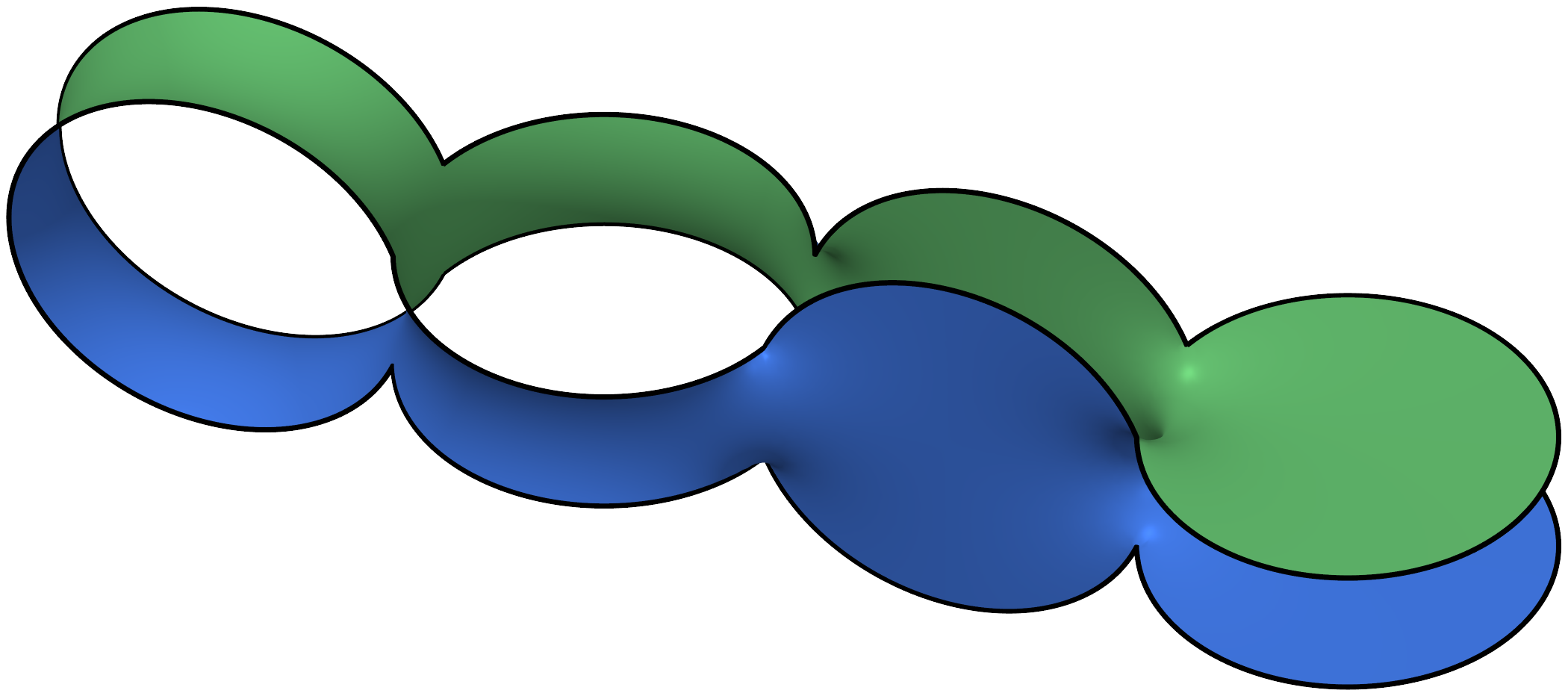} \\
    BDDB: genus 1, area $\approx 19.95$, index 1 & BBDD: genus 1, area $\approx 20.07$, index 1 \\[8pt]
    \includegraphics[width=.47\linewidth]{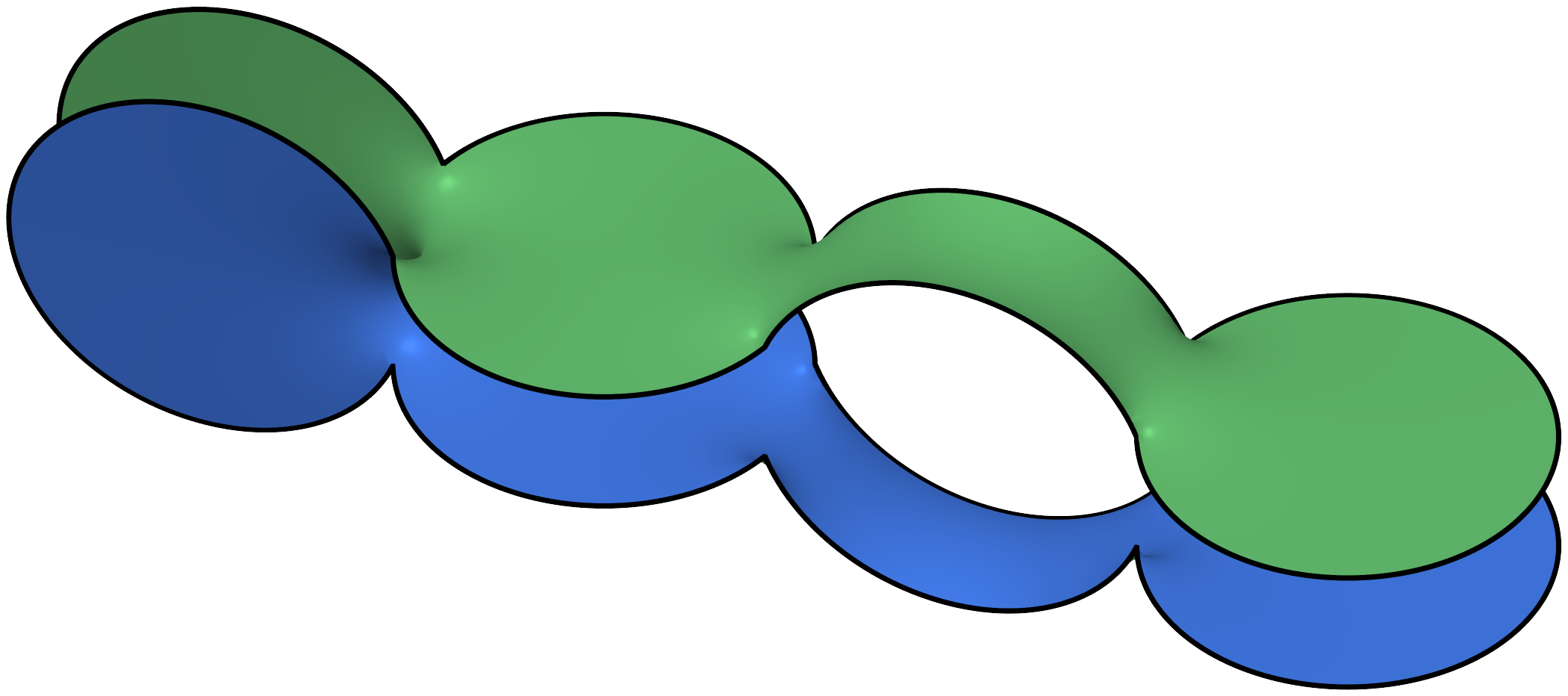} & \includegraphics[width=.47\linewidth]{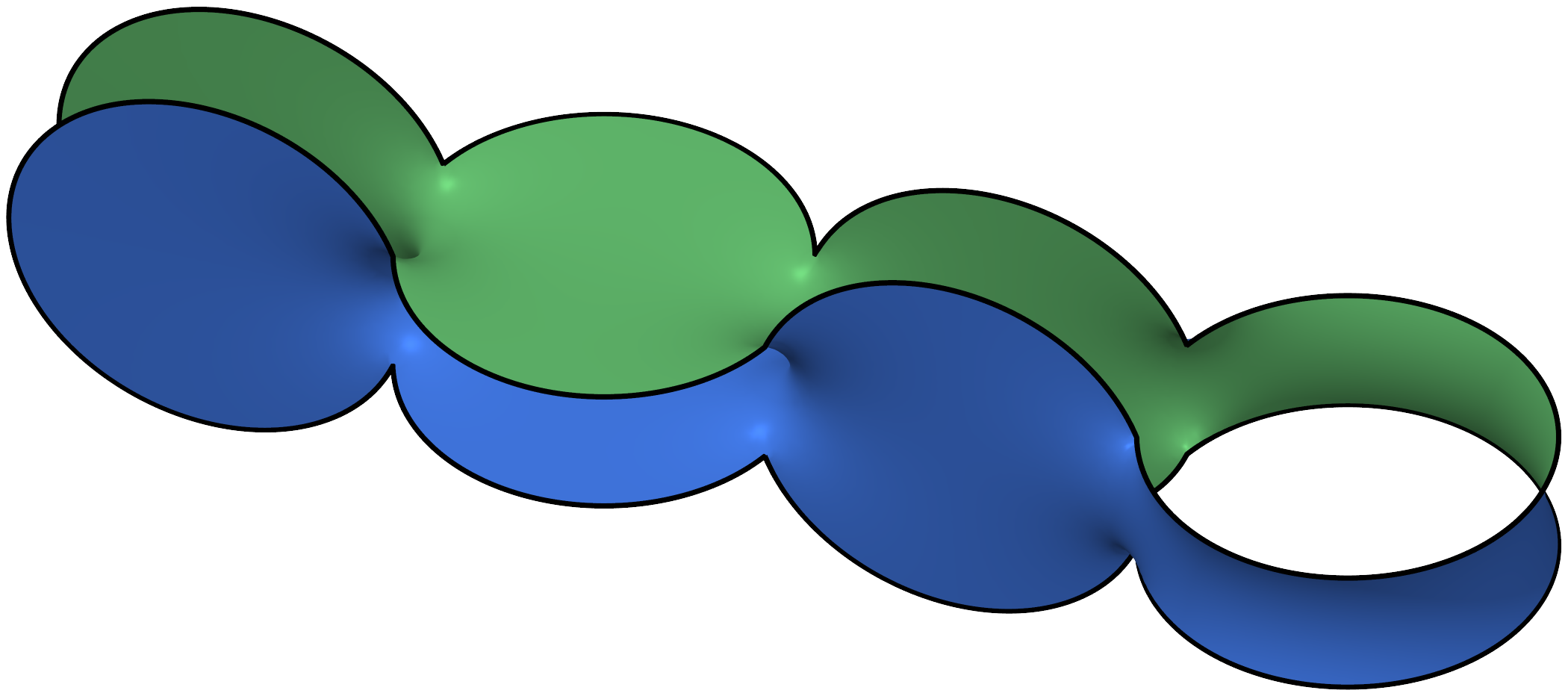} \\
    DDBD: genus 0, area $\approx 21.96$, index 1 & DDDB: genus 1, area $\approx 22.65$, index 2 \\[8pt]
    \multicolumn{2}{c}{\includegraphics[width=.47\linewidth]{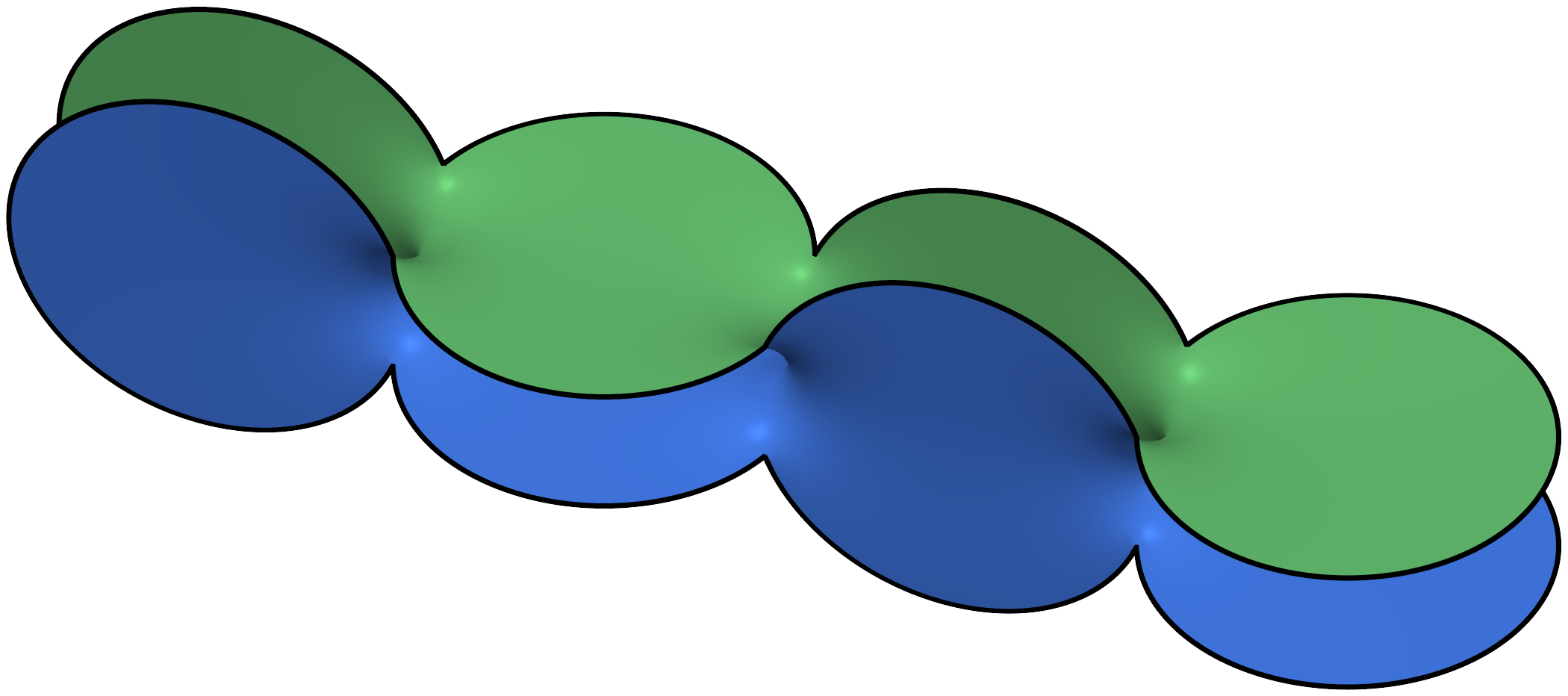}} \\
    \multicolumn{2}{c}{DDDD: genus 1, area $\approx 25.34$, index 3} \\[8pt]
  \end{tabular}
  \caption{Unstable minimal surfaces spanned by the same curve. The index is the number of independent directions in which the area decreases; it equals the number of neighbouring pairs DD. BBDD, DDBD and DDDB also have a mirror image (DDBB, DBDD, BDDD).}
  \label{chain2}
\end{figure}

Again, we iterate the construction (see Fig. \ref{chain1} and \ref{chain2}), scaling each successive four-circle configuration down by a factor of $\frac{1}{2}$. As before, the resulting Jordan curve is rectifiable and smooth except at one singular point. According to Fleming, the area minimizing surface with that boundary has infinite genus. The construction also produces an infinite discrete family of minimal surfaces of increasing finite genus.

The construction again depends on a delicate principle. Classical papers of Douglas \cite{Douglas31b,Douglas32,Douglas38a,Douglas38b,Douglas39} and Courant \cite{Courant38,Courant40} treated the existence of minimal surfaces of higher topological type. The Douglas condition says that when the minimum of area over surfaces of a given topological type bounded by a given contour $\Gamma$, consisting of one or several Jordan curves is strictly than the minimum over surfaces of lower topological type with that boundary, then a minimal surface of that type with boundary $\Gamma$ exists.  However, Tromba \cite{Tromba83} critically examined their proofs and pointed out fundamental gaps in their handling of the moduli space of Riemann surfaces. A complete and rigorous proof of the existence of oriented minimal surfaces of higher topological type was then achieved in \cite{Jost85}. The case of nonorientable surfaces was then treated in \cite{Bernatzki93}.

\subsection{Infinitely many minimal surfaces bounded by several curves}
A very different construction was found by Frank Morgan \cite{Morgan76}. He considered a configuration of four disjoint circles whose centers lie on the same line. Thus this configuration is symmetric under rotation about that axis. For suitable radii, this configuration bounds a higher genus minimal surface. That surface cannot share the symmetry of the boundary configuration, and hence by rotating it, we obtain a continuous family of isometric minimal surfaces bounded by that contour. A simpler such configuration was then found by Robert Gulliver and Stefan Hildebrandt \cite{Gulliver/Hildebrandt86}. They took three parallel circles of appropriate distances and showed that this configuration again bounds a minimal surface not sharing the rotational symmetry. Again, we obtain a continuous family of isometric minimal surfaces bounded by that contour. In fact, the surfaces can even be given in explicit form. The boundary consists of the unit circles about the $z$-axis in the planes
$z=0$ and $z=\pm H$, with $H=\tfrac12$. The surface contains the diameter
$\{-1\le x\le 1,\ y=z=0\}$ and is invariant under the half-turn about it.

\subsection{A single smooth Jordan curve}
Recently, there have been important advances for a single Jordan curve. Bernstein and Ketover \cite{Bernstein26} showed that an equatorial circle in $S^3$ bounds infinitely many embedded nonorientable minimal surfaces, as in  the case of the two linked circles discussed above. \\
Yong Luo and Xueyuan Wan \cite{Luo26} have constructed a single smooth closed Jordan curve in $\R^3$ that bounds infinitely many different minimal surfaces.  These surfaces are not embedded and possess a branch point at the boundary. They show an intricate geometry. And subsequently, Luo and Wan shared with me a manuscript in which they produce an example with infinitely many immersed minimal disks with the same smooth Jordan curve as boundary. 

\subsection{Single smooth Jordan curves bounding infinitely many embedded minimal surfaces}
In this contribution, we construct an example of a single smooth Jordan curves bounding infinitely many embedded minimal surfaces. These surfaces form a discrete family and are of varying topological type, and the higher genus ones are unstable as they arise from iterated saddle point constructions. The essential idea is to modify the aforementioned example of Gulliver-Hildebrandt of such families for configurations of  three Jordan curves by connecting them by thin bridges to form a single smooth Jordan curve. This, however, destroys the symmetries of the configurations on which those constructions depended. Therefore, very delicate perturbation arguments are needed. These depend on the techniques developed by White \cite{White94a,White94b} and Kapouleas \cite{Kapouleas05,Kapouleas11} (since the decisive arguments in \cite{Kapouleas11} are only sketched, some details will also be provided here). \\
Here is a more technical sketch of the argument: A strictly stable disk and short catenoid intersect orthogonally along a circle, and two fixed thin boundary bridges turn them into a strictly stable nonorientable immersion with a single boundary component. The surfaces are obtained by desingularizing its interior double curve with an increasingly long singly periodic Scherk tower, keeping the boundary fixed. The nondegeneracy hypotheses of Kapouleas's announced fixed-boundary desingularization theorem \cite{Kapouleas11} follow immediately from strict stability, which gives a short conditional proof. The main part of the paper is an independent gluing argument in energy norms for this configuration. It uses localized hemispherical moment constraints, a puncture-filling argument that retains the positive exterior energy for near-null modes, uniform translation-force balancing, scale-weighted estimates on moved domains, and a weighted energy--H\"older contraction with a separate absolute balancing estimate. As already mentioned, the bridge techniques of White \cite{White94a,White94b} will play a crucial role. \\

To gain some better geometric understanding, we first develop some details and extensions for the Gulliver-Hildebrandt surface. We also develop some geometric intuition for the Luo-Wan example. The  main section then presents our example of a single smooth Jordan curve bounding infinitely many embedded minimal surfaces. \\

We are working on a similar construction starting with two linked circles and an independent technical argument, and we hope to be able to share the result soon.\\

As references for the background of the preceding paper, for instance the Scherk surfaces used in the construction, we recommend \cite{Dierkes10a,Dierkes10b,Dierkes10c}.

\section{The Gulliver-Hildebrandt surface and its extensions}
Gulliver and Hildebrandt \cite{Gulliver/Hildebrandt86} constructed boundary
configurations that span continua of minimal surfaces. We consider the
following example. An annulus-type minimal surface bounded by a circle and by a
semicircle closed by its diameter, in parallel planes, is extended by the
half-turn about the diameter. The result is a minimal surface bounded by three
coaxial circles. Its rotations about the common axis form a continuous family of
minimal surfaces with the same boundary. We give a formula for this surface,
study its continuation beyond the circles, and describe analogous surfaces of
higher genus.

The boundary consists of the unit circles about the $z$-axis in the planes
$z=0$ and $z=\pm H$, with $H=\tfrac12$. The surface contains the diameter
$\{-1\le x\le 1,\ y=z=0\}$ and is invariant under the half-turn about it.\\

\paragraph{\bf{Parameter domain.}}
Let $0<\rho<1$ and $d>0$, and for $|\zeta|\ge 1$ put
\[
  p=\tfrac12\Bigl(\zeta+\frac1\zeta\Bigr),\qquad
  \tau=\frac{p+\mathrm{i} d}{p-\mathrm{i} d},\qquad
  \Omega=\bigl\{\zeta\in\mathbb C\cup\{\infty\}:\ |\zeta|\ge1,\
  \rho\le|\tau|\le 1/\rho\bigr\}.
\]
The three boundary curves of $\Omega$ correspond to the three circles:
$|\zeta|=1$ to $z=0$, $|\tau|=1/\rho$ to $z=H$, and $|\tau|=\rho$ to $z=-H$.
The part $\operatorname{Im}\zeta\ge0$ is the annulus-type surface bounded by a
circle and a closed semicircle; the real points of $\Omega$ correspond to the
diameter, with $\zeta=\pm1$ its end points and $\zeta=\infty$ its midpoint.\\

\paragraph{\bf{The surface.}}
With $c=H/\log(1/\rho)$,
\begin{equation}\label{eq:surface}
  z=c\,\log|\tau|,\qquad
  x+\mathrm{i} y=\mathrm{i}+\frac c2\left(\int_{\mathrm{i}}^{\zeta} g\,\frac{\mathrm{d}\tau}{\tau}
  -\overline{\int_{\mathrm{i}}^{\zeta}\frac1g\,\frac{\mathrm{d}\tau}{\tau}}\,\right),
\end{equation}
\begin{equation}\label{eq:gauss}
  g(\zeta)=-\mathrm{i}\,\frac{\zeta^2-1}{p^2+d^2}\,
  \exp\Bigl(\,\sum_{n\ge0}a_n\zeta^{-2n}
  +\sum_{n\ge1}\beta_n\bigl(\tau^n+\tau^{-n}\bigr)\Bigr),
\end{equation}
where $a_n,\beta_n,\rho,d$ are real constants, given below, and the integrals are
taken along any path in $\Omega$. The family obtained
by rotation is $\bigl(\mathrm e^{\mathrm{i}\alpha}(x+\mathrm{i} y),\,z\bigr)$, $0\le\alpha<2\pi$.\\

\paragraph{\bf{Why it has this form.}}
On the annulus-type half, $z$ is harmonic and constant on each boundary curve,
so $z=c\log|\tau|$ in a conformal parameter $\tau$ of a round annulus. Hence
\eqref{eq:surface} is the Weierstrass representation with height differential
$c\,\mathrm{d}\tau/\tau$, up to the choice of $g$. This differential has no zeros, so
$g$ has neither zeros nor poles in the interior. On a horizontal curve
$|\tau|=\text{const}$, with $\varphi=\arg\tau$, the unit tangent is
$\mathrm{i}\mathrm e^{\mathrm{i}\arg g}$ and the speed is $c\cosh\log|g|$. The boundary
conditions are therefore
\begin{align}
  \partial_\varphi\arg g&=c\cosh\log|g|
  &&\text{on the circle and the semicircle (curvature $1$),}\label{eq:bc}\\
  \arg g&\equiv-\pi/2 \pmod{2\pi} &&\text{on the diameter.}\label{eq:diam}
\end{align}
The factor $\zeta^2-1$ in \eqref{eq:gauss} accounts for the horizontal tangent
planes at the end points of the diameter. Condition \eqref{eq:diam} holds
identically, because $g(\bar\zeta)=-\overline{g(\zeta)}$; this symmetry is the
half-turn about the diameter. The constants are fixed by \eqref{eq:bc} and by
the requirement that the upper circle be centred on the $z$-axis.\\

\paragraph{\bf{The constants.}}
Solving these conditions numerically for $H=\tfrac12$ gives
\[
  \rho=0.47594293,\qquad d=0.57652398,\qquad c=0.67343938,
\]
and the coefficients in the table; the omitted ones vanish to eight decimals.
\begin{center}
\begin{tabular}{rrrcrrr}
\toprule
$n$ & $a_n$ & $\beta_n$ && $n$ & $a_n$ & $\beta_n$\\
\midrule
0 & $-1.00435785$ & --- && 8 & $-0.00002655$ & $0.00000343$\\
1 & $0.47280120$ & $0.29410819$ && 9 & $0.00000786$ & $0.00000083$\\
2 & $-0.07818420$ & $0.06852595$ && 10 & $-0.00000236$ & $0.00000016$\\
3 & $0.01736097$ & $0.01357161$ && 11 & $0.00000072$ & $0.00000003$\\
4 & $-0.00435566$ & $0.00213642$ && 12 & $-0.00000022$ & $0.00000001$\\
5 & $0.00116205$ & $0.00028612$ && 13 & $0.00000007$ & $0$\\
6 & $-0.00032164$ & $0.00004564$ && 14 & $-0.00000002$ & $0$\\
7 & $0.00009141$ & $0.00001181$ && 15 & $0.00000001$ & $0$\\
\bottomrule
\end{tabular}
\end{center}
With these rounded values the computed boundary lies within $4\cdot10^{-6}$ of
the prescribed circle, semicircle and diameter.

\begin{figure}[ht]
  \centering
  \includegraphics[width=\linewidth]{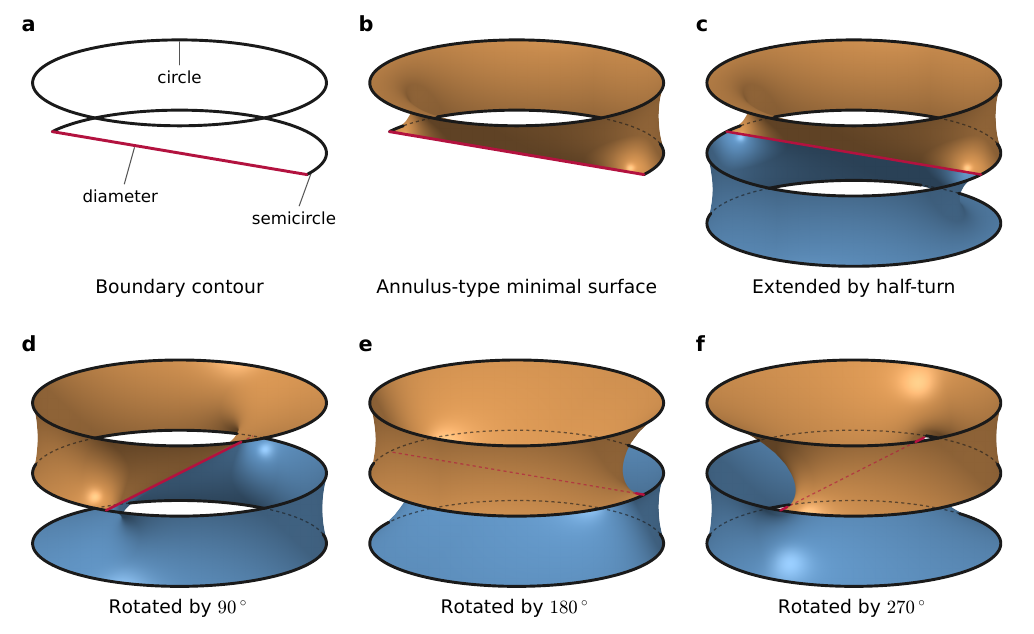}
  \caption{The surface \eqref{eq:surface}: (a) boundary contour, (b)
  annulus-type half, (c) extension by the half-turn about the diameter, (d)--(f)
  rotations about the axis of the three circles.}
\end{figure}

\subsection{Continuation beyond the boundary circles}

The surface is real analytic up to its boundary circles and extends across
them. We ask whether it lies in a complete embedded minimal surface $M$, as the
analogy with Costa's surface \cite{Costa84,Hoffman85} suggests.\\

\paragraph{\bf{Genus zero.}}
If $M$ is properly embedded and has genus zero, it is a plane, a catenoid, a
helicoid or one of Riemann's examples
\cite{Lopez91,Collin97,Meeks05,Meeks15}. In particular, no such surface
of genus zero has the three ends of Costa's surface, which has genus one. The
following computation makes no assumption on the genus.\\

\paragraph{\bf{Reflection in a unit circle.}}
Let $\omega=\log\tau=s+\mathrm{i}\varphi$ and $W=x+\mathrm{i} y$, and let a prime denote
$\mathrm{d}/\mathrm{d}\omega$. Let $s=s_0$ be the line corresponding to a unit circle, or an arc
of one, about the $z$-axis at height $h$, let
$\omega^*=2s_0-\bar\omega$, and let $F(\omega)=\overline{g(\omega^*)}$. Then $F$
is holomorphic on the reflected side, and $F=\bar g$ on the line. Since
$\partial_\varphi\arg g=\operatorname{Re}(g'/g)$, condition \eqref{eq:bc} reads
\[
  \frac{g'}g-\frac{F'}F=c\Bigl(\sqrt{gF}+\frac1{\sqrt{gF}}\Bigr)
  \qquad\text{for }s=s_0 .
\]
Both sides are holomorphic, so this equation holds for the continuation of $g$
as well. With $g=FY^2$ it becomes the Riccati equation
\begin{equation}\label{eq:riccati}
  Y'=\frac c2\Bigl(F\,Y^2+\frac1F\Bigr),\qquad
  Y=\mathrm e^{\mathrm{i}\arg g}=W\quad\text{for }s=s_0 .
\end{equation}
From \eqref{eq:riccati} we obtain
$\frac c2FY^2=Y'-\frac c{2F}$ and
$\frac c2\,\frac1{FY^2}=-\bigl(\frac1Y\bigr)'-\frac c2F$. Inserting these into
\eqref{eq:surface} gives the continued surface
\begin{equation}\label{eq:reflection}
  \widetilde W(\omega)=Y(\omega)+\frac1{\overline{Y(\omega)}}-W(\omega^*),
  \qquad \tilde z(\omega)=2h-z(\omega^*).
\end{equation}

\paragraph{\bf{Flat ends.}}
Solutions of \eqref{eq:riccati} are meromorphic wherever $F$ is holomorphic and
has no zeros, and all their zeros and poles are simple. By
\eqref{eq:reflection}, $\widetilde W$ is single valued near each of them and has
a simple pole there, up to conjugation and bounded terms, while $\tilde z$ stays
bounded. They are therefore flat ends. For $H=\tfrac12$ the first one above the
upper circle lies at height $z\approx0.953$. By symmetry there is one at
$z\approx-0.953$.\\

\paragraph{\bf{The $x$-axis.}}
We now continue the upper half across the semicircle, so that $s_0=h=0$. On the
new sheet the segment $s=0$, $|\varphi|<\varphi_c$, with
$\varphi_c=2\arctan d\approx1.04596$, is mapped into the $x$-axis. It starts at
$x=1$ for $\varphi=\varphi_c$. Numerically, $x$ increases to $+\infty$ as
$\varphi$ decreases to
\[
  \varphi_0\approx-0.888744\,\varphi_c ,
\]
where $Y$ has a pole, that is, a flat end. For $\varphi<\varphi_0$ the image
returns from $x=-\infty$ and reaches $x\approx-60.78$ at $\varphi=-\varphi_c$.\\

\paragraph{\bf{No complete embedded extension.}}
Suppose that $M$ is a complete embedded minimal surface containing the
three-circle surface. Then $M$ contains the whole $x$-axis and both sheets
described above. By unique continuation $M$ is also invariant under
$R(x,y,z)=(-x,y,z)$, because the three-circle surface is.
At $\varphi=-\varphi_c$ the function $F$ has a zero of order $\tfrac12$ in
$\omega$. Hence $g=0$ there, the tangent plane is horizontal, and the height
differential vanishes in the local parameter $(\omega+\mathrm{i}\varphi_c)^{1/2}$. This
is the point $q\approx(-60.78,0,0)$ of the returning sheet. The outgoing sheet
passes through $R(q)$ at an interior point of the segment, where
$|g|\approx3.2\cdot10^3$, so its tangent plane there is not horizontal. Since
$R$ preserves horizontal planes, the image under $R$ of the returning sheet and
the outgoing sheet have different tangent planes at $R(q)$. Both belong to $M$,
so $M$ is not embedded, a contradiction.

This argument is rigorous except for its numerical input: the position of
$\varphi_0$, the point $q$, and the value of $|g|$ at $R(q)$. The value of
$\varphi_0$ is stable to about eight digits under changes of the integration
path and of the number of terms in \eqref{eq:gauss}.\\

\paragraph{\bf{Other spacings.}}
The mirror symmetry $R$ corresponds to $\varphi\mapsto-\varphi$, so the two
sheets can only match if $\varphi_0=0$. This is not the case for the
following values of $H$:
\begin{center}
\begin{tabular}{lccccc}
\toprule
$H$ & $0.20$ & $0.25$ & $0.30$ & $0.40$ & $0.50$\\
\midrule
$\varphi_0/\varphi_c$ & $-0.135$ & $-0.190$ & $-0.257$ & $-0.447$ & $-0.889$\\
\bottomrule
\end{tabular}
\end{center}
For $H=0.6,\,0.7,\,0.8,\,0.9$ no end was found on the segment; these cases
were not analysed further.

\subsection{Surfaces of higher genus.}
Let $k\ge1$. In the plane $z=0$ take the arcs
$\{\mathrm e^{\mathrm{i}\theta}:2j\pi/k\le\theta\le(2j+1)\pi/k\}$, $0\le j<k$, and join
their end points by the $k$ diameters through them. Let $A$ be an annulus-type
minimal surface bounded by this contour and by the unit circle at height $H$,
and assume that $A$ is invariant under the reflections in the $k$ vertical
planes that bisect the arcs. The half-turn about any of the diameters extends
$A$ across all of them, and the result is a minimal surface $S_k$ bounded by the
three circles. For $k=1$ this is the surface of the preceding sections.\\

\paragraph{\bf{Genus.}}
For $k\ge2$ the inner boundary curve of $A$ passes $k$ times through the origin,
so the image of $A$ has Euler characteristic $0-(k-1)=1-k$. The two copies meet
in the union of the $k$ diameters, which is contractible. Hence
\[
  \chi(S_k)=2(1-k)-1=1-2k .
\]
The surface $S_k$ is orientable: the products of two of the reflections preserve
the orientation of $A$ (see the proof of the proposition below), so the half-turns
about the different diameters induce the same orientation on the second copy.
Since $S_k$ has three boundary curves, its genus is $k-1$. The surfaces $S_k$ correspond in this way to the Costa surfaces
\cite{Hoffman90}. The surface $S_k$ is not invariant under all rotations
about the $z$-axis, so it generates a continuous family of minimal surfaces with
the same boundary.

\begin{figure}[ht]
  \centering
  \includegraphics[width=0.84\linewidth]{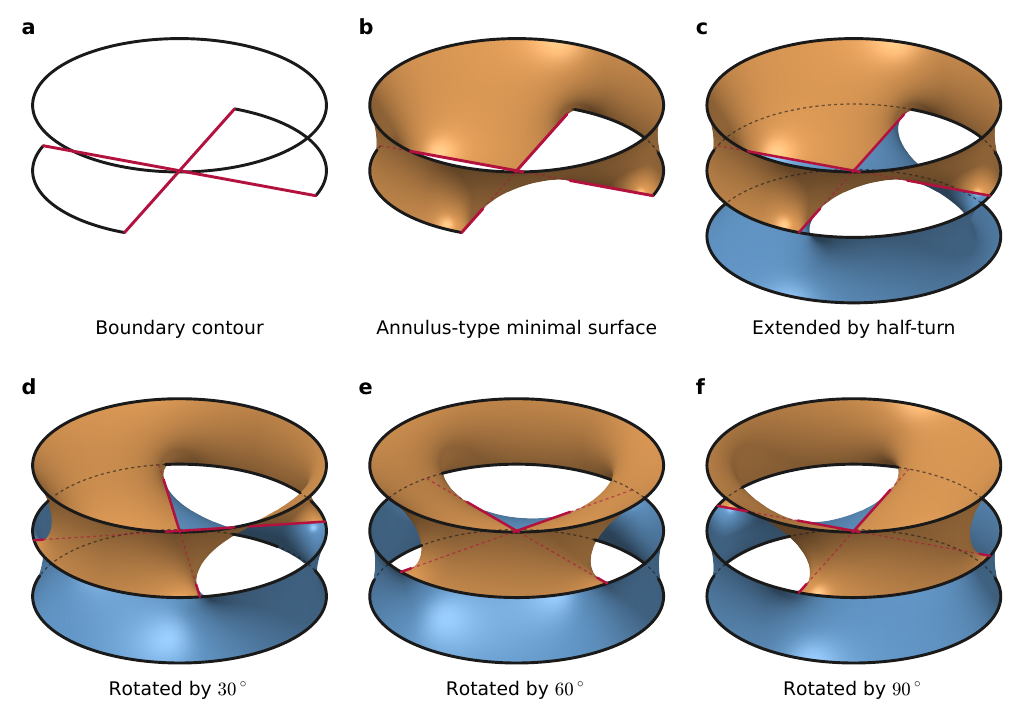}
  \caption{The surface $S_2$ of genus one for $H=\tfrac12$: (a) boundary
  contour, (b) the annulus-type surface $A$, (c) extension by a half-turn,
  (d)--(f) rotations about the axis.}
  \label{fig:genus-one}
\end{figure}

\begin{figure}[ht]
  \centering
  \includegraphics[width=0.84\linewidth]{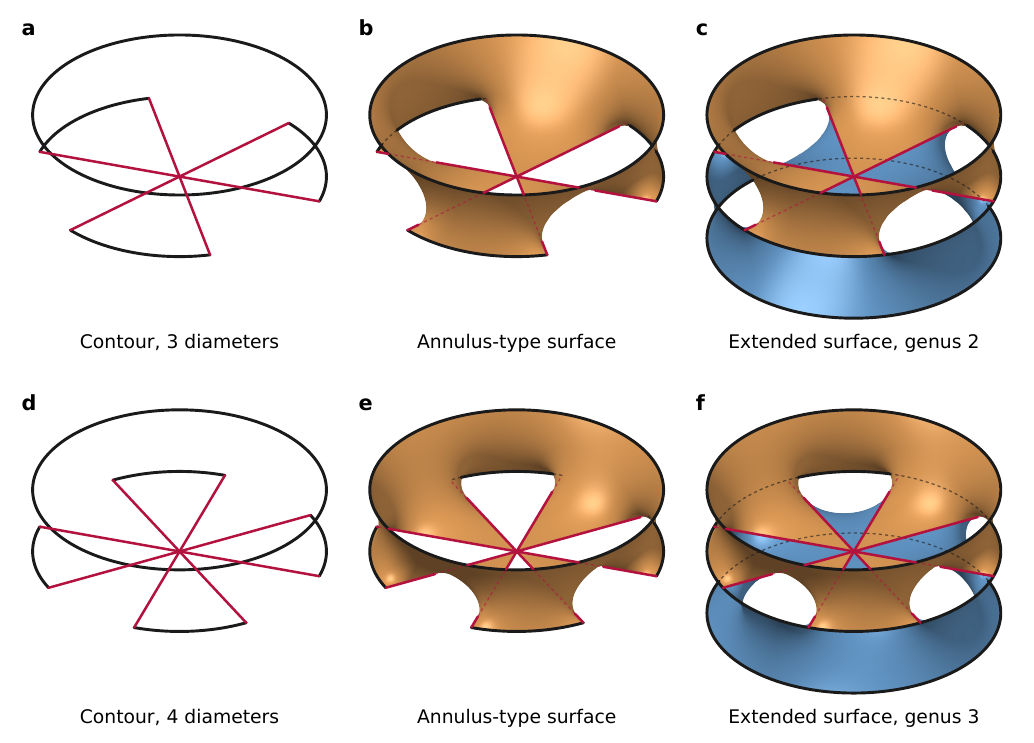}
  \caption{The surfaces $S_3$ of genus two (top) and $S_4$ of genus three
  (bottom) for $H=\tfrac12$.}
  \label{fig:higher-genus}
\end{figure}

\paragraph{\bf{Formula.}}
Let $\sigma=\tau^k$, where $\tau$ is now a conformal parameter of $A$, and define
$p$ and $\zeta$ by $p=\frac12(\zeta+\frac1\zeta)$ and
$\sigma=\frac{p+\mathrm{i} d}{p-\mathrm{i} d}$. With $c=kH/\log(1/\rho)$ the surface is
\[
  z=\frac ck\log|\sigma|,\qquad
  x+\mathrm{i} y=\mathrm e^{\mathrm{i}\pi/2k}+\frac c{2k}\left(\int_{\mathrm{i}}^{\zeta}g\,
  \frac{\mathrm{d}\sigma}\sigma-\overline{\int_{\mathrm{i}}^{\zeta}\frac1g\,
  \frac{\mathrm{d}\sigma}\sigma}\,\right),
\]
\begin{equation}\label{eq:gaussk}
  g=-\mathrm{i}\,\frac{\zeta^2-1}{(p^2+d^2)^{1/k}\,\zeta^{1-1/k}}\,
  \exp\Bigl(\,\sum_{n\ge0}a_n\zeta^{-2n}
  +\sum_{n\ge1}\beta_n\bigl(\sigma^n+\sigma^{-n}\bigr)\Bigr).
\end{equation}
Here $\operatorname{Im}\zeta\ge0$ and $1\le|\sigma|\le1/\rho$ describe one of the
$k$ congruent pieces of $A$, and the other pieces are obtained by continuation
around $|\sigma|=1/\rho$. The point $\zeta=\infty$ corresponds to the origin. For
$k=1$ this reduces to \eqref{eq:surface} and \eqref{eq:gauss}. For $H=\tfrac12$
we found
\begin{center}
\begin{tabular}{cccccc}
\toprule
$k$ & genus & $\chi$ & $\rho$ & $d$ & $c$\\
\midrule
$2$ & $1$ & $-3$ & $0.265563$ & $0.843576$ & $0.754202$\\
$3$ & $2$ & $-5$ & $0.153204$ & $1.042500$ & $0.799581$\\
$4$ & $3$ & $-7$ & $0.088959$ & $1.215726$ & $0.826590$\\
$5$ & $4$ & $-9$ & $0.051511$ & $1.380726$ & $0.842900$\\
\bottomrule
\end{tabular}
\end{center}
For $k=2$, to eight decimals, $\rho=0.26556259$ and $d=0.84357640$, with the
coefficients
\begin{center}
\begin{tabular}{rrrcrr}
\toprule
$n$ & $a_n$ & $\beta_n$ && $n$ & $a_n$\\
\midrule
0 & $-0.78175471$ & --- && 6 & $-0.00001347$\\
1 & $0.16783483$ & $0.09089881$ && 7 & $0.00000252$\\
2 & $-0.01819463$ & $0.00663060$ && 8 & $-0.00000048$\\
3 & $0.00261771$ & $0.00027521$ && 9 & $0.00000009$\\
4 & $-0.00042565$ & $0.00000681$ && 10 & $-0.00000002$\\
5 & $0.00007412$ & $0.00000039$ && & \\
\bottomrule
\end{tabular}
\end{center}
and $\beta_6=0.00000005$. With these values the computed boundary lies within
$5\cdot10^{-6}$ of the prescribed circles.\\

\paragraph{\bf{Numerical checks.}}
For $k=2,3,4,5$ and $H=\tfrac12$ the annulus-type surface $A$ was also computed
on a triangle mesh, independently of \eqref{eq:gaussk}. The two values of $c$
agree to about four digits. The mesh of $S_k$ is connected and orientable, has the Euler
characteristic given above and three boundary curves, and no self-intersections
were found. The surface $A$ is strictly stable for fixed boundary. The existence
of $A$ is not proved here.\\

\paragraph{\bf{Extensions of the surfaces of higher genus.}}
The following argument excludes extensions of the type of the
Costa surface for every spacing $H$.

\medskip\noindent
\textbf{Proposition.}
\emph{Let $M$ be a complete embedded minimal surface of finite total curvature,
of genus $\gamma$ and with $r$ ends, and suppose that $M$ contains $S_k$. Then
$\gamma+r\ge2k+1$. In particular, for $k\ge2$ the surface $S_k$ is not contained
in a complete embedded minimal surface of finite total curvature with genus
$k-1$ and three ends.}

\medskip\noindent
\emph{Proof.}
At each of the $2k$ end points $q_1,\dots,q_{2k}$ of the diameters, $S_k$ contains
two perpendicular horizontal directions, that of the diameter and that of the
middle circle. The normal is therefore vertical at every $q_i$.

We claim that it is the same vertical vector at all $q_i$. Let $N$ be a unit
normal field on $A$, and let $R$ be the reflection in one of the $k$ planes of
symmetry. Then $N\circ R=\varepsilon RN$ with a constant $\varepsilon=\pm1$. At a
point where this plane meets the upper circle, the tangent of the circle is
perpendicular to the plane, so $N$ lies in the plane and $RN=N$. Hence
$\varepsilon=1$. Since $R$ fixes vertical vectors, $N(Rq_i)=N(q_i)$. The group
generated by the $k$ reflections permutes the $q_i$ transitively, which proves
the claim.

The Gauss map of $M$ thus takes one value at $2k$ different points, so its degree
is at least $2k$. By the formula of Jorge and Meeks \cite{Jorge83}, the total
curvature of $M$ is $-4\pi(\gamma+r-1)$, that is, the degree equals $\gamma+r-1$.
This gives $\gamma+r-1\ge2k$. For $\gamma=k-1$ and $r=3$ it would follow that
$k+1\ge2k$, which is false for $k\ge2$. \hfill$\square$

\medskip
For $k=1$ the inequality does not exclude genus zero with three ends, but the
theorem of L\'opez and Ros \cite{Lopez91} does.\\

\paragraph{\bf{Relation to known uniqueness theorems.}}
For genus one and three ends the conclusion can be compared with the
classification of Costa \cite{Costa89,Costa91}: the only complete embedded
minimal surfaces of this type with finite total curvature are the
Hoffman--Meeks deformations of his surface. Moreover, the
Costa--Hoffman--Meeks surface of genus $k-1$ is the only one with three ends,
finite total curvature and at least $4k$ symmetries
\cite{Hoffman90,Hoffman97}. Any complete embedded extension of $S_k$
inherits the $4k$ symmetries of $S_k$ by unique continuation.\\

\paragraph{\bf{What remains open.}}
The proposition does not exclude extensions with more ends or larger genus. For
$k=2$ and genus one it requires at least four ends, which is excluded by the
conjecture of Hoffman and Meeks that $r\le\gamma+2$. In general, this conjecture
and the proposition together give $\gamma\ge k$, so an extension would have to
have larger genus than $S_k$ itself. Surfaces of infinite total curvature are
not covered either.\\

\paragraph{\bf{Numerical test along the $x$-axis.}}
The following test makes no assumption on the topology or the total curvature.
The reflection rule \eqref{eq:reflection} holds for all $k$. We use it to follow
the $x$-axis beyond $x=1$, with the parameter
\[
  \mu=\frac1{\varphi_c}\int|\mathrm{d}\log\sigma|,\qquad \varphi_c=2\arctan d ,
\]
along the axis, normalized so that $\mu=0$ at the origin and $\mu=1$ at
$(1,0,0)$. On the axis the height differential vanishes only at integers $\mu$,
and at these points the tangent plane is horizontal. Let $\mu_0$ be the parameter
of the first flat end. If a complete extension $M$ is embedded, the symmetry of
$S_k$ that maps $(x,0,0)$ to $(-x,0,0)$ and preserves $z$ extends to $M$, and
the axis is mapped to itself by $\mu\mapsto2\mu_0-\mu$. For $k\ge2$ all integers
$\mu\ge0$ are horizontal points. Therefore both of the following conditions are
necessary:
\begin{itemize}
  \item[(A)] $2\mu_0$ is an integer;
  \item[(B)] the first horizontal point after the end and its mirror image
  before the end lie at opposite values of $x$.
\end{itemize}
For $H=\tfrac12$ both conditions fail:
\begin{center}
\begin{tabular}{ccccc}
\toprule
$k$ & genus of $S_k$ & $\mu_0$ & last point before the end & first point after
the end\\
\midrule
$2$ & $1$ & $2.377$ & $2.381$ & $-4.258$\\
$3$ & $2$ & $2.156$ & $2.583$ & $-2.720$\\
$4$ & $3$ & $2.054$ & $2.784$ & $-2.155$\\
$5$ & $4$ & $2.016$ & $2.974$ & $-1.870$\\
\bottomrule
\end{tabular}
\end{center}

\paragraph{\bf{Dependence on the spacing for genus one.}}
For $k=2$ the computed solutions exist up to a maximal spacing
$H_{\max}\approx0.943$, where the curve of solutions turns back. We followed the
first branch from $H=0.12$ to $H_{\max}$ and the second one back to
$H\approx0.37$. Some values on the first branch are:
\begin{center}
\begin{tabular}{cccc}
\toprule
$H$ & $\mu_0$ & last point before the end & first point after the end\\
\midrule
$0.200$ & $2.032$ & $5.050$ & $-1.188$\\
$0.400$ & $2.192$ & $2.772$ & $-2.201$\\
$0.500$ & $2.377$ & $2.381$ & $-4.258$\\
$0.542$ & $2.500$ & $2.272$ & $-6.887$\\
$0.654$ & $3.500$ & $13.42$ & $-0.227$\\
$0.910$ & $3.500$ & $3.159$ & $-3.642$\\
\bottomrule
\end{tabular}
\end{center}
Condition (B) alone holds near $H=0.433$, where $\mu_0\approx2.24$. Condition (A)
alone holds at isolated values of $H$, and (B) fails at each of them that was
resolved; the closest case is $H\approx0.910$ in the last row. The only part of
the range that was not fully resolved is $0.85235<H<0.85240$, where $\mu_0$
varies very rapidly. This scan is numerical evidence, not a proof.

\section{Some properties of the Luo-Wan surfaces}
 The total curvature of the boundary curve \(\Gamma\) in Luo and Wan’s construction \cite{Luo26} must be strictly greater than \(4\pi\), according a result of Nitsche \cite{Nitsche73} (refined by Li-Jost \cite{Li-Jost94}).

In fact, writing
\[
\operatorname{TC}(\Gamma)=\int_\Gamma |\kappa|\,ds,
\]
one can obtain a stronger lower bound using the existence of a boundary branch point of order two.

The \(4\pi\) threshold follows directly from the theorem of Ekholm, White and Wienholtz \cite{Ekholm02}, which excludes branch points and self-intersections in minimal surfaces spanning Jordan curves of total curvature at most \(4\pi\). 
Actually, the order-two boundary branch point contributes an excess interior angle of \(2\pi\): the effective interior angle is \(3\pi\) rather than \(\pi\).
Consequently, the generalized Gauss–Bonnet formula gives
\[
\int_{\mathbb D} K\,dA+
\int_\Gamma k_g\,ds-2\pi=2\pi.
\]
Since the surface is minimal, \(K\leq 0\). Therefore,
\[
\operatorname{TC}(\Gamma)
\geq 4\pi+\int_{\mathbb D}|K|\,dA.
\]
Here the surface integral is counted with multiplicity.

Moreover, the vanishing first Dirichlet Jacobi eigenvalue implies that the total absolute Gaussian curvature is at least \(2\pi\), by the classical Barbosa–do Carmo stability criterion \cite{Barbosa76}. Thus one obtains
\[
\operatorname{TC}(\Gamma)\geq 6\pi.
\]
The following figure \ref{luo-wan-fig} shows one of their surfaces.
\begin{figure}[ht]
  \centering
    \includegraphics[width=1 \linewidth]{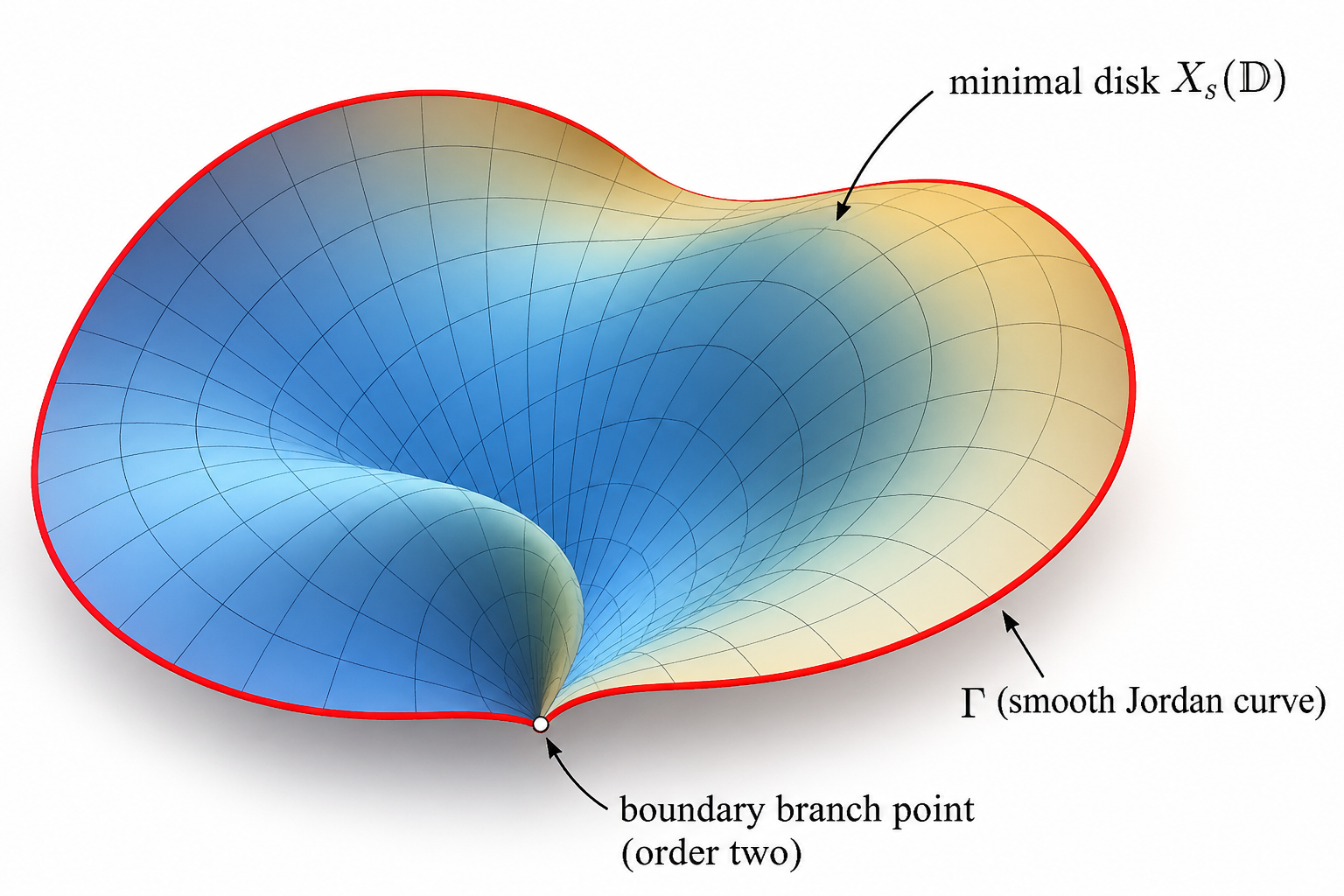} 
  \caption{An example of a minimal surface constructed by Luo and Wan.}
  \label{luo-wan-fig}
\end{figure}

\section{A single smooth Jordan curves bounding infinitely many embedded minimal surfaces}
In this section, we prove our main result.
\begin{theorem}\label{thm:target}
There is a smooth Jordan curve $\Gamma\subset\R^3$ which bounds compact connected smoothly embedded minimal surfaces $\Sigma_m$ for all sufficiently large integers $m$, with
\[
\partial\Sigma_m=\Gamma,\qquad \chi(\Sigma_m)=-1-2m.
\]
In particular there are infinitely many distinct embedded surfaces, regular up to their common boundary. The surfaces are orientable and have genus $m+1$.
\end{theorem}

We have two routes for the proof of this result. 
Section~\ref{sec:support} gives a short conditional deduction of Theorem~\ref{thm:target} from a general construction of Kapouleas, first announced in \cite{Kapouleas05} and stated as Theorem~3.1 in \cite{Kapouleas11}. That reference outlines the proof and attributes the full argument to a paper in preparation, so we keep this implication explicitly conditional. The remaining sections prove the theorem for the present configuration without using the announced general theorem. The only substantial external input is White's bridge principle \cite{White94a,White94b}. 

\begin{figure}[ht]
\centering
\includegraphics[width=.47\textwidth]{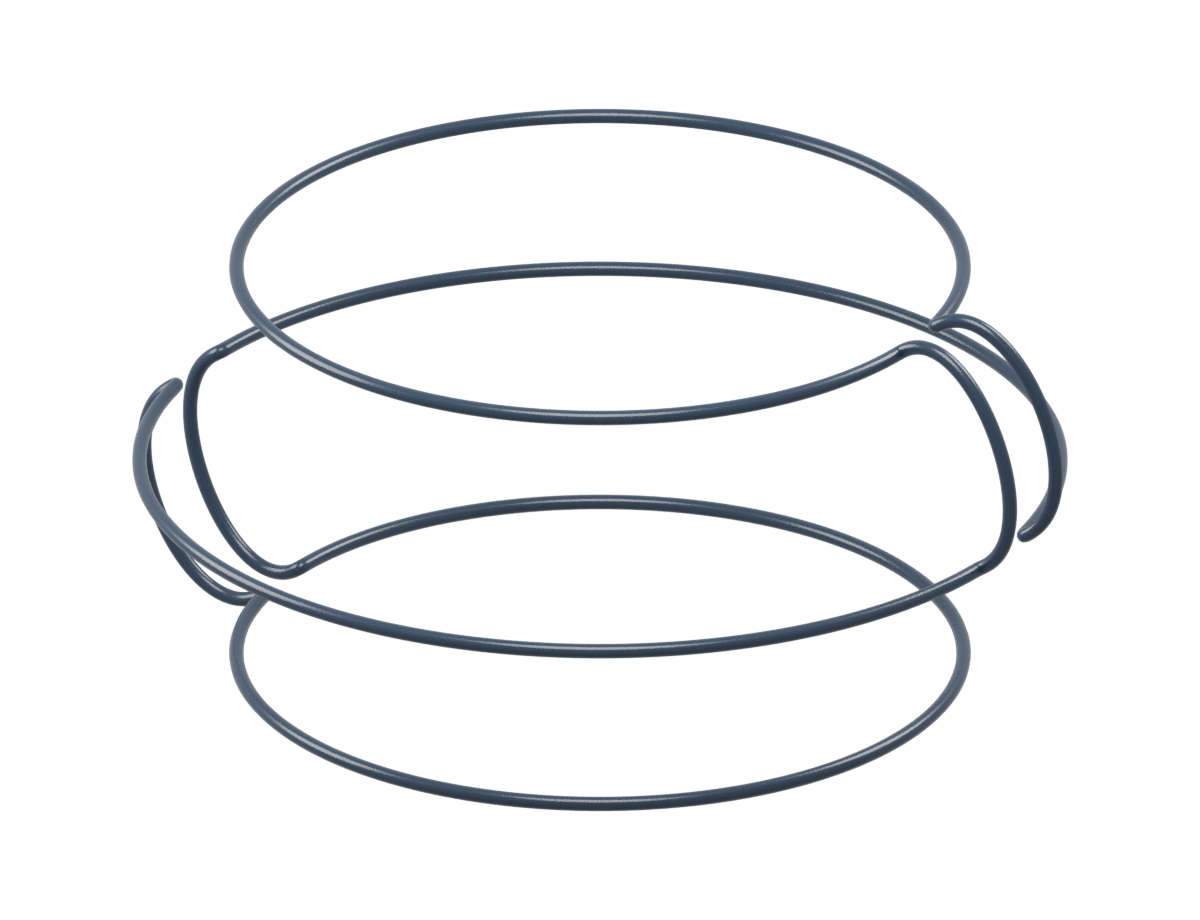}\hfill
\includegraphics[width=.47\textwidth]{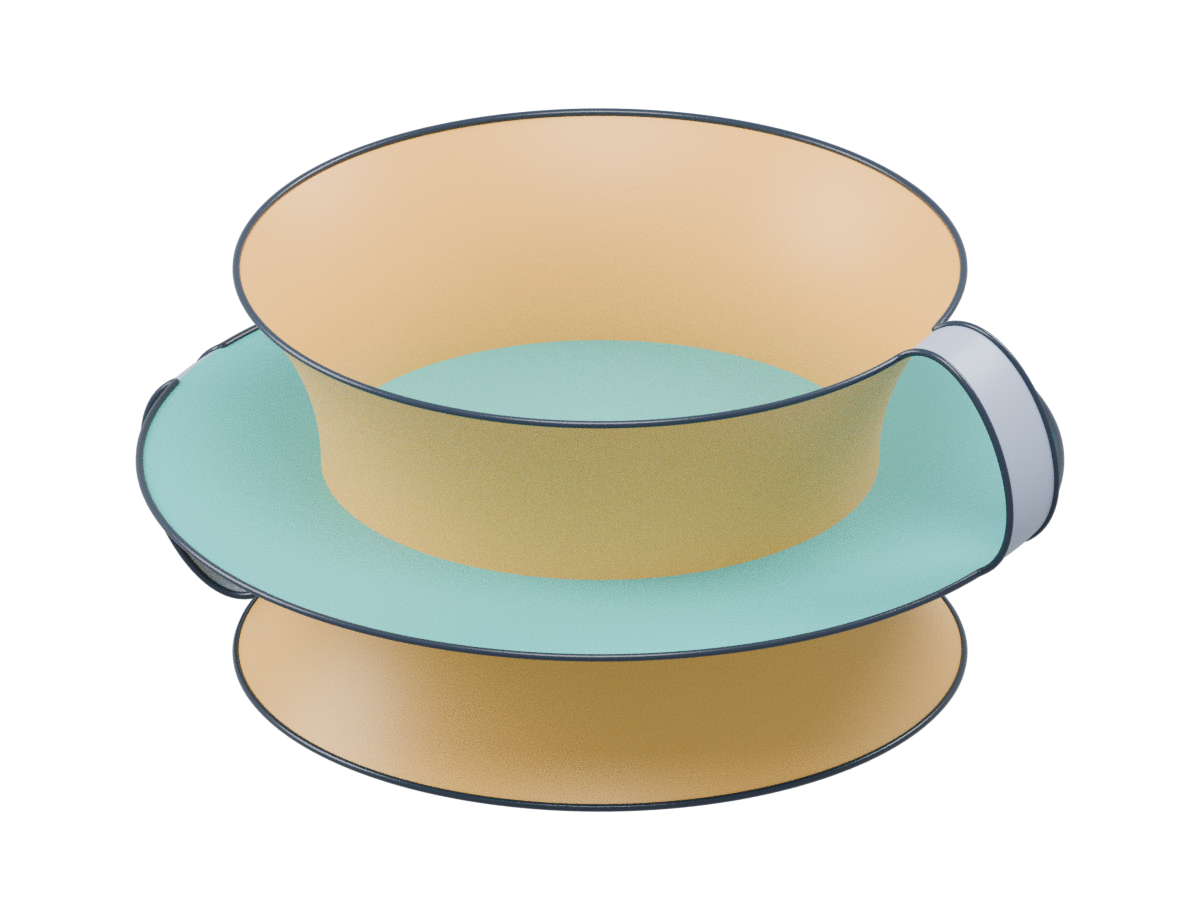}
\caption{The boundary (left) and its disk--catenoid support with two bands (right). The left image is a rounded geometric band sum. The exact limiting support is obtained using White's bridge principle; the rendered bands themselves are not minimal.}
\label{fig:boundary}
\end{figure}

\subsection{A strictly stable immersed support and the conditional shortcut}\label{sec:support}

Fix $0<h<\pi/(2\sqrt2)$ and $R_d>\cosh h$. Let
\begin{align*}
P&=\{(x,y,0):x^2+y^2\le R_d^2\},\\
C&=\{(\cosh u\cos s,\cosh u\sin s,u): |u|\le h,\ s\in\R/2\pi\mathbb Z\}.
\end{align*}
They meet at the waist circle $\mathcal C_0=\{(\cos s,\sin s,0)\}$, orthogonally and away from the three boundary circles.

With our convention $J=\Delta+|A|^2$, the Jacobi form of a minimal surface is
\[
Q(u,u)=\int(|\nabla u|^2-|A|^2u^2)\dd A.
\]
The disk is strictly Dirichlet stable. For the catenoid the metric is $\cosh^2u(\dd u^2+\dd s^2)$ and
\[
Q_C(f,f)=\int_{-h}^h\int_0^{2\pi}
(f_u^2+f_s^2-2\operatorname{sech}^2u\,f^2)\dd s\dd u.
\]
The Dirichlet Poincar\'e inequality in $u$ yields strict positivity since $(\pi/(2h))^2>2$.

Let $\mathcal R(x,y,z)=(x,-y,z)$ and put $D=R_d-\cosh h>0$. Use the explicit bridge axes
\[
\gamma_+(t)=(R_d-Dt,0,ht),\quad
\gamma_-(t)=-\gamma_+(t),\qquad 0\le t\le1.
\]
Their interiors miss $P\cup C$: for $0<t<1$ the first has $z>0$ and $x>\cosh h\ge\cosh z$, and the second is its negative. The inward-pointing direction of the positive bridge at the disk is $(-D,0,h)$, which makes the angle $\arctan(h/D)>0$ with the inward tangent half-plane of the disk, measured in the plane normal to the boundary tangent. At the upper catenoid endpoint the direction from the endpoint into the bridge is $(D,0,-h)$, whereas the catenoid's inward conormal is proportional to $(-\sinh h,0,-1)$. Their determinant in the $(x,z)$-plane is $-D-h\sinh h\ne0$. At the negative bridge the same checks follow by central inversion. In particular at both ends the bridge--surface opening angle is strictly between $0$ and $2\pi$, as required in White's bridge principle (indeed here the axes are transverse even to the full tangent planes). The endpoints have unique preimages, the axes are disjoint, and both are a positive distance from $\mathcal C_0$. They are fixed pointwise by $\mathcal R$.

\begin{proposition}[Fixed bridged support]\label{prop:bridge}
For every $\delta>0$ and fixed $k$, sufficiently thin symmetric bridges give a compact connected strictly stable minimal immersion $W$ whose boundary is a single smooth Jordan curve $\Gamma$. Its only double locus is a transverse closed curve $\mathcal C$ with two labeled preimages. It is $\mathcal R$-invariant, and near $\mathcal C_0$ the two sheets and intersection curve are $C^k$-close to the reference configuration within $\delta$. The abstract support is nonorientable, with Euler characteristic $-1$.
\end{proposition}
\begin{proof}
We use the minimizing, strictly stable version of White's bridge theorem \cite[Theorems 2.2--2.3 and Sections 5.1--5.2]{White94a}. Its hypotheses in the constant-support case are a compact smooth strictly stable minimal submanifold with boundary, a smooth joining arc meeting the submanifold only at its two boundary endpoints and making a nonzero angle with the inward tangent half-plane there, and a sequence of nicely shrinking bridges with that axis (in the sense of \cite[Theorem 1.1]{White94a}). In a suitable neighborhood, the minimizing surfaces then have the band-sum topology, converge smoothly to the old support away from the arc, and for small width are unique minimizers and strictly stable. White obtains the needed local minimizing neighborhood from strict stability, not from global minimizing in Euclidean space. His extension to a general ambient metric and to an immersed support is essential here. We use rectifiable flat chains modulo two, explicitly allowed in the conventions of \cite{White94a}; hence the area functional and boundary do not impose an orientation on the band sum. Section 5.1 of that paper restricts the band orientation only for orientation-dependent integrands, which ordinary area is not. Both input supports (before either band, and after the first band) in fact admit orientations; the output after the second band need not. The second variation on a one-sided immersion is that on normal-bundle sections, not that on all scalar functions on its orientable double cover. Only the strictly stable case is needed; the extension of the bridge principle to unstable surfaces of nullity zero is in \cite{White94b}. Here are the details that are important when the support is immersed.\\

\paragraph{\bf{The abstract ambient space.}}
More generally, let $X:S\to\R^3$ be the current compact immersed support and assume that the bridge axis $\gamma_+$ or $\gamma_-$ meets its image precisely at the two uniquely labeled boundary points, transversely. Choose a reflection-invariant Riemannian metric on $S$ by averaging an arbitrary one, and use its inward collar to extend $S$ and the involution across the boundary. Smoothly extend $X$ to this collar and average the extension with its reflected extension, namely $\bigl(X_{\rm ext}(p)+\mathcal R X_{\rm ext}(\widetilde{\mathcal R}p)\bigr)/2$. It agrees on $S$ with $X$ and its first jet there; by compactness, after shrinking the added collar it is still an immersion. No minimality on the added collar is required. Take the normal bundle to this extended immersion and an invariant open neighborhood $N$ of its zero section. The map
\[
\Phi:N\longrightarrow\R^3,\qquad (p,v)\longmapsto X(p)+v
\]
has invertible derivative along the zero section. Shrink the neighborhood so that $\Phi$ is a local diffeomorphism and use the smooth flat metric $\Phi^*g_{\R^3}$. The zero section $S$ is embedded in $N$, with exactly its original area form and second variation. In particular different preimages of the double circle are \emph{not} identified. These constructions use the normal line bundle, not a choice of its trivialization.

Take a small reflection-invariant Euclidean open neighborhood $V$ of the bridge axis in $\R^3$. By compactness, unique preimages at its endpoints and avoidance of all other sheet points, its inverse image in the chosen thickening can be made to lie in two disjoint endpoint coordinate neighborhoods on which $\Phi$ is injective, with disjoint images. Indeed, first choose the endpoint coordinate neighborhoods; the complementary compact part of the zero section has positive distance from the axis, so one may shrink $V$ and the normal thickness there. Glue $N$ to $V$ along $\Phi^{-1}(V)$ by $\Phi$. The overlap is open in both spaces and the identification graph is relatively closed in $N\times V$: a limiting pair $(p,y)$ in that product satisfies $\Phi(p)=y\in V$ and is therefore an identified pair. For the separation assertion, choose the added collars and the two endpoint neighborhoods first; their closures can be taken in local inverse charts, and the complementary compact part of the extended zero section has positive distance from the arc (one may first shorten the added collars by transversality). Choose $V$ and the normal thickness so that no other points in $N$ map into $V$. The two endpoint image neighborhoods are disjoint, so $\Phi:\Phi^{-1}(V)\to V$ is injective, with open image. The quotient map from $N\sqcup V$ is open, and its equivalence relation is relatively closed (the diagonal together with the graph just described and its transpose). Two inequivalent points therefore have disjoint saturated open neighborhoods. It follows that exactly these identifications, with no others, give a Hausdorff, second-countable smooth three-manifold with local isometry $\widehat X$ to $\R^3$. This is the thickening in Section 5.2 of \cite{White94a}. The lift of reflection on the normal bundle is $(p,v)\mapsto(\widetilde{\mathcal R}p,\mathcal Rv)$, where $\widetilde{\mathcal R}$ is the involution of the abstract support. It agrees with the reflection on $V$, so gives an isometric involution $\widehat{\mathcal R}$.

\emph{Equivariant nicely shrinking bridges.}
For the positive axis a convenient containing surface near the arc is parametrized by
\[
(t,v)\longmapsto
\left((1-t)\sqrt{R_d^2-v^2}
+t\sqrt{\cosh^2h-v^2},\ v,\ ht\right).
\]
Its two end curves are exactly the relevant boundary arcs, and reflection sends $(t,v)$ to $(t,-v)$. Use the negative of this chart for the negative axis. In each chart use longitudinal coordinate $l=t\sqrt{D^2+h^2}$ along the axis; the transverse derivative at $v=0$ is a unit vector orthogonal to the axis. At each end the bridge sheet and the extended old surface meet along their common boundary arc, transversely in the plane normal to that arc. Indeed a local defining function for the extended old surface vanishes on the end arc, and its $l$ derivative is bounded away from zero in a sufficiently small endpoint chart, by the strict transversality checked above. Integration in $l$ shows that the interior of a sufficiently thin bridge misses the old surface there. Away from the ends use positive compact separation from the axis. Thus the bridge itself, not just its axis, has the required incidence property.

Here is an explicit choice of rounded, symmetric strips. In scaled planar coordinates $(l,v)$ at a left endpoint use the closure of the region $0<l<U(|v|)$, where $U=+\infty$ for $0\le |v|\le1$, $U(v)=\log(1/(v-1))$ for $1<v<1+\epsilon_0$, and $U$ is smoothly decreased to zero, flat at an outer edge $v_0<2$. For example multiply the logarithm on $1<v<2$ by a smooth nonincreasing cutoff which is one near 1, positive until $v_0$, and zero from $v_0$ onwards. Take $U=0$ beyond the support. The resulting boundary, after omitting the attached interval on $l=0$, is smooth; it joins the old boundary with all jets, and the two sides are $v=\pm(1+e^{-l})$ for large $l$. This is precisely a skillet handle profile as in \cite[Section 1]{White94a}, with its reflection symmetry. Use the reflected longitudinal profile at the other end. In the actual chart scale both endpoint profiles by a small number $w$; between fixed fractions of the axis length cut the exponentially small deviations of the two straight sides $v=\pm w$ smoothly to zero. This defines a topological rectangle, with smooth symmetric band-summed boundary, attaching along the two specified end arcs. The same construction is performed through the incident endpoint charts in the auxiliary ambient space.

To check the blow-up condition, the geometric width $w_{\rm geom}$ of the bridge satisfies $c w\le w_{\rm geom}\le C w$: the middle is a straight strip in these coordinates up to smooth chart error, and the transverse size everywhere is at most $Cw$. In any sequence of blowups about points of the bridge, pass to a subsequence so that $w_{\rm geom}/w$ has a positive finite limit. If a rescaled distance to an endpoint stays bounded, the chart converges to its affine first jet and the scaled boundary difference converges smoothly on compact sets to the prescribed skillet boundary, with the old tangent half-plane attached at its edge. Its axis makes the required nonzero angle with that half-plane. If both rescaled distances diverge, the exponential profile and all its scaled derivatives converge to the parallel straight sides; the old boundary and endpoint transitions escape to infinity in the blowup. If the width normalization rescales either model by a fixed constant, the conclusions of White's model theorems are unchanged by this Euclidean similarity (in particular the strip need not be of unit width). This checks the nicely shrinking condition used in the proof of White's Theorems 2.2--2.3, which require exactly these smooth model limits. There is no symmetry assumption on the chosen minimizer yet, just on its boundary and the lifted bridge. The second bridge may use the same end arcs, since the first bridge leaves the boundary untouched there.

\paragraph{\bf{Minimality, stability and symmetry.}}
Apply White's theorem in the thickening to the embedded zero section with these bridges. It gives an embedded strictly stable surface $T_w$ in a fixed open neighborhood $U$ of the zero section and the arc, with the band-summed boundary, diffeomorphic to the attached strip with the old support, converging in position to that union (in particular its image is contained in any neighborhood of the limiting union for sufficiently small width), and smoothly converging away from the axis. White's Theorem 2.2(3) even gives the rate $O(w)$ for the position, but only the convergence is used below. The unoriented minimizing and ambient-manifold versions used here were specified above. To see specifically that the uniqueness and strict-stability conclusion of Theorem 2.3 also applies in the thickening, use the argument of that theorem in the ambient charts of Section 5.2 of \cite{White94a}: away from the endpoints and strip a normalized difference of two minimizers, or a normalized zero-boundary Jacobi field, would limit to a nonzero Dirichlet Jacobi field on the old strictly stable support. The position and regularity conclusions of Theorem 2.2 localize the maximum of the normalized field to the bridge scale in the remaining case. There the ambient metric in rescaled smooth charts tends to the Euclidean metric and the blowup is the flat strip or the skillet minimal surface. The bounded zero-boundary Jacobi field contradiction of White's model theorems and his proof of Theorem 2.3 is unchanged. This is a local blowup argument in the embedded auxiliary ambient space; it does not identify coincident image points of the old immersion. The uniqueness assertion is uniqueness among the minimizers in $U$. It is enough here: since $U\cap\widehat{\mathcal R}(U)$ contains the compact limiting union, $T_w$ is contained in this intersection for sufficiently small $w$. Its reflection then lies in $U$, has the identical mod-two boundary and the identical minimizing area. Uniqueness implies $\widehat{\mathcal R}(T_w)=T_w$. In applying position convergence here, choose a relatively compact open neighborhood of the compact zero section plus arc whose closure is in $U\cap\widehat{\mathcal R}(U)$; the convergence is in the auxiliary manifold, before projection. The restriction of $\widehat{\mathcal R}$ to the embedded $T_w$ is an abstract smooth involution, including at the boundary, and the projection intertwines it with $\mathcal R$. No global uniqueness of the immersed minimizer in $\R^3$ is being asserted. Projection by the local isometry $\widehat X$ yields a strictly stable minimal immersion: variations of its abstract normal bundle are exactly those of $T_w$ in the auxiliary metric, so their Dirichlet second variations agree, even when the projected map is one-sided. This is a statement about normal sections, not about variations of a mod-two sum after identifying intersecting sheets.

After the first attachment the second axis is still admissible. Outside small neighborhoods of its endpoints this follows from positive separation from the old support and first bridge and the position convergence of the projected support. Near the unchanged endpoints, the first bridged support is a single embedded graph, converging smoothly up to the old boundary. A defining function in each of these fixed coordinate charts therefore has derivative of fixed nonzero sign along the negative axis, by the original strict angle inequalities. It is zero at the endpoint and nowhere else on that short part of the axis. The endpoints have unique preimages, by the same convergence and separation. This also supplies transversality of the containing bridge sheet near its end arcs. Thus all the hypotheses of White's theorem apply again, now to the first strictly stable bridged immersion. The second application of White's theorem therefore preserves the equivariance and strict stability.\\

\paragraph{\bf{Double locus and topology.}}
In a fixed cylinder about $\mathcal C_0$, the two original sheets are graphs over the disk and catenoid collars. The same holds for the new sheets by smooth convergence. In cylindrical coordinates the pair of simultaneous graph equations can be written
\[
z=f_w(r,\varphi),\qquad r=\cosh z+g_w(\varphi,z).
\]
Use a fixed small square $|z|,|r-1|\le d$ in the meridional plane; choose $d$ so that $|\sinh z|<1/4$ and $\cosh d-1<d/4$. For sufficiently small smooth graph errors the map $(z,r)\mapsto(f_w(r,\varphi),\cosh z+g_w(\varphi,z))$ carries the square into its interior and has Lipschitz norm less than $1/2$ in the maximum norm, uniformly in $\varphi$. Thus there is exactly one simultaneous solution for each $\varphi$, and the implicit-function theorem gives smooth dependence and transversality. It is a small graph over the original waist, with one labeled preimage in each sheet; the remaining nearby collars outside a smaller square have positive separation. The nearest-point identifications away from the bridge endpoints given by White's Theorem 2.2 identify the preimage cut circles with small graphs over the old circles. In particular these cuts are isotopic to the original cuts, preserving the four side labels and the band attachments. To exclude other double points anywhere, use compactness of the zero section plus bridge axis in the thickening: if pairs of distinct points project to the same Euclidean point as widths tend to zero, their lifts have converging subsequences in a preassigned compact neighborhood in the auxiliary manifold. Their limits lie in the lifted zero section plus the lifted axis by the position convergence there. Distinct limits with coinciding images can occur only on the already treated double curve (the interior of the bridge and its incident endpoints have unique lifts); equal limits are excluded by local injectivity of $\widehat X$ in a fixed neighborhood. This also proves embeddedness of the projected boundary. For the second bridge the same reasoning uses the first bridged support and its own transverse intersection. Choose the first width, then the second, so the two successive $C^k$ errors near the waist sum to less than $\delta$.

Each new band attaches to two different boundary components. The first connects the disk and catenoid, and the second leaves the support connected. Hence the number of boundary components is $3-2=1$ and the Euler characteristic is $1+0-2=-1$. The smooth projected boundary is therefore a Jordan curve. We record the orientation obstruction explicitly. Orient the disk by $+\mathbf e_z$ and, temporarily, orient the uncut catenoid by the outward radial normal (the normal with positive radial component). At the positive bridge the disk's boundary tangent is $+\mathbf e_y$ and the top catenoid's is $-\mathbf e_y$. At the negative bridge the disk's is $-\mathbf e_y$ and the bottom catenoid's with that same orientation is also $-\mathbf e_y$. The tangent lines at the two ends of either strip are identified by its transverse coordinate, with the same physical $\mathbf e_y$ direction. The orientations induced at the ends of an oriented strip are opposite under this identification. Thus the first band extends the stated orientations, but the second requires reversing the catenoid orientation. No continuous orientation extends over both bands on the uncut support. Since the smoothing is diffeomorphic to the band sum, $W$ is nonorientable (with one boundary component and $\chi=-1$, it is topologically a Klein bottle with an open disk removed). In contrast, after cutting along the two circles the upper and lower portions of the catenoid may be oriented independently. Orient the outer disk region by $+\mathbf e_z$, the inner disk region by $-\mathbf e_z$, the upper catenoid region by the outward radial normal and the lower one by the inward radial normal. Reversing the normal of the lower catenoid region changes its boundary tangent at the negative bridge to $+\mathbf e_y$, opposite to that of the disk. The induced orientations are then opposite at both bands, so this orientation extends over both of them. We call it the \emph{band-compatible orientation}; it shows in particular that $W^c$ is orientable.
\end{proof}

All subsequent geometry is done with this one $W$ fixed. In particular its bridge widths are not allowed to shrink with $m$.

\subsubsection{The cut support and Dirichlet-to-Neumann operator}
Cut the abstract $W$ along the two preimages of $\mathcal C$, obtaining $W^c$. On either immersion the stability form acts on sections of the normal line bundle; the two original sheet normals give consistent signed traces along the two labeled cuts. As just proved, the normal line bundle of $W$ is nontrivial. The two cuts are individually two-sided, with trivial normal lines on their collars. In fact $W^c$ is orientable, by the band-compatible orientation found in the proof of Proposition~\ref{prop:bridge}. The Dirichlet-to-Neumann construction itself only requires normal sections, so it remains valid without this observation. Both $W$ and $W^c$ have strictly positive Dirichlet forms. Indeed strict stability on compact $W$ gives $Q_W\ge c\norm{\cdot}_{H^1}^2$ on the zero-boundary normal sections (use the positive first eigenvalue and the bounded smooth curvature potential). A zero-trace section on $W^c$ glues across the two cuts with trace zero, giving a zero-boundary $H^1$ section on $W$ with exactly the same norm and form. Thus $W^c$ inherits the same coercivity and both Jacobi Dirichlet kernels vanish. This proof includes the inner disk component, which has only a cut boundary and no portion of $\Gamma$.

There are two normal traces $f=(f_1,f_2)$ along the intersection, each prescribed identically on the opposed sides of its sheet, using consistent sheet normals. Let $U_f$ solve the Jacobi Dirichlet problem on $W^c$ with these traces and zero trace on $\Gamma$. The sum $\Lambda f$ of the outward normal derivatives on the two sides of each cut satisfies
\begin{equation}\label{eq:dtn}
\ip{\Lambda f}{f}=Q_{W^c}(U_f,U_f)=Q_W(U_f,U_f)
\ge c_W\norm{f}_{H^{1/2}}^2 .
\end{equation}
Here $U_f$ is glued across the cuts with its common trace in the original normal line bundle; no matching condition on its normal derivatives is imposed. The last inequality follows from strict stability and the trace theorem. The form $\langle\Lambda f,h\rangle=Q_{W^c}(U_f,U_h)$ is bounded and symmetric on the pair of trace spaces, by the fixed-domain Poisson bound. Thus $\Lambda:H^{1/2}\to H^{-1/2}$ is an isomorphism by Lax--Milgram; its principal symbol is twice that of the positive first-order Dirichlet-to-Neumann operator, diagonal in the original two sheet trace coordinates. The transverse displacement identification $g\mapsto(g\cdot N_1,g\cdot N_2)$ is a smooth bundle isomorphism; the positivity statement is made in those trace coordinates, not in an unrelated choice of Euclidean components. Elliptic regularity gives $\Lambda^{-1}:H^s\to H^{s+1}$ for fixed $s$. Since the two sheet normals form a basis of the transverse plane, every pair of common normal traces is realized by a unique common transverse displacement $g$ of the intersection. This observation supplies the unbalancing mechanism.

\begin{corollary}[Short conditional route]\label{cor:conditional}
Assume that the fixed-boundary desingularization theorem announced in \cite[Theorem 3.1]{Kapouleas11} holds for $W$, and that the surfaces it produces have the following two properties as the number of periods tends to infinity.
\begin{enumerate}
\item[\textup{(A)}] Outside every fixed tube about $\mathcal C$ they are normal graphs over the fixed support, with boundary $\Gamma$ and with $C^1$ norm tending to zero.
\item[\textup{(B)}] Inside some tube about $\mathcal C$, of radius independent of the number of periods, they are embedded, and near the edge of that tube their four wings are the graphs in \textup{(A)}.
\end{enumerate}
Then Theorem~\ref{thm:target} follows.
\end{corollary}
\begin{proof}
All geometric assumptions of the announced theorem (compactness, absence of triple points, transverse intersection disjoint from the boundary) hold. Both nondegeneracy assumptions are exactly the Dirichlet triviality just proved, interpreted on the normal line bundle. The discussion immediately after \cite[Theorem 3.1]{Kapouleas11} explicitly permits one-sided components of the system, with possible restrictions on half-period counts. In our case each cut circle has a periodic labeled four-ray frame, so taking an integer number $m$ of complete Scherk periods entails no monodromy restriction. The Dirichlet boundary condition fixes $\Gamma$.

Here is the additional global embedding check required for this implication. Fix a sufficiently small tubular radius $d>0$ about $\mathcal C$. By Proposition~\ref{prop:bridge}, the immersion restricted away from this tube is an embedding, including along $\Gamma$; on any compact set at distance at least $d/2$ from $\mathcal C$ its different nonlocal pieces have positive separation, and its local charts are embedded graphs. Consequently a sufficiently small $C^1$ perturbation on those fixed cut pieces is embedded there, by the openness of embeddings of a compact manifold with boundary in the $C^1$ topology. By assumption (A) the exterior part of the constructed surface is such a small graph over the cut support, including on the fixed annular part of the wing collars.

Choose $d$ smaller than the radius of the tube in assumption (B). The part of the surface inside the tube of radius $d$ is then embedded, and the exterior graph begins at a fixed positive distance from $\mathcal C$. On an overlapping annulus the four labeled wings and the exterior are the same joined graphs, and outside the smaller tube the preceding compact embedding argument applies to the whole perturbed cut support and these graph collars. There can therefore be no two distinct preimages of a point: a point in the smaller tube belongs only to the embedded piece in (B), and a point outside it belongs to the embedded graphical complement. Smooth joining along the interfaces gives an embedding globally. This reasoning does not use any of the estimates developed for our independent construction. Properties (A) and (B) are what one expects from the construction outlined in \cite[Sections 5--8]{Kapouleas11}, but we list them as hypotheses since they are not part of the statement of the theorem. Definition 1.3 there asserts embedding only for the replacement piece and describes the exterior as a small perturbation, and the varifold convergence stated in the theorem would not by itself give global embedding.

The cut does not change Euler characteristic. A straight Scherk period compactified by four end circles has Euler characteristic $-2$; inserting its $m$-fold covering changes the characteristic by $-2m$. In cyclic order the Scherk end normals agree with the band-compatible orientation of $W^c$ (the opposing disk rays have opposite normals, as do the opposing catenoid rays). Thus the resulting surface is orientable and has one boundary component, with $\chi=-1-2m$ and genus $m+1$; it is connected since the Scherk piece meets every component of the cut support. This calculation uses the topology of the replacement, not a genus bound inferred from convergence.
\end{proof}
This shortcut reduces the existence question to an announced theorem, conditional on its full proof and on properties (A) and (B). The rest of the paper gives an independent proof for the present configuration.\\

\paragraph{\bf{Scope of the required special case of the announced theorem.}}
For this application it is unnecessary to prove the general construction for arbitrary ambient three-manifolds, arbitrary numbers of double curves, indefinite exterior Dirichlet forms, or nontrivial permutations of the four rays. The proof in \cite[Sections 7--8]{Kapouleas11} uses seven types of local dislocations, a longitudinal-difference spectral estimate, and a final phase-family argument to remove the remaining constant longitudinal obstructions. None of these full general assertions is taken as an input here. The following special-case replacements explain the strategy and its scope.
\begin{enumerate}
\item Strict Dirichlet stability of the fixed support and the cut support gives both of the needed exterior inverses; \eqref{eq:dtn} proves the unbalancing mechanism in the spaces of normal sections, including the one-sided uncut support. The nonlinear exterior Dirichlet problem and its moving collar estimates are treated in Section~\ref{sec:exterior}.
\item The reference bending error is removed by a periodic solution on one Scherk period, two transverse rotations and a large fixed radial cutoff; the resulting weak cutoff error has a small coefficient. Thus the four extra wing-decay parameters of the general exponentially weighted construction need not be introduced. Section~\ref{sec:reference} gives the bounded periodic solve and the required weak cutoff estimate.
\item In place of the longitudinal-difference statement of \cite[(8.21)]{Kapouleas11}, we prove the reduced-energy inequality \eqref{eq:slow}. It uses the unscaled adjacent-cell difference rather than the physical derivative (which has an additional factor of order $a^{-1}$). The threshold defining a near-null reduced vector can depend on the fixed support and on the chosen frequency filter. No assertion about a physical-derivative bound for all eigenfunctions in a fixed spectral window is required.
\item On the reflected resolution the axial moment and axial scale parameter are odd under $j\mapsto-j-1$. Their sum around the double curve is zero. In particular the constant axial source is excluded, not merely projected out of the equations at the end. This is precisely why the phase-family argument following \cite[(8.25)]{Kapouleas11} is unnecessary in our setting. The final first variation is shown to vanish on the entire test space by reflection invariance, rather than only on a subspace orthogonal to an unsolved axial obstruction.
\end{enumerate}
This gives a special-case alternative to the analytic outline, not a proof of its full general estimates in their original exponentially weighted norms. The remaining substantive estimates are the quantitative moved-support and chart comparisons in the actual initial family; they are proved in Sections~\ref{sec:exterior}--\ref{sec:reference}, with the resulting nonlinear implication isolated in Proposition~\ref{prop:closure}.

\subsection{Model geometry and choice of parameters}\label{sec:model}

\subsubsection{The model Scherk family}
Let $S_*=S_{\pi/4}$, normalized to period $2\pi$ in axial coordinate $t$, and rotated in the transverse plane so that its orthogonal asymptotic rays agree with those of the disk--catenoid. In orthogonal transverse coordinates its equation is
\[
\sinh x\sinh y=\cos t.
\]
Use the smooth family $S_\alpha$ of singly periodic Scherk surfaces for $\alpha$ in a compact neighborhood of $\pi/4$. We use the standard model properties from \cite[Propositions 5.13--5.14 and Definitions 5.15--5.19]{Kapouleas11}. The half-period $n\pi\le t\le(n+1)\pi$ is mapped by its Gauss map to a hemisphere with four equatorial points omitted. The spherical metric $d\omega$ pulls back to $(-K)g$, and the Jacobi form becomes $\int(|\nabla u|^2-2u^2)\dd\omega$. Adjacent hemispheres share two opposing equatorial arcs.

On each of the four wings there are coordinates $(t,r)$, $r\ge r_0$, in which the embedding has the form
\begin{equation}\label{eq:wingmodel}
te_t+b_i(\alpha)+r e_i(\alpha)+f_i(\alpha,t,r)n_i(\alpha).
\end{equation}
Here $e_i$ is the asymptotic ray, $b_i$ is its transverse offset, $n_i$ its oriented perpendicular normal, and $b_i(\pi/4)=0$. The graph functions, with all fixed finite derivatives used below (including angle derivatives), decay exponentially in $r$. At the orthogonal angle, $-K\asymp e^{-2r}$. These facts also follow directly by expanding the implicit equation on an end. The offset and directions are smooth in the compact angle interval.

For later differentiated comparisons we record the end calculation. Write $S=\sin\alpha$, $C=\cos\alpha$ on the first end, with transverse coordinates $X=Sr+C(b+f)$, $Y=Cr-S(b+f)$. Substitution into the bisector-coordinate equation below and multiplication by $2e^{-r}$ gives
\begin{equation*}
S^2 e^{\cot\alpha(b+f)}-C^2e^{-\tan\alpha(b+f)} 
+e^{-2r}\big(S^2e^{-\cot\alpha(b+f)}-C^2e^{\tan\alpha(b+f)}\big)
=2e^{-r}\cos t . 
\end{equation*}
Take $b=\sin(2\alpha)\log\cot\alpha$, so the constant term at $f=0$, $e^{-r}=0$ vanishes. The derivative in $f$ of the first two terms is strictly positive, uniformly in the angle interval. The implicit function theorem with variables $(\alpha,q,\cos t)$, $q=e^{-r}$, therefore gives $f=q F(\alpha,q,\cos t)$ for a smooth bounded function $F$ with bounded derivatives of each fixed order. The other three ends follow by the transverse reflections of the equation. In particular any fixed number of $t,r,\alpha$ derivatives of $f$ is $O(e^{-r})$ (uniform, also when differentiated in the dislocation angles, which act by rigid rotation on a wing). The leading term is $f=c_\alpha e^{-r}\cos t$ with $c_\alpha$ nonzero. Its Hessian has eigenvalues $\pm c_\alpha e^{-r}$, to leading order, and the graph metric tends to the identity. Thus $-K\asymp e^{-2r}$ at the orthogonal angle, with uniform constants on the compact core after using the Gauss-map parametrization.

The model dislocation $Z_{\alpha,\vartheta}:S_*\to\R^3$ rotates each pair of opposing wings by opposite angles $\pm\vartheta_i/2$, using a smooth transverse diffeomorphism equal to the identity on the central portion and to these rotations far out. The model coordinates on the wings agree exactly with \eqref{eq:wingmodel}, rotated accordingly. Write
\[
Z_{\alpha,\vartheta}(p)=T_\alpha(p)e_t+Y_{\alpha,\vartheta}(p),\qquad
Y_{\alpha,\vartheta}\perp e_t .
\]
The axial coordinate $T_\alpha$ agrees with the reference height $t_0$ on the wings and near the half-period boundaries, \emph{not necessarily on the entire core}. For completeness, a smooth family of such identifications is obtained from the implicit Scherk equation in bisector coordinates
\[
\sin^2\alpha\cosh(X/\sin\alpha)
-\cos^2\alpha\cosh(Y/\cos\alpha)=\cos t.
\]
The full gradient of the defining function is nonzero on the surface for $\alpha$ near $\pi/4$. Near $t=j\pi$ its transverse gradient is also nonzero; on the ends use the explicit graph-coordinate identification. On the compact remaining portion transport by a vector field solving the differentiated level-set equation. This is one scalar affine equation for the transport field, so the local choices patch by a partition of unity. Near $t=j\pi$ choose the transport field with zero axial component, and use the prescribed end identification far out. Periodic and reflected choices (or averaging the transport equation over the two axial symmetries) preserve these properties. This yields a smooth equivariant diffeomorphism for angles near $\pi/4$, with uniformly bounded fixed-core derivatives. This distinction between $T_\alpha$ and $t_0$ is essential in Section~\ref{sec:charts}.

Here is a direct verification of the Gauss-map assertion needed for the near-null argument. In the bisector coordinates choose the normal to be the gradient of $F=S^2\cosh(X/S)-C^2\cosh(Y/C)-\cos t$, divided by its length. (This is the gradient orientation of the orthogonal equation.) For a proposed unit normal $n=(n_t,n_X,n_Y)$, set $x=|\nabla F|^2$ and
\[
 A(x)=\sqrt{S^4+S^2n_X^2x},\qquad
 B(x)=\sqrt{C^4+C^2n_Y^2x}.
\]
The inverse Gauss-map equations are
\[
 \sinh(X/S)=\sqrt x\, n_X/S,\quad
 \sinh(Y/C)=-\sqrt x\,n_Y/C,\quad
 (\cos t,\sin t)=(A(x)-B(x),\sqrt x\,n_t).
\]
Thus $x$ must solve $g(x)=(A(x)-B(x))^2+x n_t^2=1$. The function $g$ is convex: $A^2+B^2+x n_t^2$ is affine, while $AB$ is the concave geometric mean of two positive affine functions. Also $g(0)=(S^2-C^2)^2<1$ and $g(x)\to\infty$ when $n_t\ne0$. There is exactly one positive crossing with $g'(x)>0$, by convexity. The inverse above is smooth, with $t$ in the indicated open upper or lower half-period; it extends smoothly across any finite equatorial arc by the same implicit equation and a local continuous lift of $t$. At $n_t=0$, a crossing exists by the same argument unless $S|n_X|=C|n_Y|$. In that exceptional case $A-B\to0$, and convexity with $g(0)<1$ rules out a crossing. These are precisely the four limiting wing normals. On each of the two opposing arcs $S|n_X|>C|n_Y|$ the crossing has $\cos t=1$, and on the two arcs with the reversed inequality it has $\cos t=-1$. This proves the claimed half-period parametrizations and the interface identifications, including the alternating sign of $N_t$ in consecutive cells. For completeness, minimality itself also follows directly from $F$. Put $s_0=S^2$, $c_0=C^2$, $A=s_0\cosh(X/S)$, $B=c_0\cosh(Y/C)$ and $D=A-B=\cos t$ on the surface. Then
\[
 |\nabla F|^2=A^2/s_0+B^2/c_0-D^2
  =(\sqrt{c_0/s_0}A+\sqrt{s_0/c_0}B)^2>0,
\]
and $\Delta F=A/s_0-B/c_0+D$. The diagonal Hessian gives
$\operatorname{Hess}F(\nabla F,\nabla F)=A^3/s_0^2-B^3/c_0^2-D^3$. Multiplying the displayed squared gradient by $\Delta F$ yields the same expression (use $s_0+c_0=1$ and $D=A-B$), so the divergence of the unit gradient normal is zero. The Gauss map is a local diffeomorphism away from the four omitted points; since the Scherk surface is minimal, its pullback metric is $(-K)$ times the induced metric. In particular the Dirichlet energy is conformally invariant and the curvature term is exactly $2\int u^2\dd\omega$. On compact retained arcs all these identifications vary smoothly with the angle; the explicit wing estimates above give exponential decay of the area of spherical caps and of $D_{t,r}N$ uniformly in the compact angle interval.

\begin{figure}[ht]
\centering
\includegraphics[width=.84\textwidth]{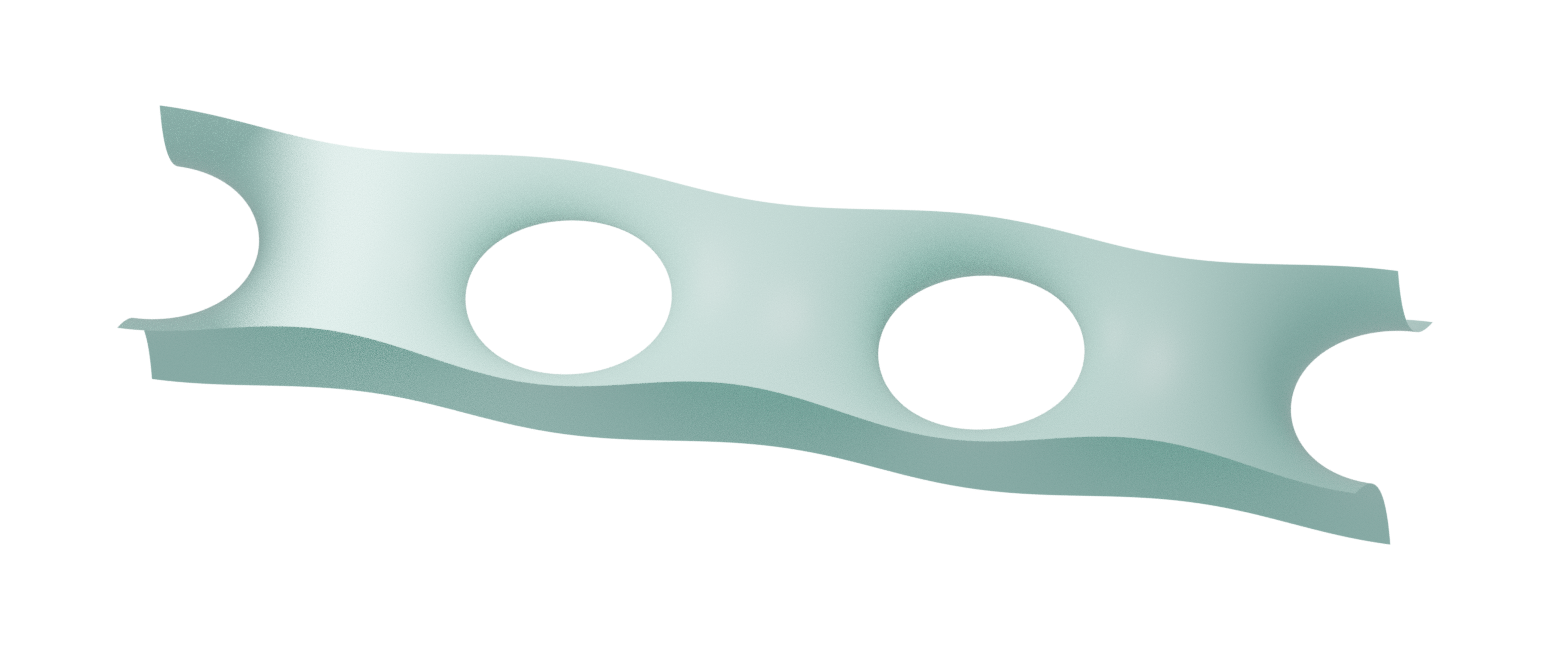}
\caption{Portion of the exact straight model $\sinh x\sinh y=\cos t$, rendered from its level set. Four wings approach the two crossing planes. The straight model is subsequently bent around the interior double circle.}
\label{fig:scherk}
\end{figure}

\subsubsection{Small parameters and conventions}
Let $\ell$ be the length of $\mathcal C$ and let $m$ be the number of complete periods. Set
\[
a=\ell/(2\pi m),\qquad n=2m.
\]
Index half-periods cyclically by $j\in\mathbb Z/n\mathbb Z$, with centers $t_j=(j+1/2)\pi$. Use the three-component normalized parameter
\[
\xi_j=(a^2\sigma_j,a\vartheta_{1,j},a\vartheta_{2,j}).
\]
The admissible ball is
\begin{equation}\label{eq:ball}
\xi=P_\eps\xi,\qquad \norm{\xi}_{\ell^2}\le M a^{3/2}.
\end{equation}
Here $M$ is fixed sufficiently small, and $P_\eps$ projects to the cyclic Fourier modes with $|e^{2\pi i k/n}-1|\le\eps$, in the reflection-equivariant subspace. Under the reflection $t\mapsto-t$, the axial parameter is odd and the two transverse parameters are even. In particular the axial mean is zero. Trigonometric interpolation at the centers yields
\[
\norm{\partial_t^q\xi}_{L^2(dt)}\le C_q\eps^q\norm{\xi}_{\ell^2},
\quad
\norm{\partial_t^q\xi}_{L^\infty(dt)}\le C_q\norm{\xi}_{\ell^2}.
\]
Write $\mu=a^{-3/2}\norm{\xi}_{\ell^2}\le M$. Constants subscripted $W$ may depend on the fixed support. Unsubscripted constants in estimates of the reference error and balancing parameters are uniform for supports locally sufficiently close to the orthogonal reference. Little-oh terms are uniform on the ball, for fixed $W,M,\eps$ and fixed cutoff radii. Fix the logarithmic height $L_a=K_0|\log a|$, with the absolute constant $K_0$ sufficiently large as specified by the cutoff estimate in Section~\ref{sec:tails}.

We use the area-gradient sign convention: $\mathcal H(F)$ is the first variation against unit normal displacement, as a functional on scalar normal variations. On a minimal immersion its derivative in height $v$ is $-Jv$, where $J=\Delta+|A|^2$. Thus the linear Hessian is positive on stable variations. All force matrices below use $-J$; reversing this convention changes their overall signs only. For nonorientable supports the same formulas mean normal-bundle sections.

\subsubsection{Order of constants and repeated letters}\label{sec:notation}
The fixed choices are made in the order of Table~\ref{tab:constants}; each may depend on the earlier ones and never on a later one. The absolute balancing constant $C_B$ of Lemma~\ref{lem:inverse} does not depend on any of them, once $R$ exceeds a fixed model threshold. Several letters are used for unrelated objects; Table~\ref{tab:letters} separates them.

\begin{table}[htbp]
\centering\small
\caption{Fixed choices, in the order in which they are made.}\label{tab:constants}
\begin{tabularx}{\textwidth}{@{}lX@{}}
\toprule
Choice & Role\\
\midrule
$M$ & size of the parameter ball \eqref{eq:ball}\\
$L$ & radial cutoff of the reference correction $v_L$ (Section~\ref{sec:reference})\\
$R>2L+2$ & radial cutoff of the source map \eqref{eq:Gexact}\\
$\delta$ & closeness of $W$ to the unbridged reference near $\mathcal C_0$\\
$W$ & the bridged support, with its two fixed bridge widths; constants $C_W$\\
$\eps$ & lattice frequency filter $P_\eps$\\
$B_1,N_0,\lambda_0$ & filling radii and near-null threshold in Section~\ref{sec:linear}; they do not enter the construction\\
$a=\ell/(2\pi m)$ & Scherk scale, taken small last\\
\bottomrule
\end{tabularx}
\end{table}

\begin{table}[htbp]
\centering\small
\caption{Letters with several meanings.}\label{tab:letters}
\begin{tabularx}{\textwidth}{@{}lX@{}}
\toprule
Letter & Meanings\\
\midrule
$R$ & $\mathcal R$ ambient reflection; $R_0(s),R(s)$ frames; $R$ source-cutoff radius; $\mathsf R$ transverse quarter-turn; $\mathcal R_{\lambda,j},\mathcal R_{R,j},\mathcal R_j$ remainders\\
$M$ & $M$ size of the parameter ball; $M_a=M_{a,\xi}$ initial surface; $\mathsf M,\mathsf M_2$ moment matrices\\
$B$ & $B_i,B_i^0,\widetilde B_i$ collar maps; $B$ adaptive truncation radius; $B_a(p)$ charts of size $a$; $B_a$ reduced source matrix; $\mathcal B$ area integrand\\
$D$ & $D$ derivative; $D=R_d-\cosh h$ in Section~\ref{sec:support}; $D$ weight in \eqref{eq:dual}; $D_j$ half-period force blocks; $\mathcal D(\alpha)$ full-period force matrix; $\mathcal D$ offset response in \eqref{eq:balance}\\
$E$ & $E_i$ desired ray directions; $E_B$ exterior beyond radius $B$; $E_{a,\xi}$ geometric error; $\mathcal E$ energy space; $\mathfrak E$ tangential extension\\
$P$ & $P$ disk in Section~\ref{sec:support}; $P,P_i$ collar perturbations; $P_j^B,P_{j,R}$ cells and patches; $P_\eps$ frequency projection\\
$C$ & $C$ constants; $C$ catenoid in Section~\ref{sec:support}; $C=\cos\alpha$ in Section~\ref{sec:model}; $C_i$ bent core map on a wing; $C_j(u)$ centerline; $\mathcal C$ double curve\\
$\eta$ & $\eta_i$ boundary displacement; $\eta_c$ reduced field with moments $c$; $\eta$ a small exponent or tolerance\\
$\ell$ & $\ell$ length of $\mathcal C$; $\ell(u)$ moment map; $\ell^2$ lattice norm\\
\bottomrule
\end{tabularx}
\end{table}

\subsection{Exterior supports and exact collar coordinates}\label{sec:exterior}

\subsubsection{Scale equation and boundary offsets}
Let $\gamma(s)$ be the double curve, parametrized by arclength mod $\ell$, and let $R_0(s)$ be an orthonormal frame mapping the axial direction to $\gamma'(s)$ and the model rays to the original sheet conormals, with crossing-angle parameter $\alpha_0(s)$. Reflection sends the transverse labels to themselves and reverses the axial direction. In fact the double curve, a small graph over the reference waist, has exactly two reflection-fixed points. Choose signed arclength based at one; $\mathcal R\gamma(s)=\gamma(-s)$. The ordered transverse conormals and their bisectors specify a periodic frame with
\[
R_0(-s)=\mathcal R R_0(s)D_{\mathcal R},\qquad
D_{\mathcal R}=\diag(-1,1,1)
\]
in the axial-first convention. The solved fields and the frame $R$ below obey the same equivariance (for a transverse vector field the corresponding action is $g(-s)=\mathcal Rg(s)$). The axial parameter is odd and $\rho$ is even; integrate $s'=\rho$ with $s(0)=0$. Then $s(\pi m)=\ell/2$ and both fixed axial points map to the two fixed points of the double curve. No rotational symmetry is required.

Fix the normal on the straight model in the orthogonal transverse coordinates $(x,y)$ with $x$ pointing outward along the disk and $y$ upward along the catenoid. For $\sinh x\sinh y-\cos t=0$ take the normalized gradient as normal: its limits on the positive and negative $x$-rays are $+\mathbf e_y,-\mathbf e_y$, and on the positive and negative $y$-rays are $+\mathbf e_x,-\mathbf e_x$. These agree after transporting by the frame with the orientations of the outer disk, inner disk, upper catenoid and lower catenoid, respectively. Section~\ref{sec:support} proves exactly the compatibility across the fixed bands. Use the resulting orientable resolution and continuous normals on its perturbations. For the straight model reflection in $t=0$ sends $N$ to $D_{\mathcal R}N$ (it preserves the defining function), and in the curved charts the same identity holds with $\mathcal R$. Thus the ambient reflection sends the chosen normal to the chosen normal at the reflected point; reflection-equivariant normal variations on the resolved surface are even scalar functions. The components of their translation moments transform by $D_{\mathcal R}$, not by an additional normal sign. On the nonorientable \emph{uncut} support all operators continue to act on sections.

Define $s$ and $\rho$ by
\begin{equation}\label{eq:rho}
s'(t)=\rho(t),\qquad \rho'(t)=\rho(t)^2\sigma(t),\qquad
\int_0^{2\pi m}\rho(t)\dd t=\ell.
\end{equation}
Since $\int\sigma\dd t=0$, let $I(t)=\int_0^t\sigma$; then the formula $1/\rho(t)=c-I(t)$ is periodic. By the lattice Fourier bound, $\norm I_\infty\le (2\pi m)^{1/2}\norm\sigma_{L^2(dt)}\le C M/a$. The two choices $c=a^{-1}+\min I$ and $c=a^{-1}+\max I$ give positive denominators for small absolute $M$ and bound the required length integral on opposite sides of $\ell$. That integral is strictly decreasing in $c$, so it determines a unique $c$ in this interval, with $\rho/a=1+O(M)$ uniformly. The integral has nonzero $c$ derivative; at fixed $a$ the solution is smooth in the parameters. Since reflection makes $\sigma$ odd, $I$ and $\rho$ are even. This solves the length constraint before the exterior boundary displacements are chosen. In physical $s$,
\begin{align}
\norm{\rho-a}_{H^1}&\le C\mu a, & \norm{\vartheta}_2&\le C\mu a,\notag\\
\norm{\rho_{ss}}_2&\le C\mu\eps+o(1), & \norm{\vartheta_s}_2&\le C\mu\eps,\notag\\
a\norm{\rho_{sss}}_2&\le C\mu\eps^2+o(1), & a\norm{\vartheta_{ss}}_2&\le C\mu\eps^2+o(1).
\label{eq:controlbounds}
\end{align}
Here and below the control estimates hold in the following differentiated form: for every fixed integer $k\ge1$,
\begin{equation}\label{eq:allcontrol}
a^{k-2}\norm{D_s^k\rho}_2\le C_k\mu\eps^{k-1}+o(1),\qquad
a^{k-1}\norm{D_s^k\vartheta}_2\le C_k\mu\eps^k+o(1).
\end{equation}
For $k=1$ the first estimate in \eqref{eq:controlbounds} is sharper and follows directly from $\rho_s=\rho\sigma$ and the mean of $\rho$ in $t$. To prove the hierarchy, set $p=\rho/a$, $f=a\sigma$. The Fourier bounds give
\[
\norm{\partial_t^q(f,\vartheta)}_{L^2(dt)}\le C_q\mu\eps^q\sqrt a,\qquad
\norm{\partial_t^q(f,\vartheta)}_\infty\le C_q\mu\sqrt a.
\]
The mean of $p$ is one, $p$ stays between fixed positive constants, and $p_t=p^2 f$. Differentiation gives
$\partial_t^k p=p^2\partial_t^{k-1}f+\mathcal P_k$,
where every summand of $\mathcal P_k$ contains at least two $f$-jets and a bounded power of $p$. Each has $L^2(dt)$ norm $O_k(a)$, by putting one jet in $L^2$ and the others in $L^\infty$. The nonzero derivatives of $p$ have supremum $O_k(\sqrt a)$. Convert to $s$ by $D_s=(ap)^{-1}D_t$ and $\dd s=ap\,\dd t$. Terms differentiating $p^{-1}$ contain an additional small jet, proving \eqref{eq:allcontrol} with the asserted uniform remainder.

We will use the following elementary scale-weighted multiplication rule repeatedly. If smooth fields $h$ on a fixed circle satisfy $\norm{h}_{H^k}\le C_k a^{1-k}$ for all required integers $k\ge0$, then
\begin{equation}\label{eq:weightedproduct}
a^k\norm{D_s^kh}_\infty\le C_k\sqrt a,\qquad
\norm{h_1h_2}_{H^k}\le C_k a^{3/2-k}.
\end{equation}
The first inequality follows from the one-dimensional interpolation bound
$\norm{u}_\infty\le C(\norm u_2+\norm u_2^{1/2}\norm{u_s}_2^{1/2})$;
the second follows by Leibniz's rule. For smooth coefficient fields on the fixed circle, multiplication preserves each scale-weighted bound. A smooth function of finitely many such small fields, after subtracting its constant and linear terms, has the product bound in \eqref{eq:weightedproduct}: the integral Taylor formula factors it into two small fields with smooth bounded coefficients, and the chain rule gives the corresponding estimates for their derivatives. This argument also applies in a finite system of smooth frames.

Let $\beta\in\R^2$ be the fixed reference bias constructed in Section~\ref{sec:reference}. To avoid any implicit circular definition use
\[
\theta=\vartheta+\rho\beta,\qquad
d_i^0(s)=\rho(s)R_0(s)b_i(\alpha_0(s)).
\]
Solve for a common displacement $g$ by the linearized conormal-defect equation
\begin{equation}\label{eq:balance}
\Lambda g=\mathcal T\theta-\mathcal D d^0.
\end{equation}
In this notation $\Lambda$ includes the pointwise normal-trace identification of the transverse plane; $\mathcal T$ is the pointwise isomorphism between pairwise angular defects and the two summed normal conormal variations. The known offset term $\mathcal D d^0$ is their linear response to the four shifted cut boundaries.

Here is the linearization, including the sign convention for the abstract operators. Let $\mathcal L$ measure the pair of summed inward conormals in the original sheet normals. For a variation with boundary vector $T+UN$, its inward conormal's normal component varies by $\partial_\mu U+A(\mu,T)$, with the sign of $A$ defined by that formula. For opposite sides of one sheet, the tangential terms cancel for a common displacement, leaving the sum of Jacobi conormal derivatives with opposite sign to the outward convention in \eqref{eq:dtn}. Projection to the perturbed transverse plane changes only the axial component to first order. Thus $\mathcal L'(g,d^0)=-\Lambda g+D^+d^0$, where $D^+$ is the linear response to the four separate boundary offsets. The desired rotations by $\pm\theta_i/2$ on the two opposite rays of pair $i$ change the summed conormal by $\theta_i\mathsf R e_i$ in the transverse plane, where $\mathsf R$ is positive quarter-turn there. In original normal-trace coordinates this is $\Theta\theta$ for a pointwise invertible signed diagonal map $\Theta$. Set $\mathcal T=-\Theta$, $\mathcal D=-D^+$; equation \eqref{eq:balance} is exactly $\mathcal L'(g,d^0)=\Theta\theta$. The known offset term is generally nonzero and must be included. Since $D^+$ is a sum of first-jet Dirichlet solution operators and smooth boundary terms, it is bounded $H^r\to H^{r-1}$, as is $\Lambda$.

From the isomorphism and \eqref{eq:controlbounds},
\begin{align}
\norm{g}_{H^1}&\le C_Wa(1+\mu),\notag\\
\norm{g}_{H^2}&\le C_W(a+\mu\eps)+o(1),\notag\\
a\norm{g}_{H^3}&\le C_W\mu\eps^2+o(1),\notag\\
\norm{g}_{H^k}&\le C_{W,k}a^{2-k}\quad(k\ge2).
\label{eq:g}
\end{align}
Put $\gamma_g=\gamma+g$, $v=|\gamma_g'|$ and $\lambda=\rho v$.

More precisely, applying the order-minus-one inverse of $\Lambda$ to \eqref{eq:balance}, using \eqref{eq:allcontrol} for $\rho,\vartheta$ and smooth fixed coefficients in $d^0$, gives, for $k\ge2$,
\begin{equation}\label{eq:allg}
a^{k-2}\norm g_{H^k}\le C_{W,k}\mu\eps^{k-1}+o(1).
\end{equation}
In particular $\norm g_\infty=O_W(a)$ and $g_s$ satisfies the hierarchy of \eqref{eq:weightedproduct}. The coefficient at $\xi=0$ is smooth and $O_W(a)$ in every fixed norm: $\rho=a$, $\vartheta=0$, and \eqref{eq:balance} is linear with data proportional to $a$. Since $g$ is transverse,
\[
v^2=1-2\gamma''\cdot g+|g_s|^2.
\]
The estimates for $g$ and one-dimensional Sobolev embedding show
\begin{equation}\label{eq:lambda}
\lambda/a=1+O(M)+o(1),\qquad
\norm{\lambda-\rho}_{H^1}=o(a),\quad
\norm{\lambda-\rho}_{H^2}=o(1).
\end{equation}
In fact $v^2-1=-2\gamma''\cdot g+|g_s|^2$ gives $\norm{v-1}_\infty=O_W(a)$ and, for $k\ge1$,
$\norm{v-1}_{H^k}=O_{W,k}(a^{3/2-k})$,
by \eqref{eq:weightedproduct} and smooth composition. The scale derivatives have $\norm{D_s^j\rho}_\infty=O(a^{3/2-j})$ for $j\ge1$ by their interpolation bound; $\rho=O(a)$. Differentiating $\lambda-\rho=\rho(v-1)$ thus gives
\[
\norm{\lambda-\rho}_\infty=O_W(a^2),\qquad
\norm{\lambda-\rho}_{H^k}=O_{W,k}(a^{5/2-k})=o(a^{2-k})
\quad(k\ge1).
\]
In each mixed product with a nonzero derivative on $\rho$, the supremum bound on that derivative and the $L^2$ bound on the derivative of $v-1$ suffice; if all derivatives fall on $\rho$ use the supremum bound on $v-1$ instead. This proves \eqref{eq:lambda} at all fixed finite orders.

The identity
\[
(\log\lambda)'=\rho\sigma+\rho(\log v)_s
\]
will be used when freezing scales.

The linear predicted conormals from the preliminary data $g+d^0$ are projected to the plane perpendicular to $\gamma_g'$ and normalized. Four ordered ray angles close to the original ones decompose smoothly into a common rotation, a mean crossing angle $\alpha$, and two relative rotations of opposite pairs. The relative rotations agree with $\theta$ to first order by \eqref{eq:balance}. Replacing them by $\theta$ has error $o(a)$ in $L^2$ and $o(1)$ in $H^1$: the linear perturbation is $O(a)$ in $L^2$, $O(a+\mu\eps)+o(1)$ in $H^1$, and $o(1)$ in $C^0$, so quadratic products have these bounds. Denote the resulting frame by $R(s)$, the four desired directions and oriented normals by $E_i,N_i$. Then
\begin{align}
\norm{R-R_0}_2+\norm{\alpha-\alpha_0}_2&\le C_W a(1+\mu),\notag\\
\norm{(R-R_0)_s}_2+\norm{(\alpha-\alpha_0)_s}_2
&\le C_W(a+\mu\eps)+o(1).
\label{eq:frames}
\end{align}
For the angle bookkeeping behind \eqref{eq:frames}, identify the transverse planes by the rotation taking $\gamma'$ to $\gamma_g'/|\gamma_g'|$ which is closest to the identity. For pair $k$, use signed angles $x_{k,+},x_{k,-}$ relative to $e_k,-e_k$ in that plane. The sum of the two unit vectors is
\[
(x_{k,+}-x_{k,-})\mathsf R e_k
+O(|x_{k,+}|^2+|x_{k,-}|^2).
\]
The two pair means determine the common rotation and crossing angle (an invertible linear change of two angle variables); the signed pair differences determine the two dislocations. The normal-trace components of $\mathsf R e_k$ are the signs in $\Theta$ of \eqref{eq:balance}. In particular the linearized pair differences are exactly $\theta_k$, not half of $\theta_k$. The rotation identifying the transverse planes affects the original transverse components only to second order. Each quadratic correction satisfies $\norm{\cdot}_2+a\norm{D_s(\cdot)}_2=O_W(a^{3/2})$ by \eqref{eq:weightedproduct}. This also proves the angle replacement estimate in the scale-weighted norm, independently of any choice of angular coordinates across the period seam. The normals $N_i$ on the four prescribed wings are chosen by transporting the model normal; the signs of the collar normals $n_i,n_{B_i}$ agree with these, as stipulated in Section~\ref{sec:exterior}. If the opposite normal is used to write an end as a graph, its scalar height must change sign as well.

The same argument gives the higher estimates. Each component of the linear predicted first jet is a bounded order-one operator on $g+d^0$, and the plane projection depends smoothly on $g_s$ and the fixed frame. For $h=(R-R_0,\alpha-\alpha_0,\theta)$ the linear part consequently satisfies $\norm h_2=O_W(a)$ and
\begin{equation}\label{eq:allframes}
a^{k-1}\norm h_{H^k}\le C_{W,k}\mu\eps^k+o(1)\qquad(k\ge1).
\end{equation}
In these estimates fixed smooth contributions to the first jet, including the bias, have size $O_W(a)$ at every order, and the high-order terms follow from \eqref{eq:allg}, \eqref{eq:allcontrol}. Normalization, projection and angle decomposition are smooth functions of this small jet. Their quadratic remainders satisfy \eqref{eq:weightedproduct}, so they contribute $o(1)$ to \eqref{eq:allframes}. This proves the claimed hierarchy and the analogous estimates for the relative-angle replacement used above.

Use the actual shifted boundaries $\gamma_g+d_i$, where
\[
d_i=\lambda R\, b_i(\alpha,\theta).
\]
The offset is rotated together with its wing. Differentiating the smooth formula, using $b_i(\pi/4)=0$, \eqref{eq:lambda}--\eqref{eq:frames} and the product rule, gives
\begin{equation}\label{eq:differenceoffset}
\norm{d-d^0}_{H^1}\le C_Wa\mu\eps+o(a),\qquad
\norm{d-d^0}_{H^2}\le C_W\mu\eps^2+o(1).
\end{equation}
The second estimate contains $\rho$ times the second frame derivatives, rather than those derivatives alone. Also $\norm{(d^0)_s}_2\le C\delta a(1+\mu)$ and
$a\norm{(d^0)_{ss}}_2\le C\delta a(1+\mu)+o(a)$.

For clarity, let $A_i=R b_i(\alpha,\theta)$, $A_i^0=R_0 b_i(\alpha_0)$.
Then
$d_i-d_i^0=(\lambda-\rho)A_i^0+\lambda(A_i-A_i^0)$.
Taylor expansion of $A_i-A_i^0$ and \eqref{eq:allframes} give its $H^0$ norm $O_W(a)$ and $a^{k-1}$ times its $H^k$ norm at most $C_{W,k}\mu\eps^k+o(1)$. Terms differentiating a factor $\lambda$ are smaller: nonzero scaled derivatives of $\lambda/a$ have supremum $O_W(\sqrt a)$, and $\norm{A_i-A_i^0}_\infty=O_W(\sqrt a)$. Using the $H^k$ bound on $\lambda-\rho$ and Leibniz's rule yields
\begin{equation}\label{eq:alloffset}
a^{k-2}\norm{d-d^0}_{H^k}\le C_{W,k}\mu\eps^k+o(1),\qquad k\ge1.
\end{equation}
This includes \eqref{eq:differenceoffset}.

Write $\eta_i=g+d_i$ for the physical boundary displacement and $\eta^0=\eta|_{\xi=0}$. The latter has smooth jets $O_W(a)$ at every fixed order. From the linear response \eqref{eq:balance}, the Fourier bounds, and the offset identity just used, we have
\begin{align}
\norm{\eta-\eta^0}_{H^1}&\le C_W\mu a+o(a),&
\norm{\eta-\eta^0}_{H^2}&\le C_W\mu\eps+o(1),\notag\\
a\norm{\eta}_{H^3}&\le C_W\mu\eps^2+o(1),&
\norm{\eta}_{H^r}&\le C_{W,r}a^{2-r}\quad(r\ge1).\label{eq:etaall}
\end{align}
Indeed $\rho-a$ and $\vartheta$ satisfy the first two estimates directly (the bias varies by $(\rho-a)\beta$); the inverse of \eqref{eq:balance} has the same bounds on those linear inputs and on $(\rho-a)A_i^0$. The remaining actual offset differences use \eqref{eq:alloffset}; at zero they are smooth $O_W(a^2)$. The last bound is interpolated at fractional orders. Interpolating the varying part alone at $r=3/2$ now gives the small-frequency gain
\begin{equation}\label{eq:etainterp}
\norm{\eta}_{H^{3/2}}\le C_W(a+\mu\sqrt{a\eps})+o(\sqrt a).
\end{equation}
All the remainders are uniform for the full ball \eqref{eq:ball}; none of the estimates requires differentiating with respect to the number of periods.

\subsubsection{Minimal graphs on moved domains}\label{sec:moved}
Work on the fixed cut domain $W^c$. In the local tubular coordinates of its extension through the cut, decompose the prescribed boundary vectors into a tangential displacement and a normal displacement; both vanish at $\Gamma$. The tangential extension will be chosen explicitly: a bounded trace right inverse without control of its first boundary jet is not enough for the endpoint estimates used in the collar construction.\\

\paragraph{\bf{Choice of extension.}} On each fixed cut collar, in a smooth periodic frame, let $b(s)$ be the tangential boundary data, and let $A=(1-\partial_s^2)^{1/2}$ be defined by the Fourier series of the cut circle. Put
\begin{equation}\label{eq:poissonextension}
\mathfrak E b(s,y)=\chi_0(y)e^{-yA}b(s),
\end{equation}
where $\chi_0$ is a fixed smooth cutoff equal to one near $y=0$ and supported in the collar, disjoint from $\Gamma$. Extend by zero off the collar. The construction is applied componentwise; smooth changes of frame contribute only lower-order terms to the boundary jets. Choose the collars and frames equivariantly, or average the extension over the reflection. The Fourier formula gives, for each fixed $r\ge1$,
\begin{equation}\label{eq:poissonbounds}
\begin{gathered}
\mathfrak E:H^r(\partial W^c)\longrightarrow H^{r+1/2}(W^c),\\
(\mathfrak E b)|_{y=0}=b,\qquad
\partial_y(\mathfrak E b)|_{y=0}=-Ab.
\end{gathered}
\end{equation}
Indeed, the square integral of the exponential for a Fourier frequency with $A$-eigenvalue $\omega$ is $(2\omega)^{-1}$ on the half-cylinder; each differentiated factor costs at most $C\omega$. Integer-order estimates and interpolation establish the indicated half-derivative gain. The cutoff and fixed smooth frames preserve the bounds. Thus the first boundary jet of this extension is an order-one operator on the data, including at the $H^1$ to $L^2$ endpoint. Use $T=\mathfrak E b$ to identify $W^c$ with the moved domain in the original extended immersion. On that domain solve for a normal graph $U$ with the prescribed normal trace.

Here is the domain identification in more detail. In original extended collar charts, the tubular inverse of the point $X(s,0)+\eta_i(s)$ gives a tangential coordinate displacement $b$ and a normal height $u_\partial$. These are smooth functions of $(s,\eta_i)$, vanish for zero displacement, and their linearizations are the tangential coordinate and normal components of $\eta_i$. Their difference from these linearizations is bounded in $H^r$ by $C_r\norm{\eta_i}_{H^1}\norm{\eta_i}_{H^r}$, $r\ge1$: the one-dimensional Sobolev algebra and the integral Taylor formula apply in the fixed frames. Extend $b$ by \eqref{eq:poissonextension}. Coordinate addition $(s,y)\mapsto(s,y)+T(s,y)$ gives a smooth map $\Phi_T$ on each extended collar, equal to the identity beyond its support. Since $\norm T_{H^{2+\kappa}}=O(a^{1/2-\kappa})$ by \eqref{eq:etaall}, the embedding $H^{2+\kappa}\hookrightarrow C^1$ makes its derivative uniformly close to the identity. The extended map is one-to-one (in the fixed collar cylinder use the periodic lift and the small Lipschitz norm of $T$, extended across the edge by a fixed extension operator). Its image of $W^c$ is the moved domain, with the correct moved boundary and $\Gamma$ unchanged. This works on the abstract cut immersion, not on its possibly intersecting image.

The mean-curvature equation pulled back by $\Phi_T$ is that of the parametrization
\[
F(T,U)=X\circ\Phi_T+U N\circ\Phi_T,
\qquad H=g_F^{ij}\langle F_{ij},N_F\rangle
\]
(up to the fixed overall sign of the curvature equation).
In fixed charts all the coefficients are smooth in $(x,T,U,DT,DU)$, and $H$ is affine in $D^2(T,U)$. The immersion is nondegenerate for small $C^1$ norm. For $U=0$ it is an exact reparametrization of the original minimal immersion, hence $H(T,0)=0$; at $(0,0)$ the linearization in the normal height is $JU$. Subtract that linear term, denoting the remainder by $\mathcal N(T,U)$. Its terms have the form of first-jet smooth coefficients vanishing at zero multiplying $D^2(T,U)$, plus functions quadratic in the zero and first jets with smooth coefficients. We prove the tame estimate rather than assume that all the moved domains have uniformly bounded unscaled higher derivatives.

Fix $0<\kappa<1/2$. For $r\ge0$ in a fixed bounded range, on a two-dimensional fixed chart one has
\begin{equation}\label{eq:sobproduct}
\norm{AB}_{H^r}\le C_r\big(
\norm A_{H^{1+\kappa}}\norm B_{H^r}
+\norm A_{H^{r+1}}\norm B_{H^\kappa}\big).
\end{equation}
For a proof on $\mathbb R^2$ take an inhomogeneous dyadic decomposition. For low $A$ times high $B$, use $H^{1+\kappa}\hookrightarrow L^\infty$ and the square sum of the high-frequency $B$ blocks. For low $B$ times high $A$, Bernstein and Cauchy--Schwarz give $\norm{S_{j-1}B}_\infty\le C2^{(1-\kappa)j}\norm B_{H^\kappa}$. The square sum bounded by $\norm A_{H^{r+1}}$ suffices. For comparable high frequencies the product of two blocks has frequencies at most $C2^j$ and its $H^r$ norm is bounded by $C2^{(r+1)j}\norm{A_j}_2\norm{B_j}_2$, by Bernstein. Sum these terms by Cauchy--Schwarz, using the $H^{r+1}$ and $H^\kappa$ square sums. The inhomogeneous low blocks have the same bounds. This proves \eqref{eq:sobproduct} also at $r=0$. For $-1/2<r<0$, multiplication by an $H^{1+\kappa}$ function is bounded on $H^r$ by duality from its action on $H^{-r}$: multiplication is bounded on $L^2$ by embedding and on $H^{1+\kappa}$ by the algebra inequality, and hence on the intervening orders by interpolation. The bounds on fixed smooth domains follow by extension and restriction, in a finite partition of fixed charts (use zero-supported test spaces for negative orders); see also the general multiplication results in \cite{Behzadan21}. Thus no constants in these product estimates are taken on the parameter-dependent physical domain.

Smooth composition for the first-jet coefficients follows by the chain rule, the product estimate and the usual smooth Sobolev composition estimate on a bounded low-norm set. In particular with $V=(T,U)$ the low $H^{1+\kappa}$ norm of a vanishing first-jet coefficient is at most $C\norm V_{H^{2+\kappa}}$, and its $H^{r+1}$ norm is at most $C_r\norm V_{H^{r+2}}$ for $r\ge0$. This gives for each fixed $s>3/2$
\begin{equation}\label{eq:tame}
\norm{\mathcal N(T,U)}_{H^{s-2}}
\le C_s\norm{(T,U)}_{H^{2+\kappa}}\norm{(T,U)}_{H^s}.
\end{equation}
For $s<2$ use the negative-order multiplier estimate just described. The lower-order quadratic terms have the same bound, by factoring the Taylor remainder and using the first-jet product estimate (or its negative-order version). These are estimates on the fixed domain, not regularity assertions obtained by differentiating an inverse with respect to the moving boundary.

We use the Dirichlet inverse only at strictly nonendpoint orders. Strict stability gives an invertible zero-trace realization of $J$: Lax--Milgram for $H^{-1}=(H^1_0)^*\to H^1_0$, and the fixed smooth-domain Dirichlet estimate for $L^2\to H^2\cap H^1_0$. For $3/2<s<2$, interpolate these two estimates. On the right-hand side the interpolated norm is the dual of $H^{2-s}(W^c)$, since $0<2-s<1/2$ and the zero-boundary and unrestricted Sobolev spaces agree at these orders. The output is bounded in $H^s$ by interpolation into the unrestricted target scale, and has zero trace. Equivalently one may use the ordinary noncritical smooth-domain elliptic boundary estimates. At $s\ge2$ use those same elliptic estimates directly. The homogeneous Jacobi Poisson operator for nonzero trace is bounded $H^{s-1/2}(\partial W^c)\to H^s(W^c)$, including $s=3/2$: this is the linear homogeneous boundary solution operator, not an assertion about the inhomogeneous inverse at the critical order. Thus neither the subsequent absorption nor interpolation of the inhomogeneous equation requires identifying any critical supported Sobolev space.

The Dirichlet implicit function theorem at $H^{2+\kappa}$ gives the unique small solution for the smooth boundary data. Its low norm is $O(a^{1/2-\kappa})$ by \eqref{eq:etaall} and the Poisson estimate. Smoothness for each $a$ follows from quasilinear elliptic regularity with smooth data and small $C^1$ norm. Applying the fixed-domain inverse to $JU=-\mathcal N$, subtracting the homogeneous linear solution with the actual normal trace, and using \eqref{eq:tame}, we absorb $C_s\norm V_{H^{2+\kappa}}$ at each fixed $s$. The resulting $H^s$ bound is $C_s\norm{\eta}_{H^{s-1/2}}$ for every fixed $s>3/2$. Consequently \eqref{eq:etaall} and \eqref{eq:etainterp} give

\begin{align}
\norm{(T,U)}_{H^2}&\le C_W(a+\mu\sqrt{a\eps})+o(\sqrt a),\notag\\
\norm{(T,U)}_{H^{5/2}}&\le C_W(a+\mu\eps)+o(1),\notag\\
a\norm{(T,U)}_{H^{7/2}}&\le C_W\mu\eps^2+o(1),\notag\\
\norm{(T,U)}_{H^s}&\le C_s a^{5/2-s}\quad (s>3/2).
\label{eq:TU}
\end{align}
The first bound uses the varying-data interpolation \eqref{eq:etainterp}; in particular the smooth data at zero cost $O_W(a)$ instead of a frequency error. The higher-order tame estimate uses the boundary $H^{s-1/2}$ norm. All smoothness statements below require only a fixed finite number of these estimates, so there is no need to make the tame constants uniform in $s$.

For the quantitative estimates below the exponents in these estimates may be fixed, e.g.\ $\kappa=1/8$ and $\eta=1/8$ in the nonendpoint trace step. All estimates are for a fixed finite set of differentiability orders. The small parameter in the tame absorption is then $O_W(a^{3/8})$, and the derivative trace remainder in \eqref{eq:remaindertrace} is $O_W(a^{5/4-j})$. These choices do not require constants uniform as either Sobolev exponent tends to its endpoint.\\

\paragraph{\bf{Endpoint derivative traces.}} It is important not to infer the bound $\norm{DP|_{\partial W^c}}_2\le C\norm P_{H^{3/2}}$ from the ordinary Sobolev trace theorem: that endpoint trace inequality fails for general $P$. Instead we separate the linear solution from the nonlinear remainder, using \eqref{eq:poissonbounds} for the linear tangential part and the Dirichlet-to-Neumann operator of $J$ for the linear normal part.

To make this precise, let $V=(T,U)$ and $V^{\rm lin}$ be its linearization with respect to the actual physical boundary displacement $g+d$ at the original domain. The tangential part is given by \eqref{eq:poissonextension} applied to the linear tangential boundary data. The normal part solves the homogeneous Jacobi equation on $W^c$, with the linear normal boundary data and zero trace on $\Gamma$. In particular the linear Poisson bounds give $\norm{V^{\rm lin}}_{H^{3/2}}\le C_W\norm{\eta}_{H^1}=O_W(a)$. Its normal derivative is the Dirichlet-to-Neumann operator, of order one; tangential derivatives at the boundary are simply derivatives of the prescribed trace. Thus all first-jet traces of $V^{\rm lin}$ are bounded from boundary $H^{j+1}$ to $H^j$ for each fixed nonnegative integer $j$.

The nonlinear tubular-coordinate boundary map differs from its linearization quadratically. Its $H^r$ error is bounded by the product of the $H^1$ norm and the $H^r$ norm of the physical boundary displacement (the former controls $L^\infty$ in one dimension). Applying the fixed-domain Dirichlet estimate, \eqref{eq:poissonbounds}, and \eqref{eq:tame}--\eqref{eq:TU}, we therefore have, for each fixed $s>3/2$ in the required finite range,
\begin{equation}\label{eq:movedremainder}
\norm{V-V^{\rm lin}}_{H^s}\le C_s a^{3-\kappa-s}.
\end{equation}
Here the contribution of the equation is bounded by $C_s\norm V_{H^{2+\kappa}}\norm V_{H^s}$; the quadratic boundary error is no larger. In fixed collar coordinates the corresponding immersion displacement is $P_i=\widetilde B_i-B_i^0$. Its linearization $P_i^{\rm lin}$ is a smooth linear combination of $T^{\rm lin}$ and $U^{\rm lin}$ (in the fixed frame). Smooth composition shows that \eqref{eq:movedremainder} holds also for $P_i-P_i^{\rm lin}$, since the composition error obeys the same tame quadratic estimate.

In particular, at $s=3/2+\eta$ with $\kappa=\eta=1/8$, the remainder is $O_W(a^{5/4})$ in that norm, hence also in $H^{3/2}$. It follows that
\begin{equation}\label{eq:lowendpoint}
\norm{V}_{H^{3/2}}+\norm{P}_{H^{3/2}}\le C_W a .
\end{equation}
This endpoint bound is a consequence of the exact linear boundary solution and the nonendpoint remainder estimate; it is not an input to the nonlinear absorption. In particular the last bound of \eqref{eq:TU} now extends to $s=3/2$ by \eqref{eq:lowendpoint}.

Take $s=j+3/2+\eta$ with $\eta>0$ and $\kappa+\eta<1/2$. Apply the ordinary, strictly non-endpoint derivative trace theorem only to the remainder. This gives
\begin{equation}\label{eq:remaindertrace}
\begin{aligned}
\norm{D(P_i-P_i^{\rm lin})|_{y=0}}_{H^j}
&\le C_\eta\norm{P_i-P_i^{\rm lin}}_{H^{j+3/2+\eta}}\\
&\le C_\eta a^{3/2-j-\kappa-\eta}=o(a^{1-j}),
\qquad j\ge0\text{ fixed}.
\end{aligned}
\end{equation}
The linear part, by contrast, loses no small power of $a$: its boundary jets are order-one operators on the displacement data. The bounds for these data follow from \eqref{eq:controlbounds}, \eqref{eq:g} and \eqref{eq:differenceoffset}. At the third order one differentiates the scale, frame and offset formulas once more, using the Fourier bound on the next derivative; the leading terms in $a\norm{g+d}_{H^3}$ are bounded by $C_W\mu\eps^2$ (a derivative of the angular frame in $d=\lambda Rb_i$ has the additional factor $\lambda=O(a)$). Products with lower derivatives give $o(1)$ after multiplication by $a$. Combining the linear first-jet bounds with \eqref{eq:remaindertrace} yields
\begin{equation}\label{eq:boundaryjets}
\begin{aligned}
\norm{DP_i(\cdot,0)}_2&=O_W(a),\\
\norm{\partial_sDP_i(\cdot,0)}_2&\le C_W(a+\mu\eps)+o(1),\\
a\norm{\partial_s^2DP_i(\cdot,0)}_2&\le C_W\mu\eps^2+o(1).
\end{aligned}
\end{equation}
These are the endpoint estimates needed below; none uses an endpoint Sobolev trace theorem.

More generally
\begin{equation}\label{eq:allboundaryjets}
\norm{DP_i(\cdot,0)}_2=O_W(a),\qquad
a^{k-1}\norm{DP_i(\cdot,0)}_{H^k}\le C_{W,k}\mu\eps^k+o(1)\ (k\ge1).
\end{equation}
Indeed, \eqref{eq:allg} and \eqref{eq:alloffset} bound the linear boundary operator on $\eta$ at order $k+1$, and \eqref{eq:remaindertrace} has precisely the smaller order $o(a^{1-k})$. The same hierarchy holds if the smooth boundary first-jet formulas are evaluated in fixed frames rather than coordinate components, by \eqref{eq:weightedproduct}. In particular the first estimate does not incur a factor $a^{-\eta}$.

For the conormal comparison, replace $d$ by $d^0$ in the linear problem, with first-jet errors controlled in $L^2$ and $H^1$ by the order-one operators and \eqref{eq:differenceoffset}. Add the nonlinear errors of \eqref{eq:remaindertrace}. The actual unit conormal $\mu_i$ and normal $n_i$ of the exterior at the new boundary differ from the desired $E_i,N_i$ also because their boundary tangent is $\gamma_g'+d_i'$, rather than $\gamma_g'$. This additional contribution is bounded by $C(\norm{d_s}_2+a\norm{d_{ss}}_2)$, with the bounds on $d^0$ and $d-d^0$ from \eqref{eq:differenceoffset}. Thus, putting $e_i=(\mu_i-E_i,n_i-N_i)$, we obtain
\begin{equation}\label{eq:emismatch}
\norm{e}_2+a\norm{e_s}_2
\le C\delta a(1+\mu)+C_Wa\mu\eps+o(a).
\end{equation}

In particular, this comparison has the following explicit error bookkeeping. Write $\norm h_{1,a}=\norm h_2+a\norm{h_s}_2$. A smooth first-jet map with coefficients bounded in scaled $C^1$ is Lipschitz in this norm on the small first-jet neighborhood, by the integral mean-value formula and
\[
\norm{fh}_{1,a}\le C(\norm f_\infty+a\norm{f_s}_\infty)\norm h_{1,a}.
\]
The linear response incurred by $d-d^0$ is bounded by $C_W(\norm{d-d^0}_{H^1}+a\norm{d-d^0}_{H^2})$. The trace remainder at $j=0,1$ costs $O_W(a^{5/4})$ with the exponents fixed above, and all quadratic angular and normalization terms cost $O_W(a^{3/2})$. The change of transverse plane due to $d_s$ is bounded in this norm by $C(\norm{d_s}_2+a\norm{d_{ss}}_2)$. Here the latter $C$ only uses the nondegenerate local boundary first jets, not the norm of the Dirichlet inverse. The decomposition $d_s=(d^0)_s+(d-d^0)_s$ is essential: it puts the only possibly large constant on the frequency error or on a uniform remainder. These estimates prove \eqref{eq:emismatch} with the stated order of constants.

\subsubsection{Conormal collar reparametrization}\label{sec:collar}
Use original smooth collars $B_i^0(s,y)$, with $y$ conormal arclength, $B_i^0(s,0)=\gamma(s)$ and $(B_i^0)_y(s,0)=E_i^0(s)$. Let $\widetilde B_i=B_i^0+P_i$ be the newly solved minimal support in fixed coordinates; $P_i$ obeys \eqref{eq:TU}. A small but essential reparametrization makes its derivative at the new boundary exactly the actual unit conormal.

At $y=0$ solve
$c_i\widetilde B_{i,s}+d_i^r\widetilde B_{i,y}=\mu_i$,
where $d_i^r>0$. Put
\begin{equation}\label{eq:reparam}
\Psi_i(s,y)=(s+c_i(s)y,d_i^r(s)y),\qquad B_i=\widetilde B_i\circ\Psi_i.
\end{equation}
With $q_i=(c_i,d_i^r-1)$, the smooth first-jet formula and the endpoint bounds \eqref{eq:boundaryjets} give (quadratic products are controlled by the small first-jet $C^0$ norm and the scaled boundary Sobolev bounds)
\begin{align*}
\norm{q_i}_2&=O_W(a),&
\norm{q_i'}_2&\le C_W(a+\mu\eps)+o(1),&
a\norm{q_i''}_2&\le C_W\mu\eps^2+o(1).
\end{align*}
For $y\le Ca|\log a|$, the derivative is $I+O(|q_i|+y|q_i'|)=I+o(1)$ in $C^0$. This is a genuine collar chart (periodic in $s$), with
$B_i(s,0)=\gamma_g+d_i$, $(B_i)_y(s,0)=\mu_i$. Only this thin collar, not the whole moved domain, need be reparametrized.

By \eqref{eq:allboundaryjets} and the smooth first-jet formula, $\norm{q_i}_{H^k}\le C_{W,k}a^{1-k}$ and, by \eqref{eq:weightedproduct}, $a^k\norm{D_s^kq_i}_\infty\le C_{W,k}\sqrt a$ at every required order. In rescaled coordinates $s=s_j+a\widehat s$, $y=a\widehat y$ the chart is
\[
\widehat\Psi_i(\widehat s,\widehat y)
=(\widehat s+c_i(s)\widehat y,\,(1+q_{i,2}(s))\widehat y).
\]
Its difference from the identity is bounded in $C^k$ on a strip of unit rescaled width at height $\widehat y$ by $C_k(1+\widehat y)\sqrt a$, with the same bound in $C^{k,\alpha}$ using one more derivative. In particular even at logarithmic height the first-jet difference tends to zero, uniformly in the parameters. This also supplies all the higher chart bounds used below.

For gluing to fixed exterior pieces, extend the collar change to a diffeomorphism of the entire cut support. For example take a smooth cutoff $\chi$ equal to one on $[0,1]$ and zero on $[2,\infty)$ and a sufficiently large fixed $D$. On the original collar use
\[
\Psi_i^{\rm ext}(s,y)=(s,y)+
 y\,\chi(y/(Da(L_a+3)))q_i(s).
\]
It agrees with \eqref{eq:reparam} on all wings, including a neighborhood beyond their outer cutoff, and is the identity off the original collar for small $a$. Its derivative differs from the identity by at most $C_W(1+|\log a|)\sqrt a$; the cutoff derivative is harmless since $y|\partial_y\chi|\le C$. The second coordinate remains nonnegative and vanishes precisely on the boundary. On the periodic lift of the collar a perturbation with Lipschitz constant less than one is injective, including modulo $\ell$ by translating lifts. The resulting local diffeomorphism is onto by properness and the identity at the far collar edge. It extends by the identity outside the collar and fixes $\Gamma$. It is equivariant, since the radial cutoff preserves the reflection. No uniform unscaled second derivative bound on this extension is asserted.

Here is a version of the collar estimate uniform on all logarithmic wings. Let $1\le b\le K_0|\log a|+2$ and $0\le y\le C_0 ab$, with $C_0$ a fixed enlargement factor. Direct differentiation gives
\[
D_s^2(\Psi_i-\id)=yq_i'',\qquad
D_sD_y(\Psi_i-\id)=q_i',\qquad
D_y^2(\Psi_i-\id)=0.
\]
In particular
\begin{equation}\label{eq:logcollar}
\norm{D^2\Psi_i}_{L^2(y\le C_0ab)}
\le C\big(\sqrt{ab}\norm{q_i'}_2+(ab)^{3/2}\norm{q_i''}_2\big).
\end{equation}
The chart $\Psi_i$ has Jacobian bounded above and below uniformly on this growing rescaled collar. The chain rule applied to $P_i\circ\Psi_i$ bounds its second derivatives by the physical $H^2$ norm of $P_i$ and $\norm{DP_i}_\infty\norm{D^2\Psi_i}_2$. For the smooth $B_i^0$, subtract $D^2B_i^0$ before using the chain rule, and use the mean value theorem in $\Psi_i-\id$. Since $ab=o(1)$, the terms with factors $y q_i$ and $y q_i'$ are bounded by the same polynomial estimate. This proves
\begin{align}
\norm{D^2(B_i-B_i^0)}_{L^2(y\le C_0ab)}
&\le C\left[\norm{P_i}_{H^2}
+\sqrt{ab}(\norm{q_i}_2+\norm{q_i'}_2)
+(ab)^{3/2}\norm{q_i''}_2\right]\notag\\
&\le C_W(1+b)^{3/2}(a+\mu\sqrt{a\eps})+
(1+b)^{3/2}o(\sqrt a),\notag\\
\norm{\partial_s(B_{i,y}-B_{i,y}^0)(\cdot,0)}_2
&\le C_W(a+\mu\eps)+o(1).
\label{eq:collar}
\end{align}
The constants multiplying the little-oh terms come from the globally estimated $P_i,q_i$ and fixed unscaled charts: the little-oh itself does not depend on $b$ in the displayed interval. For a direct lower-derivative estimate, put $P=B_i-B_i^0$ in the conormal chart. The boundary first jet still has norm $O_W(a)$ by \eqref{eq:boundaryjets} and the formulas for $q_i$. Write $D P(s,y)=D P(s,0)+\int_0^y\partial_y D P(s,v)\dd v$ and apply Cauchy--Schwarz and Fubini. This gives
\begin{equation}\label{eq:collarlower}
\norm{DP}_{L^2(y\le C_0ab)}
\le C\sqrt{ab}\,O_W(a)+Cab\norm{D^2P}_{L^2(y\le C_0ab)}.
\end{equation}
In addition $\norm{\partial_s DP(\cdot,0)}_2\le C_W(a+\mu\eps)+o(1)$, by the boundary product formulas. These estimates have the same polynomial dependence on $b$ as \eqref{eq:collar}, upon increasing its polynomial exponent if necessary. In particular on this collar $\norm{B_i-B_i^0}_\infty=O_W(a)$. For this last assertion use $\norm{P_i^{\rm lin}}_{H^{3/2}}=O_W(a)$, the non-endpoint remainder at $s=3/2+\eta$ in \eqref{eq:movedremainder}, Sobolev embedding into $C^0$, and $|\Psi_i-\id|\le C ab\norm{q_i}_\infty=o(a)$. The latter follows from interpolation of the coarse boundary estimates, $\norm{q_i}_\infty=O_W(\sqrt a)$ for fixed $W,\eps$. All these estimates are on true collars of the exact minimal exterior; no uniform bound on the unscaled pointwise higher derivatives is assumed.

\subsection{The initial immersion and its geometric error}\label{sec:charts}

\subsubsection{Actual parametrizations}
On the orthogonal reference surface use $t_0$ for its height, put $\tau(p)=T_{\alpha(t_0)}(p)$, and define the bent core by
\begin{equation}\label{eq:coremap}
F_C(p)=\gamma_g(s(\tau))+
\lambda(\tau)R(s(\tau))Y_{\alpha(t_0),\theta(t_0)}(p).
\end{equation}
This use of the actual model height avoids the generally false assumption that the parametrization $Z_\alpha$ preserves height at the saddles. On the wings and close to the half-period boundaries, $\tau=t_0=t$.

On wing $i$ the map \eqref{eq:coremap} is exactly
\begin{align*}
C_i(t,r)&=\gamma_g(s)+d_i(s)+\lambda r E_i(s)
+\lambda f_i(\alpha,t,r)N_i(s),\\
W_i(t,r)&=B_i(s(t),\lambda(t)r)\\
&\qquad+\lambda(t) f_i(\alpha(t),t,r)n_{B_i}(s(t),\lambda(t)r).
\end{align*}
Choose a fixed radial cutoff $\zeta=0$ near $r_0$, $\zeta=1$ for $r\ge r_0+1$. Use $C_i+\zeta(W_i-C_i)$ on the interpolation annulus and $W_i$ beyond. Multiply the graph height in $W_i$ by a cutoff changing to zero near $L_a=K_0|\log a|$ with fixed sufficiently large $K_0$. Outside it the immersion equals the exact exterior minimal supports. This defines a smooth family of candidate surfaces, with boundary $\Gamma$; below we verify uniform immersion and separation. All cutoffs are even under reflection.

We make precise the smooth family on a common abstract domain, including the actual moving join to the exterior. For fixed $a$ retain the model core and wings to $r=L_a+2$ on the reference quotient of period $2\pi m$, and join each wing circle to the reference support with collar coordinate $y_*=a(L_a+2)$ and $s_*=at$ modulo $\ell$. On a neighborhood of the join the required change of collar coordinates on the exterior is
\begin{equation}\label{eq:actualjoin}
(s_*,y_*)\longmapsto
\big(s(s_*/a),\,(\lambda(s_*/a)/a)y_*\big).
\end{equation}
The map in \eqref{eq:actualjoin} agrees with the wing parametrization on an open overlap, not merely on the join circle. To extend it, first use the angular map
\[
(s_*,y_*)\longmapsto
\big(s_*+\chi_*(y_*)[s(s_*/a)-s_*],y_*\big),
\]
where $\chi_*$ equals one near the fixed collar boundary and zero farther into the fixed collar. The bracket is periodic on the chosen lift; the angular derivative is a convex combination of $1$ and $\rho/a$, and hence is strictly positive. Next, in the resulting angular coordinate $\bar s$ put
\[
(\bar s,y_*)\longmapsto
\big(\bar s,\,
y_*[1+\chi_a(y_*)(\lambda(t(\bar s))/a-1)]\big),
\]
where $t(\bar s)$ is the inverse circle coordinate and the cutoff is one for $y_*\le a(L_a+3)$ and zero for $y_*\ge 2a(L_a+3)$. Choose it with $y_*|\chi_a'|\le C$ independent of $a$. The radial derivative is positive by $\lambda/a=1+O(M)+o(1)$ and the initial small choice of $M$ (decrease the absolute bound for $M$ if needed). The cross derivative in the active collar is $O_W((1+|\log a|)\sqrt a)$ by the weighted scale estimates. Both maps are periodic diffeomorphisms of the whole reference collar, extended by the identity. Composing with $\Psi_i^{\rm ext}$ and the solved support gives exactly the desired map on the overlap, where the normal graph height is already zero. All these maps are smooth in the parameters at each fixed $a$, equivariant, and leave the prescribed boundary unchanged.

One should not use this identification to infer smallness relative to the original support in physical arclength: $s(t)-at$ can be $O(M)$, not $o(1)$ as $a\to0$. For comparisons of physical exterior quadratic forms we instead use the small radial identification at fixed $s$ described in Section~\ref{sec:linear}. For continuity of the fixed-$a$ reduced inverse and nonlinear solve it is the common abstract identification \eqref{eq:actualjoin} which is needed.

\subsubsection{Weak comparison on fixed extended cores}

In cell $j$ translate to $\gamma_g(s_j)$, rotate by $R_j^{-1}$ and dilate by $1/\lambda_j$, where subscript $j$ means evaluation at $t_j$. All $H^1$ norms on fixed-radial-size model charts are understood in the unscaled model coordinates. A finite-overlap partition in $t_0$ is used, with slightly extended cells $P_{j,R}$ up to fixed wing radius $R$.

The interpolation error can be computed without differentiating the actual mean curvature. On every wing where the two maps are defined, the difference is
\begin{align}
W_i-C_i={}&B_i(s,\lambda r)-B_i(s,0)-\lambda r E_i(s)\notag\\
&+\lambda f_i(\alpha,t,r)\big(n_{B_i}(s,\lambda r)-N_i(s)\big).
\label{eq:diffmaps}
\end{align}
For any scalar or vector $P$ on a collar rectangle $I_j\times[0,Ra]$, Taylor's formula and Cauchy--Schwarz give
\begin{equation}\label{eq:FTC}
\left\|\frac{P-P(s,0)-yP_y(s,0)}{a}\right\|_{H^1(\text{scaled rectangle})}
\le C_R\left(\norm{D^2P}_{L^2}
+\sqrt a\norm{P_{sy}(\cdot,0)}_{L^2(I_j)}\right).
\end{equation}
In fact the radial derivative is $\int_0^y P_{yy}(s,v)\dd v$, and the longitudinal derivative is $\int_0^yP_{sy}(s,v)\dd v-yP_{sy}(s,0)$. Integration on an interval of physical length $Ra$ gives the asserted factors. Substitution $y=\lambda(t)r$, $s=s(t)$ has uniformly nondegenerate rescaled derivatives for fixed $R$. The terms involving the derivative of scale in this substitution are bounded by the same norm since $\lambda_t/\lambda=o(1)$ in $C^0$.

Apply \eqref{eq:FTC} to $P=B_i-B_i^0$. The linear part of the collar is exactly $\lambda r\mu_i$, so the remaining first-order mismatch is $\lambda r(\mu_i-E_i)$, estimated by \eqref{eq:emismatch}. For the normal term, $n_B$ is a smooth function of $B_s,B_y$ on these nondegenerate charts. Subtract the value at $y=0$ before estimating the normal difference. More explicitly, writing $q=n_B-n_{B^0}$, the $L^2$ norm of $q(s,y)-q(s,0)$ is controlled by its radial derivative, while the two first derivatives in the scaled coordinates are controlled by $Dq$ on the collar and $\sqrt a\norm{q_s(\cdot,0)}_2$. The smooth first-jet formula bounds these by the right side of \eqref{eq:collar}, plus lower-order differences controlled by the same estimates. The remaining boundary normal mismatch is part of $e_i$. This subtraction is necessary; an unsubtracted constant offset in the normal would not automatically have smaller weak order.

For the chain rule in this estimate, writing $q=n_B-n_{B^0}$ as a smooth function of the immersion first jets gives
$\norm{Dq}_2\le C(\norm{D^2(B-B^0)}_2+\norm{D(B-B^0)}_2)$,
since the base jets are smooth and the actual jets uniformly nondegenerate. For a boundary mismatch field $e$ its constant-in-$r$ extension in the normalized cells has square-summed $H^1$ norm bounded by
$C_R a^{-1/2}(\norm e_2+a\norm{e_s}_2)$.
This follows directly from $\dd t=\rho^{-1}\dd s$ and $\partial_t=\rho\partial_s$. Thus \eqref{eq:emismatch} indeed gives precisely the terms of size $\sqrt a\,\norm e_2+a^{3/2}\norm{e_s}_2$ in the physical first variation.

For clarity the entire collar subtraction can be written as an exact identity with $y=\lambda r$, $P=B_i-B_i^0$, $n^0=n_{B_i^0}$, $q=n_{B_i}-n^0$:
\begin{align*}
W_i-C_i={}&B_i^0(s,y)-B_i^0(s,0)-y B^0_{i,y}(s,0)\\
&+P(s,y)-P(s,0)-yP_y(s,0)+y(\mu_i-E_i)\\
&+\lambda f_i\big(n^0(s,y)-n^0(s,0)\big)\\
&+\lambda f_i\big(q(s,y)-q(s,0)+n_{B_i}(s,0)-N_i\big).
\end{align*}
In particular the potentially $O_W(1)$ \emph{normalized} boundary displacement cancels identically. To bound the fourth line, for a field $q$ use the radial integral and
\[
\left(\sum_j\norm{q(s(t),\lambda r)-q(s(t),0)}_{H^1(P_{j,R})}^2\right)^{1/2}
\le C_R\left(\norm{Dq}_{L^2(y\le C_Ra)}
+\sqrt a\norm{q_s(\cdot,0)}_2\right).
\]
For its zeroth order term use the physical radial integral with the area conversion $\dd t\dd r\asymp a^{-2}\dd s\dd y$; for the first derivatives use $\rho,\lambda=O(a)$, the bound for $r\lambda_t$, and subtract $q_s(\cdot,0)$ in the longitudinal derivative. The first-jet normal formula gives $\norm{q_s(\cdot,0)}_2\le C_W(a+\mu\eps)+o(1)$, and \eqref{eq:collarlower} controls the lower derivative in the bound for $Dq$. The factors $\lambda/\lambda_j$ and $f_i$ multiplying this expression have uniformly bounded $C^1$ norms on fixed cores. For the trace mismatches use \eqref{eq:emismatch}; summing \eqref{eq:FTC} uses only bounded overlap of the physical intervals $s(I_j^*)$. Thus every term of this identity, after division by $\lambda_j$, is controlled with no loss from the number of cells. In particular it would not be sufficient simply to estimate $(B_i-B_i^0)/a$ in $C^0$.

The original collar has Taylor expansion
\[
B_i^0(s,y)=\gamma(s)+yE_i^0(s)+\tfrac12y^2 B^0_{i,yy}(s,0)+O(y^3)
\]
with the differentiated analogue for the normal. In the orthogonal reference rotating frame denote the constant vectors $R_{\rm ref}^{-1}B^0_{i,yy}(s,0)$ and $R_{\rm ref}^{-1}(n_i^0)_y(s,0)$ by $Q_i$ and $P_i^N$. They depend only on the unbridged disk and catenoid, and the actual support's corresponding jets differ by $O(\delta)$ before the small dislocations. Thus after normalizing cell $j$, \eqref{eq:diffmaps} equals
\[
\lambda_j V_{\rm coll,i}+\mathcal R^{\rm coll}_{ij},
\qquad V_{\rm coll,i}=\tfrac12r^2 Q_i+r f_i(\pi/4,t,r)P_i^N.
\]
To bound the remainders, the $D^2P$ error of \eqref{eq:FTC} is estimated globally on collars using \eqref{eq:collar}; its coefficient in the physical first variation will be $a$. The traces of $e$ and $e_s$ occur with coefficients $\sqrt a$ and $a^{3/2}$ after summation and physical scaling. The Taylor errors from the fixed smooth support differ from the orthogonal reference by $O_R(a\delta)$ per normalized cell. With $n\asymp a^{-1}$, the resulting estimate is
\begin{equation}\label{eq:collarweak}
a\left(\sum_{i,j}\norm{\mathcal R^{\rm coll}_{ij}}_{H^1}^2\right)^{1/2}
\le C_R\delta a^{3/2}
+C_{W,R}(\sqrt\eps+\eps)\norm{\xi}_{\ell^2}
+o(a^{3/2}).
\end{equation}
Multiplication by the fixed interpolation cutoff preserves this estimate.

For the bent core, use the identity
\[
\frac{\dd}{\dd t}\gamma_g(s(t))=\lambda(t)R(t)e_t.
\]
Write $z=T_{\alpha_j}(p)-t_j$ and let $\Omega_*=R_{\rm ref}^{-1}\partial_sR_{\rm ref}$ be the constant skew matrix of the reference unit circle in its rotating frame. The first-order expansions on cell $j$ are
\begin{align*}
\lambda(t)/\lambda_j&=1+\kappa_j(t-t_j)+\mathcal R_{\lambda,j},
&\kappa_j&=\lambda_j\sigma_j,\\
R_j^{-1}R(s(t))&=I+\lambda_j(t-t_j)\Omega_*+\mathcal R_{R,j}.
\end{align*}
There is an exact integrated centerline chart behind these expansions. For $u$ in an enlarged fixed-length cell interval put
\[
L_j(u)=\lambda(t_j+u)/\lambda_j,\qquad
U_j(u)=R_j^{-1}R(s(t_j+u)).
\]
Then the normalized centerline displacement is
\begin{equation}\label{eq:centerline}
C_j(u)=\lambda_j^{-1}R_j^{-1}
(\gamma_g(s(t_j+u))-\gamma_g(s_j))
=\int_0^u L_j(w)U_j(w)e_t\,\dd w.
\end{equation}
This expression incorporates the perturbed speed \emph{exactly}, so that no second derivative of an unscaled normal displacement is tacitly bounded. Inserting the first-order scale and frame expansions gives
\[
C_j(u)=u e_t+\tfrac12u^2\kappa_j e_t+
\tfrac12u^2\lambda_j\Omega_*e_t+\mathcal R_{C,j}(u).
\]
Its remainder has the same square-summed $H^1$ bound as the scale and frame remainders proved below. Indeed integration from zero is bounded $L^2\to H^1$ on the fixed-length interval, and the product remainder has a factor tending uniformly to zero times a square-summed $H^1$ norm of order $\sqrt a$.

The freezing estimates can be checked directly in physical and lattice norms. For any one-dimensional coefficient $b(t)$ on the circle, the fundamental theorem of calculus on the enlarged fixed-length intervals $I_j^*$ gives
\begin{equation}\label{eq:freeze1d}
\sum_j\norm{b-b(t_j)}_{H^1(I_j^*)}^2
\le C\norm{b_t}_{L^2(dt)}^2.
\end{equation}
This holds for vector or matrix coefficients, with $C$ depending only on the enlargement. For the scale expansion, the derivative of $\log\lambda$ differs from $\lambda\sigma$ by $\rho[(\log v)_s+(1-v)\sigma]$. Its $L^2(dt)$ norm is $o(\sqrt a)$: $\rho\asymp a$, $\norm{(\log v)_s}_{L^2(ds)}=o(1)$ and $\norm{\sigma}_{L^2(ds)}=O(\mu)$, while $v-1=o(1)$ uniformly. The oscillation of $\sigma$ on cells has square-summed $L^2(dt)$ norm at most $C a^{-2}\eps\norm\xi_{\ell^2}$ by \eqref{eq:freeze1d}. Multiplying by $\lambda\asymp a$ gives $C\eps a^{-1}\norm\xi_{\ell^2}$. The square-summed norm of the relative scale increment is $O(\sqrt a)$ and its maximum is $o(1)$, by the same estimate, using $\norm{(\log\lambda)_t}_2=O(\sqrt a)$ and $\norm{(\log\lambda)_t}_\infty=o(1)$. Differentiation of the ratio $\lambda/\lambda_j$ therefore produces only $o(\sqrt a)$ additional products in that square sum. Integrating its derivative minus $\lambda_j\sigma_j$, with zero remainder at $t_j$, yields the claimed expansion.

For the frame derivative use $R_j^{-1}\rho R_s$. The smooth contribution satisfies $R_0^{-1}(R_0)_s=\Omega_*+O(\delta)$ by the local support closeness; $R_j^{-1}R_0(s(t))=I+o(1)$ uniformly on these cells, and $\rho-\lambda_j=o(a)$ there. Thus the difference of the smooth contribution from $\lambda_j\Omega_*$ has square-summed $L^2(dt)$ norm $O(\delta\sqrt a)+o(\sqrt a)$. The perturbation $\rho(R-R_0)_s$ has norm at most $C\sqrt a\norm{(R-R_0)_s}_{L^2(ds)}\le C_W\mu\eps\sqrt a+o(\sqrt a)$. The remainder vanishes at $t_j$, so integration controls its $H^1$ norm. For $\alpha$ use $(\alpha_0)_s=O(\delta)$ and \eqref{eq:frames}; for $\theta$ use the Fourier estimate and $\theta=\vartheta+\rho\beta$. The resulting contributions satisfy
\begin{align*}
a\left(\sum_j\norm{\mathcal R_{\lambda,j}}_{H^1}^2\right)^{1/2}
&\le C\eps\norm{\xi}_{\ell^2}+o(a^{3/2}),\\
a\left(\sum_j\norm{\mathcal R_{R,j}}_{H^1}^2\right)^{1/2}
&\le C_R\delta a^{3/2}+C_{W,R}\eps\norm{\xi}_{\ell^2}+o(a^{3/2}).
\end{align*}
Here the integral first-order Taylor formula on a cell, not a bound on the maximum second derivative of the frame, is used. Freezing the angle $\alpha$ has the latter bound, and freezing the dislocations $\theta$ costs $C\norm{\Delta\xi}+o(a^{3/2})$. Sampling versus integrating on the fixed-length cells is uniform for the trigonometric interpolation by Parseval and the Fourier bound.

These one-dimensional estimates can be composed with $T_\alpha$ even at height saddles. More explicitly, on a fixed enlarged compact model patch $P_{j,R}$ the composition bound is
\begin{equation}\label{eq:coareacompose}
\norm{b\circ T}_{H^1(P_{j,R})}\le C_R\norm{b}_{H^1(I_j^*)}.
\end{equation}
For $L^2$ use the one-dimensional $H^1\hookrightarrow C^0$ embedding and the bounded patch area. For the gradient use
$\int|b'(T)|^2|DT|^2=\int |b'(t)|^2\int_{T=t}|DT|\dd\mathcal H^1\dd t$.
The inner integral is bounded by the integral of $|\Delta T|$ in the patch plus the integral of $|DT|$ on its piecewise smooth boundary, by the divergence theorem on regular sublevel sets. This bound holds for almost every level and does not divide by $|DT|$. It is uniform for $T=T_{\alpha_j}$ and $T=\tau$ by the scaled differentiated bounds for $\alpha$ and the smooth model identification; the enlarged interval contains both images. Finally $\tau-T_{\alpha_j}$ and $Y_{\alpha(t_0),\theta(t_0)}-Y_{\alpha_j,\theta_j}$ in a fixed chart satisfy the ordinary coefficient-freezing estimate, using smooth dependence of $T,Y$ on angle and the chain rule.

In detail,
\[
\norm{\alpha_t}_{L^2(dt)}\le C\delta\sqrt a+C_W\mu\eps\sqrt a+o(\sqrt a),
\qquad \norm{\theta_t}_{L^2(dt)}\le C_W\mu\eps\sqrt a+o(\sqrt a).
\]
For the bias derivative in $\theta_t$ use $\rho_t=\rho^2\sigma$; it contributes $O(a^{3/2})$. The Taylor remainder in the smooth model identification is bounded by the coefficient differences in $H^1$ via \eqref{eq:coareacompose} and the chain rule. Set $z'=\tau(p)-t_j$. The normalized version of \eqref{eq:coremap} is exactly
\[
C_j(z')+L_j(z')U_j(z')Y_{\alpha(t_0),\theta(t_0)}(p).
\]
Insert the one-dimensional expansions at $u=z'$ first, composing their remainders with $\tau$ by \eqref{eq:coareacompose}. In particular no inverse of the possibly critical height function is used to estimate a remainder. In the explicit constant, linear and quadratic terms replace $z'$ by $z$ and replace the angle and dislocation fields in $Y$ by their samples; products of bounded-degree polynomials satisfy the usual $H^1$ product estimate with uniformly bounded $C^1$ coefficients. The square-summed $H^1$ cost is at most $C_R\delta\sqrt a+C_{W,R}\mu\eps\sqrt a+o(\sqrt a)$ by the preceding estimates. In particular this counts the zeroth-order change $z'-z$, not merely products involving it. To see the product estimate for the remaining expansion, the sampled coefficients $(\lambda_j,\kappa_j,\theta_j)$ have supremum $O(\sqrt a)$ and square-summed norm $O(\sqrt a)$. Products of two linear pieces on the fixed patches therefore have square-summed $H^1$ norm $O_R(a)$, and products involving remainders are controlled by one factor bounded in rescaled $C^1$ and the other in the square sum. Alternatively use the first-jet smallness for the coefficient and its derivative following from \eqref{eq:weightedproduct}. Taylor expansion of the frozen $Y_{\alpha_j,\theta_j}$ in $\theta_j$ uses the same bounds. This gives \eqref{eq:expansion} with the bend terms coming exactly from \eqref{eq:centerline} and the two linear matrix products. In particular the $H^1$ error from substituting $z$ for $\tau-t_j$ in linear terms is bounded by the same errors (and is multiplied there by a small coefficient). Substituting these expansions into \eqref{eq:coremap} and integrating the identity for $\gamma_g$ gives
\begin{align}
\widetilde F_j&=Z_{\alpha_j}-t_je_t+\lambda_j V_b+\kappa_j V_0\notag\\
&\quad+\sum_{k=1}^2\theta_{k,j} V_k+\mathcal R_j,\notag\\
V_b&=z\Omega_*Y+\tfrac12 z^2\Omega_*e_t+\zeta V_{\rm coll,i},\notag\\
V_0&=zY+\tfrac12 z^2e_t,\notag\\
V_k&=\left.\partial_{\vartheta_k}Z_{\alpha,\vartheta}\right|_{\vartheta=0}.
\label{eq:expansion}
\end{align}
On the core omit the collar term. In this expression $V_b$ uses the reference collar jets, pulled to the frozen model; changing these jets or their $f_i$ to the actual angle changes the first-order error by $O_R(\delta+o(1))$. Products of the linear variations have summed physical size at most $C a^{-1}\norm{\xi}_\infty\norm{\xi}_2+o(a^{3/2})=O(a^2)+o(a^{3/2})$. The same claim holds for derivatives of the products, using the preceding $H^1$ oscillation bounds and the small rescaled $C^1$ bounds. We conclude
\begin{equation}\label{eq:coreerror}
a\left(\sum_j\norm{\mathcal R_j}_{H^1(P_{j,R})}^2\right)^{1/2}
\le C_R\delta a^{3/2}
+C_{W,R}(\sqrt\eps+\eps)\norm{\xi}_{\ell^2}
+o(a^{3/2}).
\end{equation}

\subsubsection{Differentiated bounds and tails}\label{sec:tails}
We now give the differentiated version of the chart comparisons, which is needed for the strong Schauder estimate, not just for weak area variations. For each fixed $k\ge1$ and small $\nu_1>0$, \eqref{eq:TU} and Sobolev embedding give
\begin{equation}\label{eq:scaledpoint}
a^{k-1}\norm{D^k(T,U,P_i)}_{C_a^{0,\alpha}}\le C_{W,k,\nu_1} a^{1/2-\nu_1},
\end{equation}
where $C_a^{0,\alpha}$ uses distances divided by $a$. For the $C^0$ term use the $H^{k+1+\nu_1}$ bound, and for the seminorm use $H^{k+1+\alpha+\nu_1}$ with the factor $a^\alpha$. For smooth composition defining $P_i$, the same estimate follows from the chain rule and the low $C^1$ bound (or first use the $H^s$ composition estimates). In particular all derivatives of normalized $P_i$ of positive order have this bound. Its absolute position divided by $a$ need not be small, but its value at $y=0$ is included exactly in $\gamma_g+d_i$, so only first-jet differences or position \emph{increments from the actual boundary} are used.

For scale, frame, and angles, \eqref{eq:allcontrol}, \eqref{eq:allframes}, and \eqref{eq:weightedproduct} give, for each fixed $k\ge1$,
\[
\norm{\partial_t^k(\lambda/a,R,\alpha,\theta)}_\infty
\le C_{W,k}\sqrt a.
\]
To convert to $t$ derivatives apply $\rho D_s$ repeatedly; nonzero derivatives of $\rho/a$ are small at the corresponding scaled orders. For the frame and angle include the smooth reference contribution, of order $O(a)$ or smaller. Although $\lambda/a$ need not converge to one uniformly on the whole axial circle, $\lambda/\lambda_j-1$ on each enlarged axial cell is $O(\sqrt a)$ in every fixed $C^k$ norm. The same holds for $R_j^{-1}R-I$, $\alpha-\alpha_j$, and $\theta-\theta_j$; moreover $\theta_j=o(1)$. Use one additional derivative to bound the rescaled Hölder seminorms. By the exact centerline integral \eqref{eq:centerline}, the normalized centerline differs from $u e_t$ by $O(\sqrt a)$ in these norms as well. Smooth dependence of the model maps then shows uniform $C^{k,\alpha}$ convergence of the normalized core parametrization to the frozen Scherk immersion on every fixed extended core (including at the height saddles).

For the collar maps, \eqref{eq:reparam} in $(\widehat s,\widehat y)$ coordinates has the differentiated bound $C_k(1+\widehat y)\sqrt a$ already proved. Composing with $(s(t),\lambda(t)r)$ has uniformly bounded rescaled first derivatives: $\rho/\lambda_j$ and $\lambda/\lambda_j$ are bounded above and below, and the cross term $r\lambda_t/\lambda_j$ is $o(1)$ for $r\le K_0|\log a|+2$. Each additional fixed derivative brings at most polynomial factors in $1+r$, because $t$ derivatives of the scale ratio are $O_k(\sqrt a)$ and the dependence on $r$ in this coordinate change is linear. Applying the chain rule to \eqref{eq:scaledpoint} and the fixed smooth base gives the corresponding bound $C_{W,k}(1+r)^{d_k}a^{1/2-\nu_1}$ for every positive-order normalized jet difference, after subtracting the base boundary first jet. The fixed smooth base jet changes over a physical distance $O(a(1+r))$. The actual collar first jet at the boundary is controlled by \eqref{eq:allboundaryjets}, and the actual conormal differs uniformly from the prescribed one by $O_W(\sqrt a)$. In the interpolation annulus integrate the jet differences from the common actual boundary value as in \eqref{eq:diffmaps}; this bounds the position difference as well. Thus all fixed extended charts converge to the frozen model in $C^{k,\alpha}$ with error $O_{W,R,\nu}(a^{1/2-\nu})$ for each fixed $\nu>0$. On logarithmic collars absorb polynomial logarithms by slightly increasing $\nu>\nu_1$. This proves uniform nondegeneracy of the actual charts, including the interpolation; the rescaled exterior has uniformly bounded geometry, including at the boundary. The argument is uniform on the full finite-dimensional parameter ball.

For tails one must avoid estimating the unweighted difference of positions of complete wings. In the $j$th normalized chart put
\[
\widehat B_j=\lambda_j^{-1}R_j^{-1}(B_i(s(t),\lambda(t)r)-\gamma_g(s_j)),
\quad h_j=\lambda(t)f_i(\alpha(t),t,r)/\lambda_j .
\]
Let $G_j,S_j$ be the metric and shape operator of this exact minimal support in the normalized chart. On radial strip $n'\le r\le n'+1$,
\[
(\widehat B_j)_t=R_j^{-1}(\rho B_s+\lambda_t rB_y)/\lambda_j,
\qquad
(\widehat B_j)_r=R_j^{-1}\lambda B_y/\lambda_j .
\]
At $r=0$ the two physical vectors are a boundary tangent and a unit conormal; the boundary tangent differs from $\gamma_g'$ by $d_s$. Using \eqref{eq:collar} with $R=n'+1$, the radial integral estimate on $B_s,B_y$, the scale oscillation estimate, and the bounded smooth jets of the original support gives
\begin{align}
\left(\sum_j(\norm{G_j-I}_2^2+\norm{S_j}_2^2)\right)^{1/2}
&\le C(1+n')^k\big[\sqrt a(1+\mu)\notag\\
&\qquad+C_W\mu\sqrt{a\eps}+o(\sqrt a)\big],\notag\\
\left(\sum_j\norm{h_j-f_i(\alpha_j,t,r)}_{H^1}^2\right)^{1/2}
&\le C(1+n')^k e^{-c n'}\sqrt a\notag\\
&\qquad\cdot(\mu+\delta+C_W\mu\eps+o(1)).
\label{eq:tailgeometry}
\end{align}
Here is a derivation uniform through the entire range of $n'$. Put $b=n'+1$ and sum over a fixed finite overlap of enlarged axial cells on each unit strip. At $y=0$, $B_y$ is unit and orthogonal to $B_s=\gamma_g'+d_s$. Hence the Gram matrix of $(\rho B_s,\lambda B_y)/\lambda_j$ differs from the identity by at most
$C(|\lambda/\lambda_j-1|+|d_s|)$, with the axial metric identity $\rho|\gamma_g'|=\lambda$. On the strip the additional column in $(\widehat B_j)_t$ is bounded by $C b|\lambda_t/\lambda_j|$. The square sums of the scale terms are bounded by $C(1+b)\sqrt a\mu+o((1+b)\sqrt a)$ by the scale equation; for $d_s$ the square sum is bounded by $Ca^{-1/2}\norm{d_s}_2\le C\delta\sqrt a(1+\mu)+C_W\mu\eps\sqrt a+o(\sqrt a)$. To replace the boundary first jets by the first jets on the strip, apply the radial fundamental theorem of calculus:
\begin{equation}\label{eq:radialFTC}
\begin{aligned}
&\left(\sum_j\int_{I_j^*}\int_{n'}^{n'+1}
|DB(s(t),\lambda(t)r)-DB(s(t),0)|^2\dd r\dd t\right)^{1/2}\\
&\hspace{35mm}\le C\sqrt b\norm{D^2 B}_{L^2(y\le C_0ab)} .
\end{aligned}
\end{equation}
Indeed, pointwise Cauchy--Schwarz costs at most $C ab$, and $\dd t=\rho^{-1}\dd s\asymp a^{-1}\dd s$; there is bounded overlap. The original smooth jets contribute $C\sqrt{ab}$ to the physical norm on the right, with absolute $C$ by local closeness. The perturbation is bounded by \eqref{eq:collar}, with its uniform polynomial dependence on $b$. The same estimates bound the shape operator: $|S_j|=\lambda_j|A_B|$, up to uniformly bounded coordinate matrices, and $\dd t\dd r\asymp a^{-2}\dd s\dd y$. Thus its square-summed $L^2$ norm is bounded by $C\norm{D^2B}_{L^2(y\le C_0ab)}$. Coordinate derivatives of scale do not create curvature terms in this intrinsic shape operator. The $W$-dependent smooth terms here are $O_W((1+b)^k a)= (1+b)^k o(\sqrt a)$; the only leading $W$-dependent terms contain $\mu\sqrt\eps$. All columns and their inverses remain uniformly bounded even at $b=O(|\log a|)$ by the scaled differentiated estimates.

For the height comparison use the exact identity
$h_j=(\lambda/\lambda_j) f_i(\alpha(t),t,r)$ and differentiate once. The $L^2$ and $H^1$ coefficient-freezing estimates just proved, with $\norm{\alpha_t}_2\le C\delta\sqrt a+C_W\mu\eps\sqrt a+o(\sqrt a)$, give the second inequality in \eqref{eq:tailgeometry} after multiplying by the exponential bounds for $f_i$ and its angle and coordinate derivatives. This also handles the term from differentiating $\lambda/\lambda_j$. The constants are polynomial in $b$ as stated up to $K_0|\log a|$; all little-oh factors are independent of $b$. For the actual graph use $\widehat h_j=\chi^{\rm out}_a(r)h_j$, where $\chi^{\rm out}_a=1$ for $r\le L_a-1$ and $0$ for $r\ge L_a$, with derivatives of every required order bounded independently of $a$. The cutoff error is not merely a per-cell error: on a strip with $b=n'+1$ its square-summed $H^1$ norm is bounded by
\[
C a^{-1/2} e^{-b}\mathbf 1_{\{b\ge L_a-1\}},
\]
using the explicit end expansion, uniformly bounded derivatives of the scale ratio and angle, and $O(a^{-1})$ cells. For any fixed $\gamma>0$, choose $K_0>2(1+\gamma)$. Then on these strips $a^{-1/2}e^{-b/2}\le C a^{1/2+\gamma}$. The cutoff contribution is therefore at most $C a^{1/2+\gamma} e^{-b/2}$ in the square sum, and fits the uniform little-oh in \eqref{eq:tailgeometry} with a possibly smaller exponent $c$. The strong differentiated error per strip is bounded in each fixed $C^{k,\alpha}$ norm by $C_k e^{-b}$ and has the same exponential majorant. Thus these statements apply to the actual cutoff height, not just the untruncated formula. No comparison beyond the outer overlap is necessary: the actual support there is exactly minimal.

We also need the strong version of \eqref{eq:tailgeometry}. On each normalized unit strip with $b=n'+1$, the same differentiated chart estimates show
\begin{equation}\label{eq:strongtail}
\begin{aligned}
\norm{G_j-I}_{C^{1,\alpha}}+\norm{S_j}_{C^{1,\alpha}}
&\le C(1+b)^d a^{1/2-\nu_1},\\
\norm{h_j-f_i(\alpha_j,t,r)}_{C^{2,\alpha}}
&\le C(1+b)^d e^{-cb}a^{1/2-\nu_1}.
\end{aligned}
\end{equation}
For the metric, differentiate the two tangent columns displayed above: at the boundary they give the Gram matrix specified after \eqref{eq:tailgeometry}; the change radially is bounded by the normalized second and higher jets of $B_i$, and each derivative of the factor $r\lambda_t/\lambda_j$ is polynomially small as just proved. The normal is a smooth function of the two tangent columns. The shape operator is the inverse metric times the normal component of the second derivative of this rescaled immersion. The normal components of second derivatives of the reparametrization vanish against the normal (they multiply tangent columns); the remaining terms are the rescaled physical second fundamental form. Thus $S_j$ and its first differentiated norms are bounded by the physical smooth second fundamental form times $\lambda_j$ and the normalized derivative bounds for the perturbation. This proves the first inequality directly, without differentiating an unscaled curvature bound. For the second use the exact graph height identity \eqref{eq:tailgeometry}, the smooth implicit-function expansion for the Scherk ends in Section~\ref{sec:model}, and the sampled coefficient comparison, applying the chain rule through order three and the resulting Hölder interpolation on the unit strips. The cutoff calculation preceding \eqref{eq:strongtail} includes the height cutoff in this differentiated estimate too. For the shape operator one may write explicitly, with $\widehat F=\widehat B_j$ and $\widehat N$ its unit normal, $S=G^{-1}(\langle\partial_{uv}\widehat F,\widehat N\rangle)_{uv}$. The scaled second and third derivatives and the uniformly bounded inverse metric then control its $C^{1,\alpha}$ norm. This formula applies to the actual reparametrized support, not to an independently differentiated bound for the unscaled curvature. Constants in \eqref{eq:strongtail} are independent of the strip number and uniform on the parameter ball.\\

\paragraph{\bf{Energy norm and test estimates, independent of the inverse.}}
Choose once and for all the hemispherical moment cutoff $\chi(|N_t|)$ of Section~\ref{sec:linear}, supported away from the equator and sufficiently close to one in $L^2$ as specified there. Fix an absolute model radius $R_0$ containing its support and a full starting strip in each wing. For an actual initial surface $M_a$ (with or without the fixed reference normal correction of Section~\ref{sec:reference}), let $P_j^B$ denote the disjoint half-period cells truncated at radius $B$ and $H_j^B$ their compactifications in the corresponding frozen hemispheres; $E_B$ is the complement of the retained cells. Pull back the latter spherical mass measure to the actual cells by the common charts, not by the actual Gauss map. On zero-boundary scalar sections set
\begin{equation}\label{eq:energy}
\norm u_\E^2=\int_{M_a}|\nabla u|^2\dd A
+\sum_j\int_{H_j^{R_0}} u^2\dd\omega_j+\int_{E_{R_0}}u^2\dd A .
\end{equation}
For fixed $a$ this is equivalent to the usual $H^1$ norm. On the compact starting strips the model mass measure is uniformly comparable to normalized area; on the wings the two tangent columns and their inverses are uniformly bounded in normalized units. These metric statements follow from the differentiated chart comparisons above and remain true after the reference correction, a smooth $O_L(a)$ normalized perturbation on fixed compact cores. They do not use any weak residual or linear estimate. For almost every $t$, and $r_*$ in the starting strip, the one-dimensional fundamental theorem of calculus gives
\[
|u(t,r)|^2\le2|u(t,r_*)|^2+
2|r-r_*|\int_{r_*}^r|u_r(t,q)|^2\dd q .
\]
Average over $r_*$, integrate in $t$, and use the scale invariance of Dirichlet energy in two dimensions. Summation over disjoint cells and a fixed finite overlap of enlarged cells proves
\begin{equation}\label{eq:striptest}
\sum_{j,i}\norm{u}_{H^1(P_{j,n'})}^2\le C(1+n')\norm u_\E^2,
\qquad
\norm{u|_{r=B}}_{L^2(\text{physical cut})}^2
\le Ca(1+B)\norm u_\E^2.
\end{equation}
Here $P_{j,n'}$ denotes an enlarged normalized unit strip on the indicated wing; the physical trace uses the additional length scale $a$. The constants are absolute up to the logarithmic cutoff for small $a$ after the support is fixed. The same compact-core metric equivalence, followed by summation of a finite number of strips, yields, for each fixed $B$,
\begin{equation}\label{eq:coretest}
\sum_j\norm{u}_{H^1(P_{j,B+2})}^2\le C(B)\norm u_\E^2 .
\end{equation}
In \eqref{eq:coretest} the patches are the enlarged fixed-radius cores of the chart comparisons, not single radial strips. Multiplication by any of the fixed smooth partitions used below is bounded in these normalized norms, with constants depending on the fixed patch and cutoff. By density these estimates hold for all energy tests. In particular there is no appeal here to the projected positivity proved later.

The area density of a normal graph over a support with metric $G$ and shape operator $S$ is
\begin{equation}\label{eq:areadensity}
\mathcal A(G,S;h,Dh)=\sqrt{\det G}\det(I-h S)
\sqrt{1+|(I-h S)^{-1}\nabla_G h|_G^2}.
\end{equation}
Because the support is minimal, its derivative $D_{(h,Dh)}\mathcal A(G,S;0,0)$ is zero. Comparing the derivative coefficients with those of the exactly minimal flat Scherk graph $f_j=f_i(\alpha_j,t,r)$ therefore gives
\begin{multline*}
|D_{(h,Dh)}\mathcal A(G_j,S_j;h_j,Dh_j)-
D_{(h,Dh)}\mathcal A(I,0;f_j,Df_j)|\\
\le Ce^{-c n'}(|G_j-I|+|S_j|)
+C(|h_j-f_j|+|Dh_j-Df_j|).
\end{multline*}
For a precise mean-value argument first subtract the derivatives at $(h,Dh)=(0,0)$ for each support. They are both zero, since $\operatorname{tr}S_j=0$. The integral of the derivative in $(h,Dh)$ along the segment from zero to $(h,Dh)$ now compares via smooth dependence on $G,S$, and is bounded by $C(|h|+|Dh|)(|G-I|+|S|)$. Next compare $(h,Dh)$ with $(f_j,Df_j)$ in the flat formula. All matrices remain in a uniformly nondegenerate set. The exact support minimality, rather than small curvature alone, is what eliminates the term without exponential decay.

For a test $vN_F$ along the graph normal, write the physical first variation instead against $b_v n_B$, where $b_v=v/(n_B\cdot N_F)$. The two tests differ only in a tangent direction, whose integrated variation is zero for compactly supported or zero-boundary tests. The reciprocal scalar product and its first scaled derivatives are bounded by the differentiated chart estimates. Compare the coefficient integrals against the same localized scalar test $b_v$ on the flat Scherk graph, for which the integral is zero. This argument needs neither a small derivative of the actual curvature nor a derivative of the weak error density.

By the elementary strip test bound \eqref{eq:striptest}, the following summation is valid in the energy dual. Using smooth test partitions in $t$ and $r$, the flat graph's first variation is zero on every such patch. For clarity, multiplication by the fixed-overlap cutoffs has bounded $H^1$ norm on the strip (their derivatives are bounded); the sum of strip estimates with the additional factor $\sqrt{1+n'}$ from \eqref{eq:striptest} is bounded by
$C\sum_{n'\ge R-1}(1+n')^{k+1}e^{-c n'}\le Ce^{-c'R}$.
The uniform little-oh factors in \eqref{eq:tailgeometry} can be taken outside this finite or infinite sum; no interchange of an uncontrolled limit with a growing number of strips is involved. Thus \eqref{eq:tailgeometry}, the coefficient estimate, and the physical first-variation factor $\lambda_j\asymp a$ give
\begin{equation}\label{eq:tailerror}
\norm{\mathcal H(F);r>R}_{\E^*}
\le Ce^{-c'R}(1+\mu)a^{3/2}
+C_W e^{-c'R}\sqrt\eps\norm\xi_{\ell^2}
+o(a^{3/2}),
\end{equation}
where the expression denotes the estimate with a radial tail partition rather than a discontinuous cutoff. Polynomial factors in $n'$ are absorbed in the exponential summation.

The same differentiated bounds give a uniform strong estimate in physical charts of radius $a$:
\begin{equation}\label{eq:strongH}
\sup_p a^2\norm{H(F)}_{C_a^{0,\alpha}(B_a(p))}
\le C_\nu a^{3/2-\nu}.
\end{equation}
On fixed cores this follows from $C^{2,\alpha}$ closeness to the exact model and the factor $a^{-1}$ converting normalized mean curvature to physical mean curvature. On a logarithmic strip let $\mathbf A=D_{(h,Dh)}\mathcal A$. Applying the integral Taylor formula in $(h,Dh)$ used for the weak comparison, now differentiating it once in the strip coordinates, yields
\begin{multline*}
\norm{\mathbf A(G_j,S_j;h_j,Dh_j)-
\mathbf A(I,0;f_j,Df_j)}_{C^{1,\alpha}}\\
\le C e^{-cb}(\norm{G_j-I}_{C^{1,\alpha}}+
\norm{S_j}_{C^{1,\alpha}})
+C\norm{h_j-f_j}_{C^{2,\alpha}}.
\end{multline*}
Here the subtracted first derivative at zero is identically zero, as a function of the coordinates, by exact base minimality. Smooth matrix inversion takes place in the same uniformly nondegenerate set; its differentiated coefficients are uniformly bounded. Each derivative on a height carries exponential decay. This gives the displayed differentiated inequality by the product rule and \eqref{eq:strongtail}. The Euler--Lagrange density is the zeroth graph derivative minus the coordinate divergence of the first graph derivative; it costs at most one derivative in this inequality. The flat Scherk density is zero. Converting to the scalar mean curvature divides by the normalized area ratio and the scalar product between the graph and base normals, which are uniformly bounded away from zero with bounded differentiated norms. The normalized curvature is consequently $O((1+b)^d e^{-cb}a^{1/2-\nu_1})$. At the cutoff the same conclusion follows from the arbitrary polynomial smallness of the height and its derivatives, and outside the cutoff $H=0$ exactly. Taking physical scaling proves \eqref{eq:strongH}. The same graph differentiation gives the curvature-potential bound on the tails
\begin{equation}\label{eq:curvtail}
|A_F|^2\dd A_F\le(1+Ce^{-c r})|A_B|^2\dd A_B+
Ca^{-2}e^{-c r}\dd A_B .
\end{equation}

Indeed, write the normalized graph as $F=B+h n_B$. Uniform bounds for the first three normalized jets of $B$ and the inverse of its metric imply uniform first and second derivative bounds for $n_B$. Hence $|D^k(F-B)|\le Ce^{-cr}$ for $0\le k\le2$, even in the outer cutoff strips. The area ratio is $1+O(e^{-cr})$, and the normalized matrix of the shape operator changes by $O(e^{-cr})$, by the smooth formulas for the metric, normal and second fundamental form. After converting curvature back to physical units, this bounds $|A_F|$ by $(1+Ce^{-cr})|A_B|+Ca^{-1}e^{-cr}$. Squaring and using $2xy\le e^{-cr}x^2+e^{cr}y^2$, together with the area ratio, proves \eqref{eq:curvtail}, reducing $c$ if necessary. Outside the cutoff the bound is immediate from $F=B$. The constants use only the uniformly bounded normalized jets, not derivatives of the unscaled curvature. These are the differentiated geometric hypotheses needed below.

\subsection{Translation forces and a reference correction}\label{sec:reference}

\subsubsection{Force identities}
Define the source functions on $S_\alpha$ by $w_k=-J(V_k\cdot N)$, with the variations of \eqref{eq:expansion}. The angular sources are identically zero sufficiently far out on each end: there $V_i$ is the restriction of a rigid infinitesimal rotation (or zero), whose normal component solves the Jacobi equation. The axial source is independent of the chosen origin of $z$: changing it adds a dilation and translation Jacobi field. If $p=N\cdot e_t$, $q=Y\cdot N$, then $Jp=0$, $J(q+tp)=0$. Hence
\[
w_0=-2\nabla t\cdot\nabla q-|\nabla t|^2p.
\]
This is periodic and exponentially decaying up to polynomial factors at the ends.

For completeness, with $J=\Delta+|A|^2$ the dilation identity $J(q+tp)=0$ implies $Jq=-2\nabla t\cdot\nabla p$, since $\Delta t=0$. Expanding $J(zq+\tfrac12 z^2p)$ gives exactly the displayed formula, including the coefficient of the last term. Translation and dilation are Jacobi variations because the corresponding Euclidean transformations preserve minimality. The definition of $z$ in a centered chart uses the \emph{actual model height} minus that cell's center; replacing the center by another constant adds only the dilation and translation Jacobi variations, so the scalar density is independent of centering. For $Y=X-te_t$ one has
$\nabla t\cdot\nabla q=Y^\top\cdot\nabla p-p|\nabla t|^2$,
$\diver_S Y^\top=1+p^2$ and $|\nabla t|^2=1-p^2$.

Indeed,
\[
D_{\nabla t}Y=D_{\nabla t}X-|\nabla t|^2e_t,\qquad
\langle Y,D_{\nabla t}N\rangle=Y^\top\cdot\nabla p .
\]
The second identity uses symmetry of the Weingarten operator.
The ambient divergence of the tangential projection of $Y$ along a minimal surface is the tangential trace of the derivative of $I-e_t\otimes e_t$, namely $1+p^2$. Therefore
\[
w_0p=-Y^\top\cdot\nabla(p^2)+(1-p^2)p^2
=2p^2-\diver_S(p^2Y^\top).
\]
On the two axial faces of a full period the flux cancels exactly, and on the ends $|p|\le Ce^{-r}$ whereas $|Y^\top|=O(1+r)$; the boundary length of a period at radius $r$ is bounded. The limit of the total boundary flux is zero. Integrating the resulting divergence identity on a period (the end boundary term involving $p^2$ vanishes) yields
\begin{equation}\label{eq:axialforce}
\int_{S_\alpha/(2\pi\mathbb Z)}w_0p\dd A=2\int p^2\dd A>0.
\end{equation}
Reflection in $t=0$ makes $w_0,p$ odd and transverse translations even.

For the angular sources let $\mathsf R$ be rotation by $\pi/2$ in the transverse plane and $e_1,e_2$ the representative ray directions. On the two rays $e_i,-e_i$ the prescribed rotations are $+\vartheta_i/2,-\vartheta_i/2$. Consequently the ambient derivative of the rotated ray, measured at distance $r$ with its own offset rotated as well, is
\[
V_i=\tfrac12r\,\mathsf R e_i+O(1)
\quad\text{on \emph{both} opposing wings of pair }i.
\]
It vanishes on the other two wings far out. To see the signs explicitly, on the second wing the derivative is $-\tfrac12r\,\mathsf R(-e_i)=\tfrac12r\,\mathsf R e_i$. With $U_i=V_i\cdot N$, the wing asymptotics imply
$\partial_r U_i=\tfrac12\mathsf R e_i\cdot N_\infty+O((1+r)e^{-cr})$.
Thus for the Jacobi translation $b\cdot N$ and a complete period truncated at $r=r_1$, Green's formula for $-J$ gives
\[
\int w_i(b\cdot N)\dd A
=-\int_{\partial}\big((b\cdot N)\partial_\eta U_i-U_i\partial_\eta(b\cdot N)\big)\dd l.
\]
The two axial faces cancel by periodicity; on either contributing wing $N_\infty$ is a unit multiple $\pm\mathsf R e_i$ (the normal orientation does not change the product), so the integrand in the first term tends to $\tfrac12 b\cdot\mathsf R e_i$. The outward unit conormal tends to $\partial_r$ and the length tends to $2\pi$. Letting $r_1\to\infty$ yields
\begin{equation}\label{eq:transforce}
\int_{S_\alpha/(2\pi\mathbb Z)}w_i(b\cdot N)\dd A=-2\pi b\cdot\mathsf R e_i
\quad(i=1,2).
\end{equation}

The other Green term tends to zero, since the normal derivative of a translation decays exponentially and the rotation field grows at most linearly. The angular variations are even in $t$, so axial pairings vanish. The full-period force matrix $\mathcal D(\alpha)$ with translation rows and parameter columns is thus the direct sum of $2\int p^2$ and $-2\pi[\mathsf R e_1\ \mathsf R e_2]$.

Its axial entry is uniformly bounded below on the compact angle interval: by Gauss-map nondegeneracy $p$ is nonzero on an open central patch, and the smooth family gives a positive uniform integral there. Its upper bound follows from bounded core geometry and the exponential tails. The determinant of the transverse block is nonzero since the crossing angle stays away from $0,\pi$. These bounds are independent of any exterior geometry. They concern the infinitesimal rotations of the exact model; the separate estimates in Sections~\ref{sec:exterior}--\ref{sec:charts} identify those rotations with the actual conormal controls and account for their moving-domain error, rather than assuming this flux alone describes the physical surface. Thus $\mathcal D(\alpha)$ and its inverse are uniformly bounded. It is important that the pairing be a complete-period pairing; the off-diagonal axial/transverse pairings on single hemispheres need not vanish.

\subsubsection{Remove the leading reference error}
Let $h_0=-J(V_b\cdot N)$ for the intrinsically orthogonal reference construction above, including the collar interpolation. Changing the origin of $z$ in the reference bending variation changes it by a Euclidean rotation and translation, hence $h_0$ is periodic. Equivalently, $h_0$ is the scale derivative at zero of the rescaled area gradient of the reference bent tower. In the tails the reference supports are exactly minimal. To check the scale derivative, take fixed $r$ first and form the rescaled unbridged disk and catenoid collars at scale $a$. Their metric and intrinsic shape operator at $a=0$ are $I,0$. Their derivatives at zero in any fixed number of $t,r$ derivatives are polynomials of bounded degree in $r$ (the Taylor coefficients of the smooth collars and the circular frame); the wings have the same height $f_i(\pi/4,t,r)$. For every scale the derivative of \eqref{eq:areadensity} at zero height is zero by exact minimality. Subtract this zero before differentiating in scale. Each remaining term has at least one height or height derivative and its differentiated coefficients have polynomial growth. The graph Euler--Lagrange derivative, area ratio and normal projection therefore give $D^kh_0=O_k((1+r)^{k'}e^{-r})$. This is an estimate on the derivative at zero for every $r$, not a claim that the uncut rescaled reference immersions are uniformly close at arbitrarily large physical radius. The reference bending is even under axial reflection in the following sense. In the rotating frame the reference skew matrix exchanges the axial direction and the radial direction, annihilating the vertical direction, so $D_{\mathcal R}\Omega_*D_{\mathcal R}=-\Omega_*$. Under reflection of a centered period, $z$ changes sign, while the transverse vector and radial cutoff reflect equivariantly. Both terms $z\Omega_*Y$ and $z^2\Omega_*e_t/2$, and the collar terms from the equivariant fixed supports, therefore transform as ambient vectors under $D_{\mathcal R}$. Their scalar normal components and the resulting Jacobi source are even. Changing the center adds only rigid motions, as above. Hence $h_0$ pairs to zero with the odd axial translation $p$. Use \eqref{eq:transforce} to choose constants $\beta_1,\beta_2$ such that $h_0+\beta_1w_1+\beta_2w_2$ is orthogonal to all three translations.

On the one-period quotient, the Gauss-map compactification is a sphere with four removed points. Here are the details of the bounded periodic solve used in place of a separate exponentially decaying solve with four wing-dislocation parameters. Fix $0<\gamma<1$ and suppose a periodic, reflection-even scalar forcing $F$ has a uniform $C^{0,\alpha}$ bound on the core and its unit-wing-strip norms are at most $C_F e^{-\gamma r}$. Subtract the two angular sources with their coefficients determined by the transverse block of \eqref{eq:transforce}; the axial pairing is zero by parity. All three translation pairings of the resulting forcing vanish. This remains true for the reference forcing, polynomial factors in its exponential bound being absorbed by decreasing $\gamma$.

In particular
\begin{equation}\label{eq:refsolve}
-Jv=-h_0-\beta_1w_1-\beta_2w_2 .
\end{equation}
Set $h=(-K)g=N^*g_{\Sph}$ and divide the right-hand side by $-K$. In the sphere coordinate near a puncture $p_i$, the distance $d$ to $p_i$ is comparable to $e^{-r}$ and $-K\asymp e^{-2r}$. To check the distance assertion, the wing equation gives $f=c_\alpha e^{-r}\cos t+O(e^{-2r})$, with the same bound after differentiating; the two components of the change in its Gauss map have leading terms proportional to $e^{-r}\cos t,e^{-r}\sin t$. The divided forcing is therefore bounded by $C_F d^{\gamma-2}$ and belongs to $L^p$ for any $1<p<2/(2-\gamma)$. The same bounds hold uniformly on compact angle intervals. Its spherical pairings with the three coordinates are exactly the original physical-area translation pairings. On the sphere, $-\Delta_{\Sph}-2$ has kernel precisely the degree-one harmonics and is Fredholm on $W^{2,p}$; in their $L^2$-orthogonal complement its inverse has bounded $L^p\to W^{2,p}$ norm. This follows from the spherical spectral decomposition and the elliptic $W^{2,p}$ estimate with the kernel removed (equivalently, the latter estimate and compactness give the bounded inverse after the Fredholm alternative). The kernel condition holds for the $L^p$ right-hand side by duality against the smooth harmonics. The unique solution in this complement is reflection-even, since the reflected right-hand side and the kernel projection are unchanged. In particular its $W^{2,p}$ norm is bounded by a constant times $C_F$, its Dirichlet energy is finite, and Morrey embedding gives $v=c_i+O(C_F d^{\gamma'})$ at each puncture, with $c_i=v(p_i)$ and any $0<\gamma'<2-2/p$. Thus, fixing such a $\gamma'$, we have
\[
|c_i|+\norm v_{C^0}\le C C_F,\qquad
\norm{v-c_i}_{C^{2,\alpha}([0,2\pi]\times[r,r+1])}\le C C_F e^{-\gamma' r}.
\]
For the last inequality, apply the uniform interior estimates on enlarged unit strips to $v-c_i$: its equation on the original wing has forcing $F_{\rm corrected}+|A|^2 c_i$ up to the overall sign, and that forcing is $O(C_F e^{-\gamma r})$ in $C^{0,\alpha}$ since the wing curvature decays exponentially. The coefficients in the original normalized wing coordinates and their inverses have uniformly bounded differentiated norms. The lower $C^0$ term in this estimate is the Morrey bound just proved, not an unweighted bound for $v$ itself. This proves the required differentiated decay toward four possibly nonzero constants. We do not set these four constants to zero or assume that three translation parameters can achieve that. The weak radial-cutoff argument below is what allows us to keep them.

Choose a cutoff $\chi_L$ equal to one for $r\le L$ and zero for $r\ge2L$, with $k$th radial derivative $O(L^{-k})$, and put $v_L=\chi_Lv$. The cutoff error is especially simple at the level of its scalar density:
\[
J(v_L-v)=(\chi_L-1)Jv+2\nabla\chi_L\cdot\nabla v+v\Delta\chi_L.
\]
The first term decays exponentially by the equation; the second does also, with an additional $L^{-1}$. On an end $\Delta r=O(e^{-cr})$ and $|\nabla r|$ is bounded, as follows from the exponential graph derivatives. Thus $\Delta\chi_L=O(L^{-2})+O(L^{-1}e^{-cr})$ on the transition. Since $v$ is bounded, the nonexponential part of the density is $O(L^{-2})$ on $L\le r\le2L$. For clarity about the constants, in the physical first variation the coefficient of this density on cell $j$ is $\lambda_j^2$, so $\norm{(\lambda_j^2)}_{\ell^2}\le C a^{3/2}$ with absolute $C$. On each unit strip the square-summed normalized $L^2$ size of the tests is at most $C\sqrt{1+r}\norm u_\E$ by \eqref{eq:striptest}; multiplication by the nonnegative partition and the source cutoff, both bounded by one, needs no derivative in the scalar-density estimate. Cauchy--Schwarz in the cell index followed by radial summation gives
\[
 C a^{3/2}L^{-2}\sum_{L-1\le b\le 2L+1}\sqrt{1+b}\norm u_\E
 \le C a^{3/2}L^{-1/2}\norm u_\E .
\]
The exponentially decaying terms sum to the same or a smaller bound. Thus the coefficient of $L^{-1/2}$ is independent of both the later source radius $R$ and the exterior Dirichlet inverse. The identical argument for localized tests in extended cells has bounded overlap and needs no commutator with an axial cutoff, since the error is estimated directly as a scalar density. We may therefore take $\omega(L)=C L^{-1/2}$ in the energy-dual estimate, with an absolute constant.

Add a normal graph of physical height $\lambda(\tau)^2 v_L(p)$ in the core (with $\tau=t$ on the wings) to the initial immersion of Section~\ref{sec:charts}. It has support in $r<2L$ and changes all fixed-core differentiated bounds by $O_L(a)$ in rescaled units.

In normalized cell $j$ this graph equals $\lambda_j v_L N_{\alpha_j}$ to first order. Indeed $\lambda(\tau)^2/\lambda_j=\lambda_j L_j(z')^2$ and the normal in the actual chart converges to the frozen normal in fixed $C^1$ norms. The difference has square-summed $H^1$ size $o(\sqrt a)$ since $\norm{(\lambda_j)}_{\ell^2}=O(\sqrt a)$ and its support has fixed radius. Comparison of the frozen model with the orthogonal reference on that support changes its Jacobi coefficients and the reference bend and rotation sources by $O_R(\delta)+o(1)$, by the smooth Scherk family. The bias uses $\lambda_j\rho_j$ instead of $\lambda_j^2$, which differs by $O_W(a^3)$ per cell because $\lambda-\rho=O_W(a^2)$ in supremum norm. Hence the coefficient normalization is consistent with the scalar force map, not just its sign. Its first-order contribution to the physical weak variation is $\lambda_j^2(-Jv_L)$, with the remainders bounded by \eqref{eq:coreerror}. Together with the term from $\rho\beta$ in \eqref{eq:balance}, the reference part in each cell is $\lambda_j^2(h_0+\sum\beta_iw_i-Jv_L)$, up to $O_R(\delta)$ in its normalized coefficient and $o(a^{3/2})$ after summation. The use of $\rho$ rather than $\lambda$ in the bias incurs only $o(a^{3/2})$ by \eqref{eq:lambda}. The squared sum of the coefficients $\lambda_j^2$ is $O(a^3)$, so the reference error has size $C\omega(L)a^{3/2}$.

\subsubsection{The source map and geometric comparison}
Use a fixed smooth overlapping cell partition $\psi_j$ in $t_0$, translated by half-periods, reflected equivariantly, and equal to one on each moment support defined below. Such supports are a fixed positive distance from the cell interfaces in the common reference charts, uniformly in the compact angle interval, by their support away from the equator and the smooth model identification. Make the transition of $\psi_j$ within that margin. All frozen models are evaluated at the absolute model phase specified by the reference coordinates (a cell center is only an origin for polynomial variations). In particular we do not identify consecutive half-periods by a pure half-period translation that would reverse a transverse label. Define $G_a\xi$ by its weak action in the frozen charts: with $\psi_j$ the partition and a fixed radial cutoff equal to one until $R$ multiply the model sources by
\begin{equation}\label{eq:Gnormalization}
\lambda_j^2a^{-2}\xi_{0,j},\qquad
\lambda_ja^{-1}\xi_{k,j}\quad(k=1,2),
\end{equation}
and test $\psi_j v$ against the model area measure. The domain identifications are those of \eqref{eq:coremap}--\eqref{eq:diffmaps}. A cutoff or partition chosen in this manner causes only the exponentially small wing error and a difference controlled by $\norm{\Delta\xi}$. The normalization is for the weak functional; its scalar density in physical area has the additional $a^{-2}$ scale.

More explicitly, on the common abstract surface let $\Phi_j$ denote the frozen model immersion on the enlarged reference patch, with its fixed phase, and let $\chi_R$ be the common wing cutoff. Put $s_{0,j}=\lambda_j^2/a^2$, $s_{1,j}=s_{2,j}=\lambda_j/a$. For any lattice vector $\zeta$ (the map is defined before projecting to low frequencies),
\begin{equation}\label{eq:Gexact}
(G_a\zeta)(v)=
\sum_{j,k}s_{k,j}\zeta_{k,j}
\int \psi_j\chi_R(w_k\circ\Phi_j)v\,\dd A_j.
\end{equation}
For clarity, the full notation for this linear map is $G_{a,\xi}$: the initial surface is built with parameters $\xi$, so at fixed $\xi$ its frozen models and normalizations are held fixed and the map is linear in the separate source argument $\zeta$. We suppress the dependence on $\xi$ as with $Q_a,K_a,B_a$ below. In the fixed-point argument the same map at $\xi$ is used for both the actual initial residual and the correcting source; one must not rebuild the geometry with $\zeta$ in the linear equation. Here $\dd A_j$ is the normalized model measure on the common parameter patch, not the physical area measure. This expression also specifies all measure factors on overlapping charts. The coefficients $s_{k,j}$ come from the physical first variation factor $\lambda_j$ times the normalized displacement coefficients $\kappa_j=\lambda_j\sigma_j$, $\vartheta_{k,j}$ respectively (the reference bias is treated separately). The two powers of $\lambda_j$ in the axial entry are essential.

To see that this is the actual leading source, in a normalized immersion chart write the area first variation as $\int\mathfrak a(DF):DY$ for displacement $Y$. The matrix-valued function $\mathfrak a$ is smooth on uniformly nondegenerate first derivatives. On each fixed chart Lipschitz continuity therefore bounds the first-variation difference by $C\norm{D(F-\widetilde F)}_2\norm{DY}_2$. To check the differentiated Taylor error, let $d_j=\widetilde F_j-(Z_{\alpha_j}-t_je_t)$ in normalized coordinates, including the reference normal correction. The estimates above give
\[
a\left(\sum_j\norm{d_j}_{H^1(P_{j,R})}^2\right)^{1/2}
\le C_{W,R,L}a^{3/2},\qquad
\sup_j\norm{d_j}_{C^1(P_{j,R})}=o(1).
\]
For the linear pieces use $\norm{\lambda_j}_{\ell^2}=O(\sqrt a)$,
$\norm{\kappa_j}_{\ell^2}+\norm{\theta_j}_{\ell^2}=O(\sqrt a)$; for the remainders use \eqref{eq:coreerror}. The pointwise area-gradient coefficient Taylor remainder is bounded by $C|Dd_j|^2$, hence its square-summed $L^2$ norm, multiplied by $a$, is at most
\begin{equation}\label{eq:taylorweak}
Ca\sup_j\norm{Dd_j}_\infty
\left(\sum_j\norm{Dd_j}_2^2\right)^{1/2}=o(a^{3/2}).
\end{equation}
Cauchy--Schwarz and the fixed-core test norm (a consequence of \eqref{eq:energy} and \eqref{eq:striptest}) justify this calculation for all energy tests, not just smooth bounded tests. Smooth tests are dense. No second derivative of the displacement is used in this weak Taylor step.

Taylor expansion about the minimal frozen model identifies the linear term against a normal test with $-J$ of the normal variation; for tangential variations the first-order normal gradient at a minimal immersion is zero. Physical scaling multiplies the first variation against a fixed displacement by $\lambda_j$. This yields \eqref{eq:Gnormalization} from \eqref{eq:expansion}. More precisely use the displacement $vN_{\alpha_j}/(N_{\alpha_j}\cdot N_{M_a})$ in the normalized chart, with the factor $1/\lambda_j$ when representing a fixed physical test displacement in normalized coordinates. The normal component on the actual surface is exactly $v$ in physical units. The area factor $\lambda_j^2$ and this displacement factor $1/\lambda_j$ give the net multiplier $\lambda_j$. The reciprocal scalar product converges to one in the requisite rescaled $C^1$ norm by Section~\ref{sec:tails}. As on the tails the original and modified tests differ by a tangential field. Multiplying the linear residual by the difference of this factor from one adds only $o(a^{3/2})$, by the same square-summed bound; the exact model's first variation against any of these localized vector fields is zero. Derivatives of the partition belong to the test, not to the distributional mean curvature.

For the strong part, the sources on fixed cores are smooth model densities with a bounded smooth cutoff. Their actual density is obtained by dividing the model integral's measure by the physical area measure (the factor is $\lambda_j^{-2}$ times a uniformly bounded smooth rescaled Jacobian ratio). Thus their rescaled local $C^{0,\alpha}$ norm is at most $C_R\norm\xi_{\ell^2}=O(a^{3/2})$. The reference correction is smooth and $O_L(a)$ in rescaled differentiated charts, so its physical mean-curvature contribution to the strong norm is $O_L(a^2)$. This verifies the asserted strong estimate for the difference $E_{a,\xi}$, not merely for the uncorrected surface.

To avoid an ambiguity of cutoffs in this argument, fix $\chi_R$ equal to one through radius $R$, zero beyond $R+1$, and perform the core comparisons on patches extended to $R+2$ (changing fixed-radius constants only). The identity
\[
v=\sum_j\psi_j\chi_R v+\sum_j\psi_j(1-\chi_R)v
\]
on the tower is exact; beyond its cutoff the actual support has zero area gradient. Apply the weak core comparison to the first sum and the strip estimate to the second using a bounded-overlap radial partition. Use \emph{the same} $\chi_R$ in \eqref{eq:Gexact}. All linearized core terms are evaluated against the cutoff test, not differentiated as cutoff sources. For such tests tangential variations at the minimal frozen model have zero linearized normal gradient, and there is no flux across chart interfaces. The residual of the reference correction is estimated against this same cutoff test, while the actual curvature on the complementary strip partition is estimated by \eqref{eq:tailerror} (the correction is supported in $r<2L$). Thus the weighted Taylor estimate and the reference-source separation give precisely the force functional used in the reduced matrix; there is no additional commutator source of size $a^{3/2}$ at $r=R$.

Here is a precise combined weak Taylor estimate to record the dependencies. Put $v_j=\psi_j\chi_Rv$, write $d_j=\mathfrak d_j+\mathcal R_j$ for the corrected normalized chart displacement, where
$\mathfrak d_j=\lambda_jV_b+\kappa_jV_0+\sum_k\theta_{k,j}V_k+\lambda_j v_LN_j$ is its first-order part (with the reference collar variation included in $V_b$). All pairings below are over the frozen enlarged patch. If $b_a(R)=\sup_j\norm{d_j}_{C^2}=o(1)$, the integral Taylor formula and \eqref{eq:coretest} give
\begin{align}
&\left|\mathcal H(M_a)(\chi_Rv)
-\sum_j\lambda_j\int v_j[-J_j(\mathfrak d_j\cdot N_j)]\dd A_j\right|\notag\\
&\quad\le C(R)a\left[
\left(\sum_j\norm{\mathcal R_j}_{H^1}^2\right)^{1/2}
+b_a(R)\left(\sum_j\norm{d_j}_{H^1}^2\right)^{1/2}
\right]\norm v_\E.\label{eq:weaktaylorcombined}
\end{align}
Indeed, for the normalized model the first derivative of the area-gradient map at a minimal immersion against $v_jN_j$ is the Jacobi pairing of $d_j\cdot N_j$ with $v_j$. To see why it depends only on the normal component, differentiate the vanishing first variation under a tangential reparametrization, using a local extension of that reparametrization on the support of the test; any variation of the test itself pairs with the zero first variation. The residual linear pairing with $\mathcal R_j$ is bounded by the local $H^1$ norms by integration by parts. The quadratic remainder of the area-gradient coefficient is pointwise bounded by $C|Dd_j|^2$. The change of the test from $v_jN_j$ to $v_jN_j/(N_j\cdot N_{M_a})$ costs at most $C(R)b_a(R)\norm{v_j}_{H^1}$, since both normals are expressed in the same normalized frame and their $C^1$ difference tends uniformly to zero. This last change therefore has the same product bound as the quadratic remainder. Finally $\lambda_j\asymp a$ multiplies the normalized first variation. These local estimates summed by Cauchy--Schwarz give \eqref{eq:weaktaylorcombined} without taking a derivative of the curvature density. The estimate \eqref{eq:coreerror} extends to the reference correction as proved above. The $C(R)$ arising from fixed compact comparisons can be taken independent of the exterior and of $1\le L<(R-2)/2$: the reference $v$ is fixed, and the derivatives of its cutoff are bounded by absolute constants at these orders.

Combining \eqref{eq:weaktaylorcombined}, \eqref{eq:coreerror}, \eqref{eq:tailerror} and the reference correction proves the required quantitative comparison for the corrected initial surface $M_a=M_{a,\xi}$:
\begin{proposition}[Geometric error estimate]\label{prop:geometry}
With $R>2L+2$ fixed and sufficiently large, $\mathcal H(M_a)=G_a\xi+E_{a,\xi}$ where
\begin{equation}\label{eq:geoerror}
\norm{E_{a,\xi}}_{\E^*}
\le
C(L^{-1/2}+e^{-cR}+C_R\delta)a^{3/2}
+C_{W,R}(\sqrt\eps+\eps)\norm\xi_{\ell^2}
+o(a^{3/2}).
\end{equation}
Moreover $\sup_p a^2\norm{E_{a,\xi}}_{C_a^{0,\alpha}(B_a(p))}=O(a^{3/2-\nu})$ for each fixed $\nu>0$. Frozen core geometry converges uniformly in fixed finite differentiated norms, adjacent frames, angles and normalized scales differ by $o(1)$, and the exterior has the curvature estimate \eqref{eq:curvtail}. These statements are uniform over \eqref{eq:ball}. More precisely, for fixed $W,M,\eps,L,R$ the last term of \eqref{eq:geoerror} is bounded by $a^{3/2}\omega_{W,M,\eps,L,R}(a)$ with $\omega_{W,M,\eps,L,R}(a)\to0$ independent of $\xi$; none of the estimates divides by $\mu$, so the bound includes $\xi=0$ and all intermediate radii of the parameter ball. The constants in the first, reference term of \eqref{eq:geoerror} do not use the stability constant of the bridged support.
\end{proposition}
For precision, in this comparison the local first-order expression before separating the reference error, tested against $\psi_jv$ with the normalized model measure, is
\[
\lambda_j^2 h_{0,j}
+\lambda_j\kappa_jw_{0,j}
+\sum_{k=1}^2\lambda_j\theta_{k,j}w_{k,j}
+\lambda_j^2(-J_jv_L).
\]
Here the frozen version of $h_0$ includes the pulled-back reference collar terms, and the smooth angle changes in this expression have the $\delta$ cost proved in the reference-correction comparison. Substituting $\kappa_j=\lambda_j\sigma_j$, $\theta_j=\vartheta_j+\rho_j\beta$ gives exactly \eqref{eq:Gnormalization} on the non-bias terms. Replacing $\lambda_j\rho_j$ by $\lambda_j^2$ in the bias changes the weak coefficient by $O_W(a^3)$ per cell, i.e.\ $O_W(a^{5/2})$ in square sum. The remaining reference contribution is $\lambda_j^2(h_0+\beta\cdot w-Jv_L)$ up to the stated $\delta$ and little-oh errors. Multiplying the model sources by the common fixed-radius cutoff loses at most an exponentially small factor in their energy-dual estimate, by \eqref{eq:striptest}; the phase and the partition used in this identification are exactly those in \eqref{eq:Gexact}. Thus the force matrix calculated from this same $G_{a,\xi}$ in Section~\ref{sec:linear} has the correct sign, phase and scaling, not merely the correct dimension.

For use in the choice of constants, the error budget in the weak dual norm, after the factor $\norm v_\E$ is removed, is therefore as follows:
\begin{align*}
\text{reference truncation: }& C L^{-1/2}a^{3/2};\\
\text{logarithmic wings: }& C e^{-cR}a^{3/2}
       +C_{W,R}\sqrt\eps\norm\xi+o(a^{3/2});\\
\text{compact chart and reference discrepancies: }&
       C_R\delta a^{3/2}
       +C_{W,R}(\sqrt\eps+\eps)\norm\xi+o(a^{3/2});\\
\text{area Taylor and test-normal errors: }& o(a^{3/2}).
\end{align*}
Here $\mu\le M$ is bounded by an absolute fixed constant, so the $1+\mu$ in the leading logarithmic tail is harmless. Uniform remainders in the first two geometric lines come from the scale-weighted estimates \eqref{eq:allcontrol}--\eqref{eq:allboundaryjets}, the integrated comparisons \eqref{eq:collarweak}--\eqref{eq:coreerror}, and the exponentially summable strip majorants of \eqref{eq:tailgeometry}; the last line is bounded by $C_{W,R,L}b_a(R)a^{3/2}$. All radii except the outer logarithmic cutoff are fixed at this stage. In particular the sum of remainders defines a single modulus tending to zero uniformly in $\xi$ for the fixed construction parameters. No estimate of the form $o(\norm\xi)$ is used at the center of the ball.

The independence of the first coefficient is the reason for including $\mathcal D d^0$ in \eqref{eq:balance}; otherwise a first-order residual proportional to the exterior Dirichlet-to-Neumann norm would remain in the reference error. All uses of its possibly large norm in the displayed construction multiply the frequency errors or terms tending to zero with $a$ for fixed $W$.

\begin{figure}[ht]
\centering
\includegraphics[width=.47\textwidth]{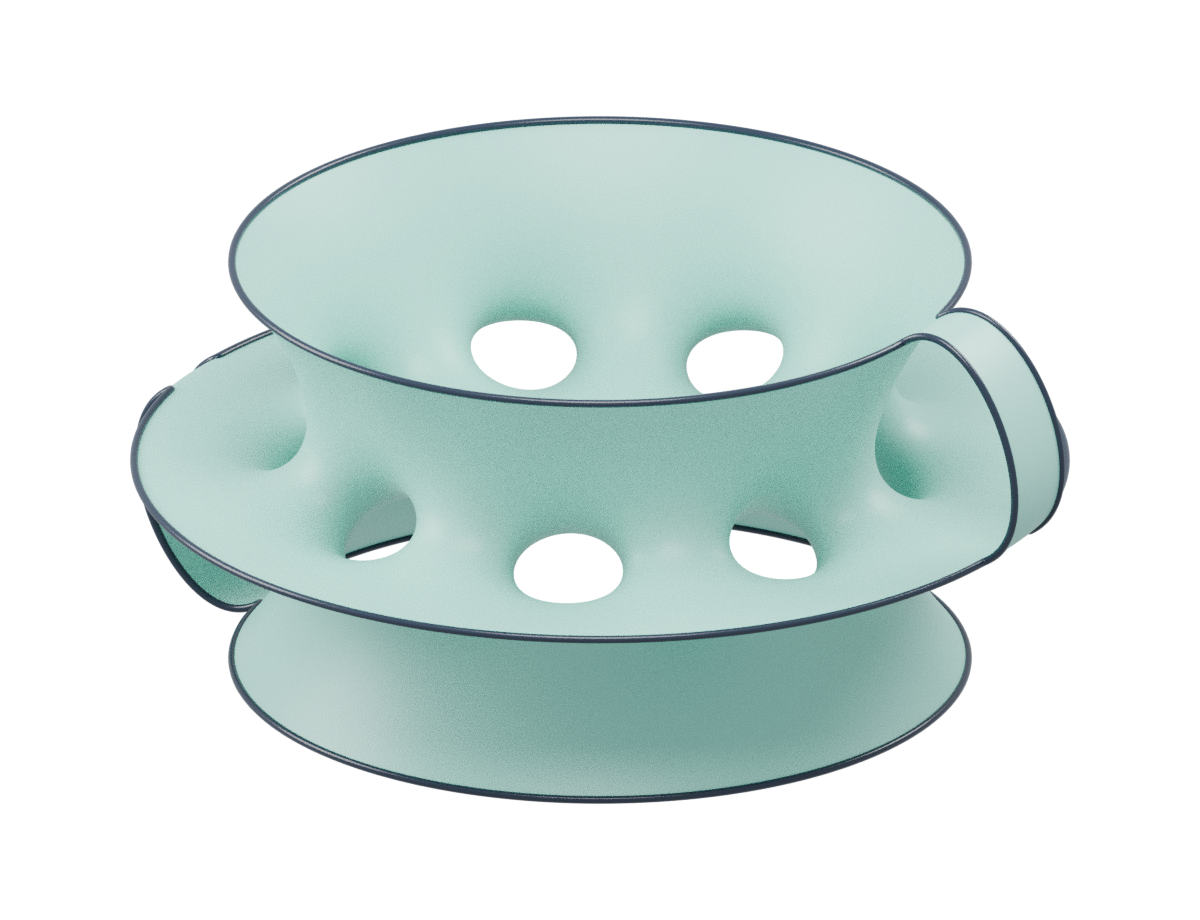}\hfill
\includegraphics[width=.47\textwidth]{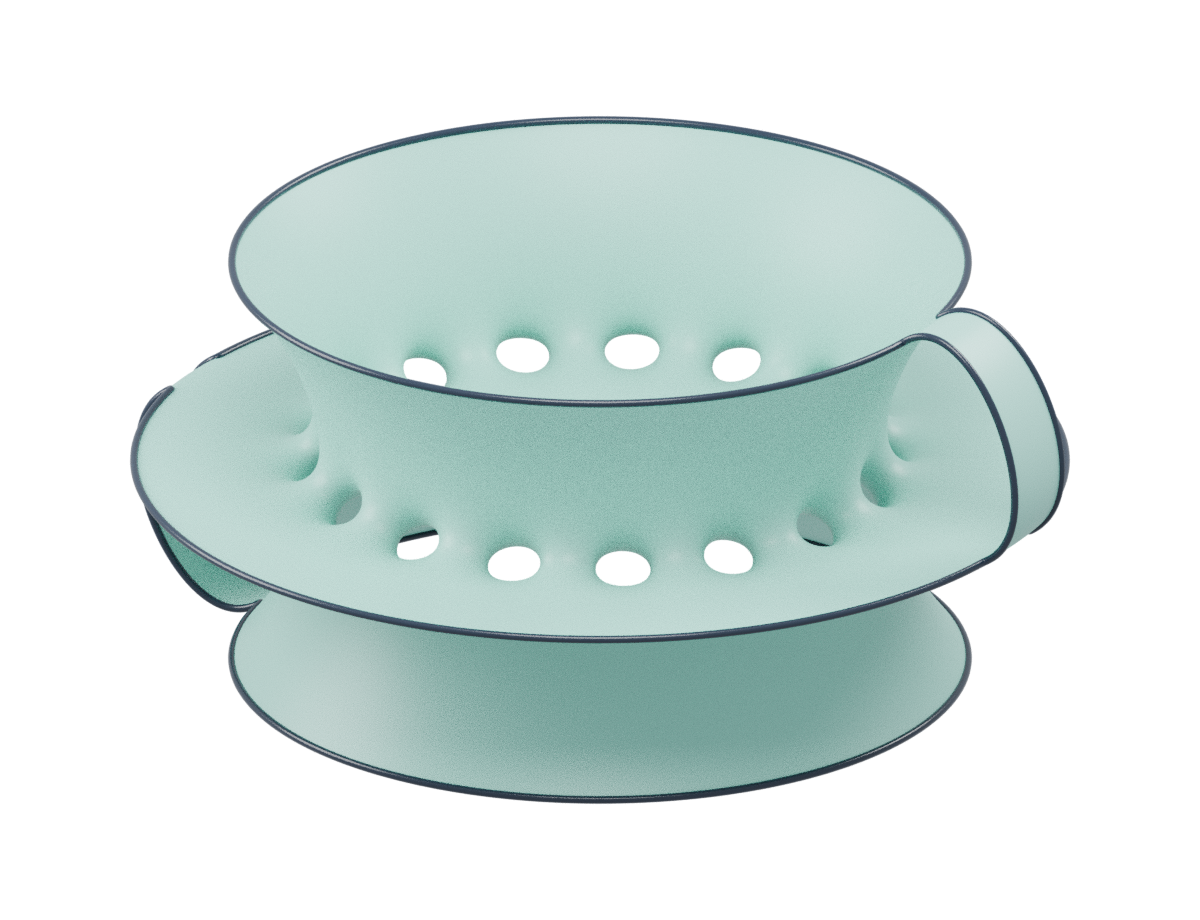}
\caption{Geometric models with eight and sixteen Scherk periods bent around the waist, and the same two boundary bands. For the unbridged part the rendering uses
$\sinh((r-\cosh z)/a)\sinh(z/a)=\eta(r,z)\cos(m\theta)$,
$a=1/m$ in the unit-waist reference, where $\eta$ cuts the oscillation off near the three boundaries. The ribbons and joined curve are schematic, and the level set is not asserted minimal. The analytic construction uses exact exterior graphs and a nonlinear correction instead.}
\label{fig:resolved}
\end{figure}

\subsection{The uniform projected and reduced linear theory}\label{sec:linear}
The goal is not a uniform inverse of the ordinary Jacobi operator. On longer Scherk towers approximate translation modes can vary on a long longitudinal scale. Instead, we prove an augmented estimate with a geometrically meaningful source map. This section uses the common charts, their differentiated convergence and curvature-potential bound, the elementary energy test estimates, and the exact definition \eqref{eq:Gexact} of the source map. In particular it does not use the small weak error \eqref{eq:geoerror} to prove the linear estimates. Thus the linear inverse and the geometric residual estimate are separate inputs to nonlinear closure, rather than consequences of one another. No general desingularization theorem is used.

\subsubsection{Energy, exterior estimate and moment functionals}
Let $Q_a$ be the area Hessian on $M_a$ at normal height zero:
\[
Q_a(u,v)=\int_{M_a}(\nabla u\cdot\nabla v+(H^2-|A|^2)uv)\dd A.
\]
The convention for $H$ here is the sum of principal curvatures, and the formula follows by differentiating \eqref{eq:areadensity}. The $H^2$ term is a small form perturbation in the central and wing regions (it is zero outside the cutoff), by the rescaled curvature estimates; alternatively it can be retained throughout the comparisons. All sections vanish on $\Gamma$. For the projected argument we can first use the full real zero-trace space and all moment vectors, without imposing reflection; the estimates below hold there. The reflection-invariant scalar subspace and its equivariant moment space are taken for the augmented inverse and final construction. This convention permits arbitrary localized tests in the near-null proof.

We use the energy norm and the fixed-core and strip bounds from \eqref{eq:energy}--\eqref{eq:coretest}. Their proof precedes the geometric weak estimate and does not use this section's coercivity or the reduced inverse.

For a fixed $R$, let $P_j^R$ be the single actual half-period core with its wings truncated at $R$, and let $H_j^R$ be the corresponding compact part of the frozen hemisphere. These pieces partition the retained region up to their common interfaces. Use the actual reference parametrization of Section~\ref{sec:charts} on each piece to identify $u$ with a function $u_j$ on $H_j^R$. From Proposition~\ref{prop:geometry}, after normalizing by $\lambda_j$, its metric and curvature potential differ from the frozen ones by $o_R(1)$ in the coefficients of the area Hessian (including the $H^2$ term). The gradient part of the area Hessian is invariant under constant scaling in dimension two, and the potential is transported with its area factor. The model's conformal Gauss metric gives $q_j^{R}$ exactly. Consequently, for any two energy fields,
\begin{equation}\label{eq:formcomparison}
\begin{aligned}
&\left|\sum_j q_j^R(u_j,v_j)-Q_a(u,v;\cup_j P_j^R)\right|\\
&\qquad\le o_R(1)\norm u_\E\norm v_\E .
\end{aligned}
\end{equation}
Indeed each normalized coefficient difference is $o_R(1)$ in supremum norm, and the square sum of the fixed-$R$ local $H^1$ norms is at most $C_R\norm u_\E^2$ by the strip estimate and the core mass. Summing by Cauchy--Schwarz loses no factor $m$. The identical estimate holds for finitely overlapping extended patches with local tests. Uniformity here is for each fixed comparison radius before $a\to0$, not for arbitrary $R=R(a)$. In this section retain the notation $R$ for the source cutoff of \eqref{eq:Gexact}, and use $B$ for an auxiliary truncation of the tower, allowed to be larger or smaller than $R$ provided $B>2L+2$ and it contains the moment supports. All comparisons just described apply with $B$ in place of $R$ by the geometric chart estimates on arbitrary fixed extended cores. The auxiliary radii below may depend on the fixed support and the previously fixed construction parameters; after choosing them we only decrease $a$. They never alter $G_{a,\xi}$.

Strict Dirichlet stability on the fixed cut support gives a Robin inequality for unrestricted cut-boundary traces:
\[
Q_{W^c}(u,u)\ge c_W\norm u_{H^1}^2-C_W\norm{\Tr u}_{L^2(\partial W^c\setminus\Gamma)}^2.
\]
If no such pair of constants existed, choose fields $u_n$ with $\norm{u_n}_{H^1}=1$, vanishing on $\Gamma$, and $Q_{W^c}(u_n,u_n)+n\norm{\Tr u_n}_2^2<1/n$. The smooth bounded potential gives a uniform lower bound for $Q_{W^c}(u_n,u_n)$; hence the traces on the cut tend to zero. Take a weak $H^1$ and strong $L^2$ limit. Weak continuity of the trace and lower semicontinuity of the gradient give a zero-trace limit with nonpositive form, which is zero by strict Dirichlet stability. Thus the potential integrals tend to zero, and the original inequality forces $\norm{\nabla u_n}_2\to0$. This contradicts normalization. This inequality transfers to the deformed exterior, cut at a fixed rescaled radius $B>2L+2$. Identify it with $W^c$ at the original physical $s$ by $(s,y)\mapsto (s,y+\chi_*(y)B\lambda(t(s)))$ in the extended conormal chart, with $\chi_*=1$ near the collar boundary and zero farther in. Its radial derivative is positive for small $a$ and it maps onto the domain cut at $r=B$. Compose with $\Psi_i^{\rm ext}$ in the original coordinates of the solved support. The map is $O_B(a)$-close in position and $o_B(1)$-close in $C^1$ (use $\lambda_s=O_W(\sqrt a)$ and the explicit extension estimate). In particular this small physical identification is distinct from the possibly non-small angular relabeling \eqref{eq:actualjoin} used for continuity at fixed $a$. Second derivatives of this particular identification are not needed for the intrinsic potential: the physical curvature is that of the minimal supporting graphs on the moved domain. These graphs converge in $H^{2+\kappa}$ in the original coordinates by \eqref{eq:TU}, so the curvature potentials converge in $L^{1+\epsilon_1}$: for instance with $\kappa=1/8$, the second derivatives converge in $L^{9/4}$ (below the two-dimensional $H^{1/8}$ Sobolev exponent $16/7$), while the metric and normals converge uniformly. Squaring gives convergence in $L^{9/8}$, so one may take $\epsilon_1=1/8$. The form comparison uses $H^1\hookrightarrow L^{18}$ on the fixed two-dimensional domain. Composition with the collar identification preserves this conclusion: its Jacobians are uniformly bounded, and for the fixed smooth limiting potential the change is $o_B(1)$. The form error is then $o_B(1)\norm u_{H^1(E_B)}^2$ by the fixed-domain two-dimensional Sobolev embedding. The Robin boundary penalty on the moving cut is $O_W(a(1+B))\norm u_\E^2$ by the trace estimate and is zero on $\Gamma$.

Passing from support to the actual normal graph beyond this cut changes the gradient form by $Ce^{-cB}\int_{E_B}|\nabla u|^2$. The potential estimate \eqref{eq:curvtail} has a first term $(1+Ce^{-cr})|A_B|^2$ and a second term $Ca^{-2}e^{-cr}$. The excess from the first absorbs into the error: the fixed reference curvature is uniformly bounded in the original collar, the perturbation is $o(1)$ as a form by the preceding $H^{2+\kappa}$ argument, and the graph equals the support beyond the collar. For the second, the area factor cancels $a^{-2}$; \eqref{eq:striptest} and $\sum_{n'\ge B-1}(1+n')e^{-cn'}\le Ce^{-c'B}$ bound the total. For this auxiliary coercivity bound it is harmless to allow the tail constant to depend on $W$. In fact $B$ can be selected after $W$ is fixed, unlike $R$ in \eqref{eq:geoerror}. These arguments give
\begin{equation}\label{eq:extform}
Q_a(u,u;E_B)\ge c_W\norm u_{H^1(E_B)}^2-
(C_W e^{-c'B}+o_B(1))\norm u_\E^2.
\end{equation}
For later use the same arguments give an upper bound on the positive curvature term, not just a lower form bound. Fix any sufficiently large comparison radius $B$. On the retained cores the normalized $|A|^2$ times the area measure has uniformly bounded coefficients, so the fixed-core test bound controls its integral against $u^2$. On $E_B$, the first term of \eqref{eq:curvtail} has uniformly bounded $L^{1+\epsilon_1}$ norm when pulled back to the fixed cut support; apply H\"older and the fixed-domain Sobolev embedding into $L^{2(1+\epsilon_1)/\epsilon_1}$. The second term is bounded by the strip estimate and the exponential sum. The term $H^2$ is bounded by $2|A|^2$ pointwise. Hence
\begin{equation}\label{eq:formbound}
\norm{|A|u}_2+\norm{\nabla u}_2\le C_W\norm u_\E,\qquad
|Q_a(u,v)|\le C_W\norm u_\E\norm v_\E.
\end{equation}
This holds uniformly in $a$ and in the allowed parameters. It will be used twice: in bounding the reduced matrix and in estimating the nonlinear third variation. Its proof does not assume coercivity of the full form.

Let $H_j$ denote the frozen full upper or lower hemisphere. Choose a smooth function $0\le\chi(|N_t|)\le1$ supported away from the equator and close to one in $L^2(H_j)$. Use the three localized moments
\[
\ell_{j,k}(u)=\int_{H_j}\chi\,uN_{j,k}\dd\omega_j
\]
on their supports, pulled back by the actual charts. The supports lie strictly inside individual hemispherical regions, uniformly away from the cell interfaces and wing punctures. Denote by $\mathsf M$ the common positive definite matrix $\int\chi NN^T\dd\omega$; its axial--transverse entries vanish, and the two transverse diagonal entries are equal. The map $\ell$ into the full cyclic moment space is bounded by an absolute constant in $\E$. An explicit local right inverse is
\[
 \mathcal L_a c=\sum_j\chi_j\,(\mathsf M_2^{-1}c_j)\cdot N_j,
 \qquad \mathsf M_2=\int_H\chi^2NN^T\dd\omega ,
\]
where $\chi_j$ is the pullback of $\chi(|N_t|)$ to the retained cell and each term is extended by zero. The same positive definite matrix $\mathsf M_2$ works on both hemispheres; nonnegativity and the choice of $\chi$ guarantee invertibility of $\mathsf M$ and $\mathsf M_2$. Disjoint supports give $\ell\mathcal L_a c=c$. Uniform chart comparison gives $\norm{\mathcal L_a c}_\E\le C\norm c$ with absolute $C$, independently of $m,W$. This lift also commutes with the reflection and depends continuously on the fixed-$a$ geometry.

\subsubsection{Hemisphere spectral estimates}
On a hemisphere define $q(u,v)=\int(\nabla u\cdot\nabla v-2uv)\dd\omega$. If $u$ is orthogonal to the three coordinates, write $u=b+w$ with $w$ mean zero. The Neumann spectrum on a hemisphere (even reflection at the equator) has first nonconstant eigenspace spanned by the two transverse coordinates, eigenvalue $2$, and the next eigenvalues are at least $6$. Thus $\norm{\nabla w}_2^2\ge6\norm w_2^2$. On the upper hemisphere $\int z=\pi$ and $\int(z-1/2)^2=\pi/6$, giving $2\pi b^2\le\norm w_2^2/3$ by the orthogonality to $z$. Consequently
\begin{equation}\label{eq:hemi}
q(u,u)\ge \tfrac5{11}\norm u_{H^1(H)}^2.
\end{equation}
If only the localized moments vanish, subtract the ordinary translation projection. Indeed $\int uN_k=\int (1-\chi)uN_k$, so $\norm{\Pi u}_{H^1}\le C\norm{1-\chi}_{L^2}\norm u_2$. With $w=u-\Pi u$ use \eqref{eq:hemi} and the boundedness of $q$ to bound $q(u,u)\ge (5/11)\norm w_{H^1}^2-C\norm{\Pi u}_{H^1}\norm u_{H^1}$. Choose $\chi$ sufficiently close to one in $L^2$ once for both hemispheres; then $q(u,u)\ge (5/22)\norm u_{H^1}^2$. This choice determines the moment supports used in \eqref{eq:energy}.

A second version does not impose moment constraints. Let
$b_\partial=(2\pi)^{-1}\int_{\partial H}u$ and let $\Pi$ be the spherical $L^2$ projection onto the three coordinate functions. For $b_\partial=0$ decompose $u$ into its angular average and its zero-angular-average part; they are orthogonal for the $L^2$ and Dirichlet integrals. The angular average has Dirichlet trace zero on the equator. Its odd extension across that equator belongs to $H^1(\mathbb S^2)$ and the first eigenfunction in its axisymmetric subspace is the axial coordinate (restricted to the hemisphere); all remaining eigenvalues are at least $6$. Even extension of the zero-angular-average part removes the constant eigenfunction, and its only eigenfunctions of eigenvalue $2$ are the transverse coordinates. No Neumann derivative condition is imposed on the original $H^1$ function for this even extension. The ordinary spectral gap on the full sphere therefore gives
\[
 q(u,u)\ge \tfrac47\norm{u-\Pi u}_{H^1(H)}^2
 \quad\text{if }b_\partial=0.
\]
To treat general $u$ use $w=u-b_\partial$, whose equatorial mean is zero, and the exact identity
\[
 q(w,w)=q(u,u)+4b_\partial\int_H u-4\pi b_\partial^2.
\]
The square of $\norm{(1-\Pi)u}_{H^1}$ is at most twice that of $\norm{(1-\Pi)w}_{H^1}$ plus $2b_\partial^2\norm{(1-\Pi)1}_{H^1}^2$. Consequently for absolute positive constants $c_0,C_0$,
\begin{equation}\label{eq:hemi2}
 q(u,u)\ge c_0\norm{u-\Pi u}_{H^1(H)}^2
 -C_0\big(|b_\partial|\norm u_{H^1(H)}+|b_\partial|^2\big).
\end{equation}
It is essential to keep the constants of the negative error terms separate from the coefficient of the signed Jacobi form. A common-factor upper bound $C(q(u,u)+|b_\partial|\norm u_{H^1}+|b_\partial|^2)$ for the squared distance to translations would be false even for $u=1$, since $q(1,1)=-4\pi$. The lower bound \eqref{eq:hemi2} is the form needed for summation. The crucial extra quantity is the equatorial mean, not the full trace.

\subsubsection{Adaptive filling of the punctures}
For any $u\in\E$, first choose a large fixed integer $B_1>\max(R_0+2,2L+3,R+2)$ and a large fixed integer $N_0$. Among $N_0$ disjoint unit radial strips with right endpoints $B_1+1,\ldots,B_1+N_0$, choose $B$ such that
\[
 \sum_{j,i}\int_{I_j\times[B-1,B]}|D_{t,r}u|^2\dd t\dd r
 \le C N_0^{-1}\norm u_\E^2 .
\]
This follows from the uniform wing metric equivalence, since the total energy on the disjoint strips is bounded by the energy of the actual surface. Here $I_j$ is its half-period axial interval and $i$ denotes one of the four wings. The interval of choices is fixed before $a\to0$; in particular all its radii lie inside the logarithmic cutoff eventually.

On each omitted spherical cap use its half-period wing coordinates. If $b_{ji}$ is the average of $u_j$ on $I_j\times[B-1,B]$ in flat strip measure, extend by
$b_{ji}+\chi_1(r-B)(u_j(t,2B-r)-b_{ji})$ for $B\le r\le B+1$, with $\chi_1=1$ near zero and $0$ near one, and by $b_{ji}$ farther out. This is a true $H^1$ extension up to the hemispherical equator and the puncture (constant on a neighborhood of the puncture). Adjacent hemispherical extensions need not agree away from their retained arcs. The gradient on the extra strip is bounded in $L^2$ by the gradient on the reflected strip and the difference from its mean, hence by the last strip's energy using the fixed-rectangle Poincar\'e inequality. Dirichlet energies on the Scherk wing and sphere are equal by conformality, and the wing chart metric is uniformly equivalent to the flat strip metric. The compactified spherical mass on the extended cap is bounded by $Ce^{-cB}$ times the squared $H^1$ norm on the last strip plus $Ce^{-cB}|b_{ji}|^2$. Summing and applying \eqref{eq:striptest} bounds this by $C(1+B)e^{-cB}\norm u_\E^2$. The retained spherical mass beyond $R_0$ is also bounded by an absolute multiple of the energy, since $\sum_{b\ge R_0}(1+b)e^{-cb}<\infty$. No growing number of strips or cells enters the constants.

Writing $U_j$ for the extended field on the corresponding hemisphere gives
\begin{align}
 \sum_j\norm{U_j}_{H^1(H_j)}^2&\le C\norm u_\E^2,\notag\\
 \sum_j q_j(U_j,U_j)+c_W\norm u_{H^1(E_B)}^2
 &\le Q_a(u,u)+\mathfrak e\,\norm u_\E^2,\label{eq:extension}\\
 \mathfrak e&\le C N_0^{-1}+C_W e^{-cB_1}
     +o_{B_1+N_0}(1).\notag
\end{align}
The second estimate uses \eqref{eq:formcomparison} on the retained regions and \eqref{eq:extform} on the complement. The added cap term in $q_j$ is at most its added gradient energy because the spherical potential is nonpositive. Polynomial factors in $B$ are absorbed by reducing the exponent in $e^{-cB_1}$. All little-oh estimates for the chosen $B$ are uniform over its finite set of possible values as well as over the geometric parameter ball; choosing $B$ depending on $u$ causes no continuity issue, since the extension is used solely in this proof of inequalities and not in the definition of the operator or the right inverse.

One also has, for small $a$ after the auxiliary radii are fixed,
\begin{equation}\label{eq:extensioncontrol}
 \norm u_\E^2\le
 C\left(\sum_j\norm{U_j}_{H^1(H_j)}^2+
 \norm u_{H^1(E_B)}^2\right).
\end{equation}
In fact the two terms control the gradients on the disjoint retained cells and exterior by uniform metric equivalence; the spherical mass within $R_0$ is retained unchanged, and the only missing physical $L^2$ term in \eqref{eq:energy} is that on $R_0\le r\le B$. Its bound is $C a^2\sum_{b\le B+1}(1+b)\norm u_\E^2=o_{B_1+N_0}(1)\norm u_\E^2$ by \eqref{eq:striptest} and $\lambda_j\asymp a$. Absorb it for small $a$. The equivalence constant can therefore be taken absolute; no lower bound for $c_W$ independent of the support is needed.

If $\ell(u)=0$ the extensions preserve all moment constraints. Let $C_e$ be the absolute constant in \eqref{eq:extensioncontrol} and $c_H=5/22$. Applying the localized moment inequality in \eqref{eq:extension} gives
\[
 Q_a(u,u)\ge
 \left(\frac{\min(c_H,c_W)}{C_e}-\mathfrak e\right)\norm u_\E^2 .
\]
Put $\epsilon_* = \min(c_H,c_W)/(4C_e)$. Choose $B_1,N_0$ so the exponential and averaging errors together are at most $\epsilon_*$. Then take $a$ small so the remaining error is also at most $\epsilon_*$. These choices do not affect the source cutoff or the reference correction. We obtain the uniform projected coercivity
\begin{equation}\label{eq:proj}
Q_a(u,u)\ge c_W'\norm u_\E^2\quad\text{on }V_a:=\ker\ell.
\end{equation}

\subsubsection{Reduction to moment space and small-energy modes}
For every moment vector $c$ there is a unique $\eta_c$ with $\ell(\eta_c)=c$ and $Q_a(\eta_c,V_a)=0$: use the local moment right inverse and Lax--Milgram on $V_a$ using \eqref{eq:proj}. In particular
\begin{equation}\label{eq:eta_bound}
\norm{\eta_c}_\E\le C_W\norm c.
\end{equation}
Define the symmetric reduced matrix $K_a$ by
$d^TK_ac=Q_a(\eta_c,\eta_d)$.

The uniform boundedness of the form on $\E$ and \eqref{eq:eta_bound} give
\begin{equation}\label{eq:Kbound}
|d^TK_ac|\le C_W\norm{\eta_c}_\E\norm{\eta_d}_\E
\le C'_W\norm c_{\ell^2}\norm d_{\ell^2},
\qquad \norm{K_a}_{\ell^2\to\ell^2}\le C'_W,
\end{equation}
independently of the number of cells and uniformly on the parameter ball. This is an upper bound only; no uniform lower bound on $K_a$ is asserted.
Then
\begin{equation}\label{eq:weaknear}
Q_a(\eta_c,v)=(K_ac)\cdot\ell(v)
\end{equation}
for every zero-trace energy test, because $v-\eta_{\ell(v)}\in V_a$. The lift and Hessian reduction have been defined on the full spaces. Reflection of the unique reduced field gives the reduced field for the reflected moments, so $K_a$ commutes with the reflection. In particular the unrestricted test identity remains valid for an equivariant $c$; the right hand side sees only the equivariant component of the test moments. We restrict $K_a$ to the equivariant moment subspace for the final dual inequalities.

Take $u=\eta_c$ and the extension just made. On $H_j$ let $z_j=|N_t|$. It is a Dirichlet zero mode with outward spherical conormal derivative $-1$ on the equator. Green's formula for this smooth spherical function against the $H^1$ extension gives
$q_j(U_j,z_j)=-\int_{\partial H_j}U_j$. Multiply $z_j$ by a smooth radial cutoff equal to one until $B-2$ and zero beyond $B-1$, and pull back to the actual cell, extending by zero across the equator. The resulting tests lie in $H^1$ because $z_j=0$ on each equatorial interface, and they vanish before the radial seam. On each model wing $|z_j|+|D_{t,r}z_j|\le Ce^{-cr}$, so the spherical $H^1$ norm of the cutoff difference is $Ce^{-cB}$. Arbitrary linear combinations of the actual tests with coefficients $e_j$ have energy at most $C\norm e_{\ell^2}$: their supports have disjoint interiors, the model spherical mass and Dirichlet energy of the tests are uniformly bounded, and the additional physical wing mass is bounded by the squared scale times the normalized strip mass. For fixed auxiliary radii the actual chart comparison gives these bounds with absolute constants for small $a$. The model-form comparison on the support of the tests uses \eqref{eq:formcomparison} and \eqref{eq:striptest}; the cutoff difference is paired with $U_j$ on the full hemisphere using the first bound of \eqref{eq:extension}. Duality in the coefficients $e_j$ and \eqref{eq:weaknear} give
\begin{equation}\label{eq:meantrace}
 \left(\sum_j\left|\int_{\partial H_j}U_j\right|^2\right)^{1/2}
 \le C\norm{K_ac}+
 (Ce^{-cB_1}+o_{B_1+N_0}(1))\norm u_\E .
\end{equation}
This estimates the \emph{full} equatorial means of the filled hemispheres, including their added cap traces. No assertion about normal derivatives of the reduced field is involved.

Write $\Pi_j U_j=d_j\cdot N_j$, and sum the corrected lower bound \eqref{eq:hemi2}. Put $b_{\partial,j}=(2\pi)^{-1}\int_{\partial H_j}U_j$. The mean-error sum is bounded by
\[
 C\norm{b_\partial}_{\ell^2}\left(\sum_j\norm{U_j}_{H^1}^2\right)^{1/2}
 +C\norm{b_\partial}_{\ell^2}^2
\]
by Cauchy--Schwarz. Retain the positive exterior term in \eqref{eq:extension}; it is crucial for the absolute near-null bound below. Use $Q_a(u,u)=c^TK_ac$, \eqref{eq:eta_bound}, \eqref{eq:Kbound} (in particular $\norm{K_ac}^2\le C_W\norm{K_ac}\norm c$), and \eqref{eq:meantrace}. More explicitly let $r_c=\norm{K_ac}$, $n_c=\norm c$, and $\omega_B=Ce^{-cB_1}+o_{B_1+N_0}(1)$. Then $\norm{b_\partial}_{\ell^2}\le C r_c+C_W\omega_B n_c$, and $r_c\le C_W n_c$. The sum of the mean errors is at most $C_W r_c n_c+C_W(\omega_B+\omega_B^2)n_c^2$. The remaining extension error is at most $C_W\mathfrak e n_c^2$. Thus the coefficient on $r_c n_c$ is independent of the auxiliary radii and of the requested tolerance. For any prescribed $\tau_0>0$, first choosing $B_1,N_0$ sufficiently large and then $a$ sufficiently small yields
\begin{equation}\label{eq:translationapprox}
 \mathfrak d(u)^2+\bar c_W\norm{u}_{H^1(E_B)}^2
 \le C_W\norm{K_ac}\norm c+\tau_0\norm c^2,
 \qquad
 \mathfrak d(u)^2:=\sum_j\norm{U_j-d_j\cdot N_j}_{H^1(H_j)}^2 ,
\end{equation}
where $\bar c_W=c_W/c_0>0$ (rescaling the constants in the preceding inequalities), and $B>R+2$ is the adaptive truncation. The constant multiplying $\norm{K_ac}\norm c$ may depend on $W$ but not on $\tau_0$ or the number of cells. In particular, for any $\eta>0$ we can make both $\mathfrak d(\eta_c)$ and $\norm{\eta_c}_{H^1(E_B)}$ at most $\eta\norm c$ on the relative near-null set, by choosing $\tau_0$ and the threshold $\norm{K_ac}/\norm c$ smaller than suitable multiples of $\min(1,\bar c_W)\eta^2$. No lower bound on $\bar c_W$ independent of $W$ is needed. In particular this is a small-residual estimate, not an assertion that the reduced Hessian is positive.

The transverse coefficients match across adjacent cells by continuity of the trace: take fixed closed subarcs of their shared two opposing equatorial arcs away from the punctures. Choose them in the reference half-period interface, so their two pullbacks from the actual surface are literally the same scalar trace. The smooth frozen model identifications and their Gauss maps on either side differ by $o(1)$ in $C^1$ there, using the adjacent-angle and frame estimates. On these subarcs the two transverse coordinate functions span a two-dimensional space and their Gram matrix in any fixed positive smooth arc measure has eigenvalues bounded below uniformly in the compact angle interval. In fact a transverse linear function vanishing on even one open equatorial arc is identically zero. Subtract the two approximating translation traces and account for the $o(1)$ difference of identifications, then use the fixed-domain $H^1$ trace inequality for their errors. Squaring and summing gives
\[
\sum_j|d_{j+1,\perp}-d_{j,\perp}|^2
\le C\sum_j\norm{U_j-d_j\cdot N_j}_{H^1}^2+o(1)\norm d^2.
\]
The axial coordinates vanish on those arcs and must instead be matched weakly by normal derivatives. Choose a smooth test $\phi_j$ across each shared arc with positive trace integral bounded below, supported near a fixed compact subarc and away from every puncture. Use one smooth reference-chart test across the interface, not separate tests with unrelated traces on the two halves. These tests have uniformly bounded $H^1$ norms and finite overlap, so $\norm{\sum e_j\phi_j}_\E\le C\norm e_{\ell^2}$ for arbitrary coefficients $e$. In the frozen hemisphere integration by parts is exact for each linear coordinate. The outward equatorial derivatives of the transverse coordinates vanish; those of $N_t$ are $-1,+1$ on upper and lower hemispheres. The two spherical integrals of the test on the shared arc have difference $o(1)$ and each is bounded below, because the two model identifications converge in $C^1$. Thus the sum of the two frozen forms on translations equals, up to alternating sign,
$\gamma_j(d_{j+1,t}-d_{j,t})+o(1)(|d_j|+|d_{j+1}|)$ with $\gamma_j\ge c>0$. On the retained supports of the tests, replacing translations by $u$ costs at most the $H^1$ errors in \eqref{eq:translationapprox}, and replacing frozen by actual forms costs $o(1)\norm u_\E$ in square sum by \eqref{eq:formcomparison}. Finally \eqref{eq:weaknear} and boundedness of the test combination and $\ell$ give
$|\sum e_j Q_a(u,\phi_j)|\le C\norm{K_ac}\norm e_{\ell^2}$.
Taking the dual $\ell^2$ norm bounds the whole vector of interface fluxes, without assuming pointwise normal-derivative traces of $u$. Hence
\[
\norm{\Delta d_t}\le C\norm{K_ac}
+C\left(\sum_j\norm{U_j-d_j\cdot N_j}_{H^1}^2\right)^{1/2}+o(1)\norm d .
\]
Here the labels of $d_j$ use the same local transverse and axial axes as the models, not the sign of the hemisphere. More explicitly, on the interface at $t=(j+1)\pi$, write $\iota_j=+1$ for an upper hemisphere and $-1$ for a lower one (not the geometric dilation parameter $\sigma_j$). Then the frozen outward derivatives of $d_j\cdot N_j$ and $d_{j+1}\cdot N_{j+1}$ are $-\iota_j d_{j,t}$ and $+\iota_j d_{j+1,t}$, respectively. If $\dd l_j,\dd l_{j+1}$ are the two equatorial arc-length measures pulled back to a compact common interface subarc, their ratio is $1+o(1)$ in smooth norms there by the model identification and adjacent-angle estimate. The coefficient $\gamma_j=\int\phi_j\dd l_j$ is uniformly positive for the chosen positive bump. Thus the interface pairing detects the ordinary difference of the axial coefficients, not an alternating-sign difference. The bound $\norm d_{\ell^2}\le C\norm u_\E$ follows from the spherical projection and the extension estimate, so the $o(1)$ errors can be made smaller than any prescribed multiple of $\norm c$ using \eqref{eq:eta_bound}.

The original moment vector satisfies $c_j=\mathsf M d_j+O(\norm{U_j-d_j\cdot N_j}_{H^1})$. Combining the estimates (and \eqref{eq:Kbound}) gives the crucial near-null estimate
\begin{equation}\label{eq:slow}
\norm{\Delta c}^2\le C_W\norm{K_ac}\norm c+\tau_0\norm c^2 ,
\end{equation}
where $\tau_0$ is arbitrarily small for all sufficiently small $a$ (decrease the tolerance in \eqref{eq:translationapprox} first to absorb fixed trace and projection constants). In particular, given $\kappa_0>0$, take $\tau_0\le\kappa_0^2/2$ and $\lambda_0\le\kappa_0^2/(2C_W)$. Then
$\norm{K_ac}\le\lambda_0\norm c$ implies $\norm{\Delta c}\le\kappa_0\norm c$. These thresholds and smallness of $a$ are uniform on the full geometric parameter ball by Proposition~\ref{prop:geometry}. If $c=0$ all assertions hold trivially.
This conclusion has no dependence on the number of cells.

\subsubsection{Absolute near-null bound from exterior energy}\label{sec:nearnull}
The constant in \eqref{eq:eta_bound} depends on the support. On near-null vectors the retained exterior energy gives an absolute bound instead. Write $n_c=\norm c$, $r_c=\norm{K_ac}$, and $b_j=\mathsf M^{-1}c_j$. Since the moment supports are retained unchanged in the filled hemispheres,
\[
 c_j-\mathsf M d_j=\int_{H_j}\chi N_j(U_j-d_j\cdot N_j)\dd\omega_j.
\]
The fixed inverse of $\mathsf M$ and Cauchy--Schwarz give
\begin{equation}\label{eq:bd}
 \norm{d-b}_{\ell^2}\le C\mathfrak d(\eta_c),\qquad
 \norm{d}_{\ell^2}\le C(n_c+\mathfrak d(\eta_c)).
\end{equation}
Each linear coordinate on a unit hemisphere has uniformly bounded $H^1$ norm. Therefore
\[
 \left(\sum_j\norm{U_j}_{H^1(H_j)}^2\right)^{1/2}
 \le C(n_c+\mathfrak d(\eta_c)).
\]
Combine this with the \emph{absolute} norm comparison \eqref{eq:extensioncontrol}; it involves the physical $H^1$ norm of the exterior itself, not the norm of an inverse on the fixed support. We obtain
\[
 \norm{\eta_c}_\E\le C_0(n_c+\mathfrak d(\eta_c)+\norm{\eta_c}_{H^1(E_B)}).
\]
Now choose the radii, filling tolerance and relative near-null threshold as specified after \eqref{eq:translationapprox}, with $\eta\le1$. This gives
\begin{equation}\label{eq:abseta}
 \norm{\eta_c}_\E\le C_1\norm c
 \quad\text{if }\norm{K_ac}\le\lambda_0\norm c,
\end{equation}
where $C_1=3C_0$ is absolute. At the same time the two errors in \eqref{eq:translationapprox} can be made as small as any prescribed multiple of $\norm c$. Only the tolerances, radii and $\lambda_0$ may depend on $W$. This argument retains the exterior term rather than dropping it in the derivation of the translation approximation. Without its positivity, a field could have large energy on the complement of the hemispheres even if its moment vector and translation errors were small. That positivity is the strict Dirichlet stability of the exterior.

\subsubsection{Force pairing and Fourier filtering}
Define the reduced source matrix $B_a$ by $c^TB_a\zeta=(G_a\zeta)(\eta_c)$. Exponential decay of the three source functions, \eqref{eq:striptest} and \eqref{eq:Gnormalization} give
\begin{equation}\label{eq:Gbound}
\norm{G_a\zeta}_{\E^*}\le C\norm\zeta_{\ell^2}
\end{equation}
with an absolute constant. This is the norm of the very same map $G_{a,\xi}$ appearing in Proposition~\ref{prop:geometry}; the frozen geometry is held fixed at its original parameter $\xi$ while the separate lattice argument $\zeta$ is varied. Indeed for each strip at integer radius $b$ the coefficient vector is bounded in square sum by $C(1+b)^d e^{-cb}\norm\zeta$, since all $s_{k,j}$ are bounded. The sum of squared localized test norms is bounded by $C(1+b)\norm v_\E^2$ by \eqref{eq:striptest}, and fixed-core tests have a uniform bound. Cauchy--Schwarz on the lattice and summation of the exponentially weighted strips prove the claim, uniformly even when $R$ is increased. In the local frames put
\[
D_j=\tfrac12\mathcal D(\alpha_j)\diag
\left(\lambda_j^2/a^2,\lambda_j/a,\lambda_j/a\right).
\]
The matrices and their inverses are uniformly bounded, and $\sup_j\norm{D_{j+1}-D_j}=o(1)$ by the preceding geometry. The factor $1/2$ accounts for the two hemispheres per full period. Here are the details of the comparison, writing out the overlap integral rather than treating the half-period force matrix as diagonal.

For the comparison use the reduced field $u=\eta_c$ itself. Put $b_i=\mathsf M^{-1}c_i$. The adaptive radius in \eqref{eq:translationapprox} has been chosen from an interval entirely beyond $R+2$; all of the source is inside the retained cells. Divide the source integral into the disjoint half-period cells $P_i^B$. On a cell write $N_i=N_{\alpha_i}\circ\Phi_i$ in the common reference coordinates. By \eqref{eq:bd} and the approximation of $U_i$ on the full hemisphere,
\begin{equation}\label{eq:localtranslation}
 \left(\sum_i\norm{u-b_i\cdot N_i}_{L^2(P_i^{R+1},\dd A_i)}^2\right)^{1/2}
 \le C_R\mathfrak d(u).
\end{equation}
Indeed on the fixed-radius compact model patch $N_i^*g_{\Sph}$ is a smooth positive metric, uniformly comparable to the normalized immersion metric (the compact angle interval and absence of umbilics are used here). The extensions equal $u$ on those patches. This use of a fixed-radius comparison does not pay any constant growing with the adaptive radius $B$.

Restrict each summand in \eqref{eq:Gexact} to the actual underlying cell indexed by $i$. Only a fixed number of $j$ neighboring $i$ meet this cell. The model measures of $i$ and $j$ on the overlap have bounded ratios for the fixed source radius, uniformly in $a,\xi$. Thus replacing $u$ by $b_i\cdot N_i$ costs at most $C_R\mathfrak d(u)\norm\zeta$: apply Cauchy--Schwarz in the integrals on each cell with \eqref{eq:localtranslation}, then on the lattice with finite overlap. We have the explicit comparison integral
\begin{equation}\label{eq:forceblocks}
 (G_a\zeta)(u)=
 \sum_{i,j,k}s_{k,j}\zeta_{k,j}
 b_i^T\int_{P_i^B}\psi_j\chi_R
 (w_k\circ\Phi_j)N_i\,\dd A_j
 +\mathrm{Err},
 \qquad |\mathrm{Err}|\le C_R\mathfrak d(u)\norm\zeta.
\end{equation}
The integration is over the portion of the common domain on which $\psi_j\chi_R$ is supported; in particular this is not an integral of unrelated normal traces. No integration by parts across an interface is required in this scalar pairing.

Group the disjoint cells $i=2q,2q+1$ into their reference full periods. In each integral freeze the spatial coefficients to those of cell $2q$, with its model smoothly extended over that full period; the source profiles use the original absolute phase, not a relabeling by half-period translation. The cutoffs $\psi_j,\chi_R$ are unchanged. On the fixed-radius support of $\chi_R$ the model maps through the angle family, their normals, measures, and corresponding source factors in the common reference coordinates differ by $o_R(1)$ between these boundedly many adjacent indices. This is a fixed-radius consequence of the same differentiated chart and adjacent-parameter comparisons used in \eqref{eq:formcomparison}, and of the smooth model family through the height saddles. For a period crossing the cyclic seam use the corresponding periodic lift. The error for the spatial coefficients is consequently $o_R(1)\norm c\norm\zeta$ after summation; the finite number of terms per period and Cauchy--Schwarz justify this estimate without a factor equal to the tower length.

The error in freezing the discrete factors $b_i,\zeta_j$ to $b_{2q},\zeta_{2q}$ is bounded on each period by $C_R$ times
\[
 \sum_{i,j\ \mathrm{meeting\ period}}
 \bigl(|b_i-b_{2q}||\zeta_j|+|b_{2q}||\zeta_j-\zeta_{2q}|\bigr).
\]
Telescoping over the fixed number of neighbors and then applying Cauchy--Schwarz yields
$C_R(\norm{\Delta c}\norm\zeta+\norm c\norm{\Delta\zeta})$.
After freezing, the disjoint cells cover the full period, and $\sum_j\psi_j=1$. The cutoffs on the wings agree in the common coordinates. Replacing the radial cutoff by one in the resulting full-period model integral costs at most $Ce^{-cR}|b_{2q}||\zeta_{2q}|$, using bounded translation fields, the exponential source tails and the uniformly bounded scale factors. The exact force identities \eqref{eq:axialforce} and \eqref{eq:transforce} now give $2b_{2q}^T D_{2q}\zeta_{2q}$. Replacing this by the sum of the two neighboring single-cell principal pairings incurs the same adjacent-difference and spatial-coefficient errors already estimated. Combining all terms gives
\begin{multline}\label{eq:forcecomparison}
 \left|(G_a\zeta)(\eta_c)-\sum_i b_i^TD_i\zeta_i\right|
 \le C_R\bigl(\mathfrak d(\eta_c)\norm\zeta
 +\norm{\Delta c}\norm\zeta+\norm c\norm{\Delta\zeta}\bigr)\\
 +\bigl(Ce^{-cR}+o_R(1)\bigr)\norm c\norm\zeta .
\end{multline}
In particular the only tail term here has an absolute coefficient, independent of the exterior, and $C_R$ multiplies errors that can be made arbitrarily small on the near-null set after $R$ has been fixed. This is the comparison with the original source map, not a newly defined force. Neither a globally patched approximate translation nor a second radial cutoff is needed. The force map continues to use complete-period flux blocks; the single-hemisphere off-diagonal pairings need not vanish.

Let $(Tc)_j=D_j^{-1}\mathsf M c_j$. Since $\mathsf M$ is symmetric, the principal term in \eqref{eq:forcecomparison} with $\zeta=Tc$ is exactly $\norm c^2$. The model force bounds imply $\norm{Tc}\le C_T\norm c$ with absolute $C_T$, and
\[
 \norm{\Delta(Tc)}\le C_T\norm{\Delta c}+\omega(a)\norm c
\]
by the identity for differences of inverse matrices and adjacent-scale and angle convergence, where $\omega(a)\to0$ uniformly on the parameter ball. Choose $R$ large enough that the absolute tail contribution in \eqref{eq:forcecomparison} at $Tc$ is less than $\norm c^2/16$. For this fixed $R,W,\eps$ choose the near-null tolerance for $\mathfrak d(\eta_c)$ and $\norm{\Delta c}$ sufficiently small, using \eqref{eq:translationapprox} and \eqref{eq:slow}, and then take $a$ small. The other terms in \eqref{eq:forcecomparison} together can be made at most $3\norm c^2/16$. Thus
\[
 (G_aTc)(\eta_c)\ge\tfrac34\norm c^2.
\]

The reflection on the lattice sends $j$ to $-j-1$ and acts on components by $\diag(-1,1,1)$; the axial scalar and the transverse two-dimensional block of $D_j$ do not mix.

This component action follows from the reflection of the chosen global normal established in Section~\ref{sec:exterior}. In particular $\ell_{-j-1}$ of an invariant scalar field is $D_{\mathcal R}\ell_j$, and the three source parameters have the same transformation law. The parity of the axial and transverse profiles is also immediate from the formulas in Section~\ref{sec:reference}. Thus no extra sign is introduced by the normal bundle of $W$ after the resolution. The complete-period force matrix, $\mathsf M$, and the reflected local scales and frames respect this action, so $T$ preserves the equivariant subspace. The projection $P_\eps$ does also and its axial component is mean-zero there. By the Fourier symbol of the cyclic difference,
$\norm{(I-P_\eps)Tc}\le\eps^{-1}\norm{\Delta(Tc)}$. More explicitly, with $C_G$ the absolute constant in \eqref{eq:Gbound}, the cost of filtering in the pairing is bounded by
\[
 C_G C_1\,\eps^{-1}(C_T\kappa_0+\omega(a))\,\norm c^2.
\]
Choose $\kappa_0$ and then $a$ so that this coefficient is at most $1/4$. The preceding unfiltered estimate uses $R$ above an absolute threshold and the two small tolerances for $\mathfrak d(\eta_c)/\norm c$ and $\norm{\Delta c}/\norm c$ in \eqref{eq:forcecomparison}; all such restrictions can be imposed at once before selecting the near-null threshold. Thus we obtain
\[
(G_aP_\eps Tc)(\eta_c)\ge\tfrac12\norm c^2 .
\]
Since $\norm{P_\eps Tc}\le C\norm c$ this proves
\begin{equation}\label{eq:filtered}
\norm{P_\eps B_a^*c}\ge c_*\norm c
\quad\text{whenever }\norm{K_ac}\le\lambda_0\norm c.
\end{equation}
For instance $c_*=(2C_T)^{-1}$ works. The threshold $\lambda_0$ and smallness of $a$ may depend on $W,\eps,L,R$ and fixed auxiliary radii, but $c_*>0$ does not. This is an estimate on the adjoint acting on all near-null vectors, not only on individual eigenvectors of $K_a$.

The order of choices is important. First choose $R$ large by the absolute exponential tail bound; then fix $W,\eps$. Given these, choose a tolerance for the two translation errors $\mathfrak d(\eta_c)/\norm c$ and $\norm{\Delta c}/\norm c$ smaller than the reciprocals of the finite-radius comparison constants times a fixed small number; the latter tolerance must also be sufficiently small relative to $\eps$. Choose the filling radii $B_1,N_0$ (with $B_1>R+2$) and the relative near-null threshold for \eqref{eq:translationapprox}, \eqref{eq:slow}, and \eqref{eq:abseta} to ensure these tolerances. The positive exterior coefficient can be arbitrarily small but is fixed when these choices are made. All remaining little-oh errors are small by taking $a$ sufficiently small after those choices. The cutoff and geometric comparisons thus do not require a fixed absolute lower bound on the threshold. In particular there is no dependence of $c_*$ or $C_1$ on $R$ once its model tail is smaller than the fixed fraction chosen above.

\begin{lemma}[Uniform reduced inverse]\label{lem:inverse}
For fixed admissible $W,\eps,L,R$ as above, all sufficiently small $a$ admit a continuous right inverse of
\[
Q_a(u,\cdot)+G_a\zeta=f,\qquad \zeta\in\operatorname{ran}P_\eps,
\]
satisfying
\[
\norm\zeta_{\ell^2}\le C_B\norm f_{\E^*},
\qquad\norm u_\E\le C_{W,\eps}\norm f_{\E^*}.
\]
In particular $C_B$ can be chosen independently of $W,\eps,a,L,R$ once the source-cutoff radius $R$ exceeds a fixed model threshold and $R>2L+2$. Constants and smallness thresholds for the first component $u$ may depend on the fixed auxiliary radii.
\end{lemma}
\begin{proof}
For near-null vectors, \eqref{eq:abseta} and \eqref{eq:filtered} give $\norm{\eta_c}_\E\le C_*\norm{P_\eps B_a^*c}$. For the complement, \eqref{eq:eta_bound} gives $\norm{\eta_c}_\E\le (C_W/\lambda_0)\norm{K_ac}$. Thus for some $D$ which may depend on $W,\eps,L,R$ but is chosen once for the whole parameter ball,
\begin{equation}\label{eq:dual}
\norm{\eta_c}_\E\le C_*(D\norm{K_ac}+\norm{P_\eps B_a^*c}),
\end{equation}
with absolute $C_*$. Write $u=u_V+\eta_x$, $u_V\in V_a$. Solve the equation on $V_a$ by projected coercivity once $\zeta$ is chosen. Testing against $\eta_c$ leaves $K_ax+B_a\zeta=r_f$, where $r_f\cdot c=f(\eta_c)$. Set $x=Dy$. The adjoint of the augmented matrix $(y,\zeta)\mapsto DK_ay+B_a\zeta$ is $(DK_ac,P_\eps B_a^*c)$. Equation \eqref{eq:dual} gives injectivity of this adjoint and
$|r_f\cdot c|\le C_*\norm f_{\E^*}(D\norm{K_ac}+\norm{P_\eps B_a^*c})$.
To see the uniform constant directly, define a linear functional on the image of the augmented adjoint by
$(DK_ac,P_\eps B_a^*c)\mapsto r_f\cdot c$.
The image parametrization is injective by \eqref{eq:dual} and $\ell(\eta_c)=c$. Its norm in the product Hilbert norm is at most $\sqrt2 C_*\norm f_{\E^*}$. Extend it by zero on the orthogonal complement of the image and apply Riesz representation. The resulting pair $(y,\zeta)$ has that norm bound, solves the augmented equation, and is the minimum-norm solution. This proves $\norm y+\norm\zeta\le 2C_*\norm f_{\E^*}$, with absolute constant. For clarity the remaining solve is the unique $u_V\in V_a$ such that $Q_a(u_V,v)=f(v)-(G_a\zeta)(v)$ for $v\in V_a$, since $Q_a(\eta_x,V_a)=0$. Hence
\[
\norm{u_V}_\E\le (c_W')^{-1}(\norm f_{\E^*}+C_G\norm\zeta),\qquad
\norm{\eta_x}_\E\le C_WD\norm y .
\]
This proves the stated estimates, while the two test spaces span the whole energy space. In particular no inverse of the possibly singular $K_a$ alone is used. For fixed $a$, use the common abstract surface with the parametrizations of Section~\ref{sec:charts} and the fixed cut-support charts to identify all energy spaces. The parameter maps in the preceding construction are smooth for fixed $a$ (the moved-domain solutions follow from the Dirichlet implicit function theorem); the norms are equivalent on this fixed compact parameter ball. The moments, forms, and source maps vary continuously in operator norm there. The explicit local moment lift defines the continuous projections $\mathcal P_\xi=I-\mathcal L_a\ell$ onto the kernels of the varying moment maps, all in the common fixed-$a$ energy space. Near a base parameter $\xi_0$, the restrictions of $\mathcal P_\xi$ to $V_{a,\xi_0}$ give isomorphisms onto $V_{a,\xi}$: $\mathcal P_{\xi_0}\mathcal P_\xi|_{V_{a,\xi_0}}$ is within operator norm less than one of the identity, and $\mathcal P_{\xi_0}|_{V_{a,\xi}}$ is injective by the same small projection difference. Transport to the base kernel with these isomorphisms; the coercive inverses there vary continuously by the operator inverse identity. This also proves continuity of the reduced fields and matrices. Restriction to reflection-invariant test fields commutes with these projections. Choose $D$ once for this ball using the uniform estimate \eqref{eq:dual}. For the augmented matrix $A_a=(DK_a,B_a|_{\operatorname{ran}P_\eps})$, the minimum-norm right inverse is $A_a^*(A_aA_a^*)^{-1}$ (in the fixed Euclidean products), continuous on the set where $A_a$ is onto. The projected solve is then continuous as well. This gives a continuous right inverse on the whole parameter ball with uniform stated bounds. Only continuity is needed for Brouwer's theorem, not uniform bounds on its parameter derivatives.
\end{proof}

For the quantitative closure, the constant for $\zeta$ can be read directly from the proof: choose $C_* \ge C_1/c_*$ absolute, and increase $D$ so that $C_*D\lambda_0\ge C_W$ in the complementary case. Then the adjoint estimate \eqref{eq:dual} holds with the same absolute $C_*$ on both sets of moment vectors. Thus one may take $C_B=2C_*$ independently of $W,\eps,L,R$, subject only to the absolute lower threshold for the source radius. The weight $D$ and the bound for $u$ need not be absolute. In particular, even if the near-null threshold tends to zero when auxiliary choices are varied, the constant multiplying the \emph{geometric} weak error in the estimate for the balancing parameter does not deteriorate. The source term in the linear equation is $G_{a,\xi}\zeta$ with the geometry unchanged; Proposition~\ref{prop:geometry} estimates $\mathcal H(M_{a,\xi})-G_{a,\xi}\xi$ in the same energy dual norm. This is precisely why the weighted adjoint inequality suffices for the later fixed-point equation.\\

\paragraph{\bf{Why a weighted inverse is needed.}}
It is not enough to cite separate invertibility of $K_a$ for each $m$. In particular a slowly varying axial coefficient on the straight model has residual tending to zero. The weights on $K_ac$ in \eqref{eq:dual} can grow when the low-frequency cutoff is small, but the parameter component of the inverse does not. This is the shortcut in the reduced analytic argument: use a coercive projected space and a weighted finite-dimensional adjoint inequality rather than estimate all small eigenvalues individually.

\subsection{Nonlinear closure and topology}\label{sec:close}

\subsubsection{The strong right inverse and continuity on the parameter ball}
Use nested immersion charts of physical size comparable to $a$ on the whole initial surface, and corresponding half-charts at $\Gamma$. The outer charts contain the closures of the inner charts, with uniformly positive rescaled margin. We use $B_a(p)$ to denote an inner chart, not an ambient Euclidean ball with all its possibly different branches. Sections and their densities may be transported by the common abstract surface of Section~\ref{sec:charts}. Define the Banach norms
\begin{align*}
\norm u_\X&=\norm u_\E+\sup_p\norm{u}_{C_a^{2,\alpha}(B_a(p))},\\
\norm f_{\Y^\infty}&=\sup_p a^2\norm f_{C_a^{0,\alpha}(B_a(p))},\\
\norm f_\Y&=\norm f_{\E^*}+\norm f_{\Y^\infty}.
\end{align*}
The space $\X$ has zero trace on $\Gamma$. For the nonlinear argument it is advantageous to use the equivalent, at each fixed $a$, weighted norms
\begin{align}
s_a(u)&=\sup_p\norm{u}_{C_a^{2,\alpha}(B_a(p))},
&d_a(f)&=\norm f_{\Y^\infty},\notag\\
\norm u_{\X_\nu}&=\norm u_\E+a^\nu s_a(u),
&\norm f_{\Y_\nu}&=\norm f_{\E^*}+a^\nu d_a(f).
\label{eq:weightednonlinearnorms}
\end{align}
We will fix $0<\nu<1/2$. Weighting only the strong part keeps the graph's energy at its natural order $a^{3/2}$; in particular this is a different norm for the contraction, not a change in the energy dual in Proposition~\ref{prop:geometry} or Lemma~\ref{lem:inverse}. For the last two norms, a smooth functional is represented by its scalar density in physical area; the same convention applies to $C^{0,\alpha}$ densities. The norms are intrinsic to the chosen parameterized surface, including its boundary charts. We choose charts with uniform rescaled coefficient bounds, as furnished by Section~\ref{sec:tails}. More specifically, use the fixed compact model templates on bounded cores, the enlarged unit-strip templates on wings (including the cutoff), and rescaled discs and boundary half-discs in the fixed smooth physical exterior charts transported by the solved supporting immersions. Shrink the common normalized chart radii to provide inner, outer and further enlarged templates with fixed positive margins; at a seam take the overlapping larger template from the relevant collar construction. The two-dimensional metrics and their inverse matrices in all these charts have uniform bounds, as do the differentiated transition maps on their overlaps: they follow from the bounded derivatives and inverses of the normalized chart maps, using the local inverses on the abstract surface. In particular these are charts on the parameter surface, and do not assume normal injectivity of its image. A point centered inner chart contains a relative intrinsic ball of radius $c a$, since any path from its center to its artificial edge must have length at least $c a$ by metric comparability; at a true boundary use half-charts, with no exit through the boundary. This also supplies a uniform Lebesgue number on the outer templates in normalized coordinates. The $C^{k,\alpha}$ norm on an outer template is bounded by the supremum of the corresponding inner norms with a uniform constant: use inner charts and their bounded transitions for pairs of close points in its H\"older seminorm, and use the supremum bound for pairs separated by a fixed positive normalized distance. This justifies the use of nested local estimates without a constant proportional to the number of cells. For each fixed $a$ a finite subatlas on the compact common abstract surface suffices. Reflection acts on these spaces by pullback. First we verify that the weak reduced inverse actually has the stronger mapping property and the continuity needed for the nonlinear problem.

\begin{lemma}[Strong lifting of the reduced inverse]\label{lem:strong}
Take Proposition~\ref{prop:geometry} and Lemma~\ref{lem:inverse} as the quantitative inputs, including their stated uniformity and the coefficient comparisons of Section~\ref{sec:tails}. The minimum-norm reduced right inverse there, followed by the projected solve, maps $\Y$ to $\X\times\operatorname{ran}P_\eps$. For each fixed $\nu>0$ its graph component satisfies
\begin{equation}\label{eq:stronginverse}
\norm u_\X\le C_{W,\eps,L,R,\nu}\left(a^{-\nu}\norm f_{\E^*}+\norm f_{\Y^\infty}\right).
\end{equation}
In addition, the graph energy is bounded separately by Lemma~\ref{lem:inverse}: $\norm u_\E\le C_{W,\eps,L,R}\norm f_{\E^*}$. In the norms \eqref{eq:weightednonlinearnorms} these two estimates imply
\begin{equation}\label{eq:strongweighted}
\norm u_{\X_\nu}\le C_I\norm f_{\Y_\nu},
\end{equation}
where $C_I$ is independent of $a,\xi$ for the fixed construction parameters and $\nu$. Its balancing component still satisfies $\norm\zeta\le C_B\norm f_{\E^*}$ with the same absolute $C_B$; no H\"older loss occurs in that bound. At each fixed $a$ the right inverse is continuous in the parameters and the forcing in the strong spaces after the common-domain identifications. Uniform estimates of parameter derivatives are not needed.
\end{lemma}
\begin{proof}
For clarity distinguish physical density from the functional: $\mathcal G_\xi(\zeta)$ denotes the physical area density of $G_{a,\xi}\zeta$. By \eqref{eq:Gexact}--\eqref{eq:Gnormalization} on each fixed core it is the product of $\lambda_j^{-2}$ with smooth bounded rescaled densities, cutoffs and bounded geometric Jacobian ratios, summed over boundedly many cells. Hence
\[
 \sup_p a^2\norm{\mathcal G_\xi(\zeta)}_{C_a^{0,\alpha}(B_a(p))}\le C_R\norm\zeta_{\ell^2}.
\]
Its support stays in a fixed rescaled radius, so there is no contribution near $\Gamma$. The rescaled Hessian operator $a^2 L_{a,\xi}$ in the nested charts is uniformly elliptic with uniformly bounded $C^{0,\alpha}$ coefficients, including the zero-order term $a^2(H^2-|A|^2)$ and the first-order metric coefficient. This follows from the uniform rescaled differentiated bounds, not from smallness of the unscaled curvature. The boundary charts have uniformly bounded rescaled geometry too; use the fixed smooth boundary, small normal-graph slope of the exterior and its differentiated estimates.

The local $L^2$ bound used by the interior and Dirichlet boundary elliptic estimates is as follows. On charts at bounded radial height, their enlargements lie in finitely overlapping fixed-radius cells. The spherical mass on the core, gradient energy, and \eqref{eq:striptest} give
\[
 a^{-1}\norm u_{L^2(B_a^+(p))}\le C_B'\norm u_\E
\]
for these charts, with $B_a^+$ denoting an outer chart and $B$ a fixed large comparison radius (the local constant $C'_B$ here is not the absolute balancing constant). To treat the rest choose $B>\max(R_0+3,2L+3,r_0+3)$ once, fixed. The exterior cut at $r=B$ admits the small physical collar identification with $W^c$ at the original $s$, as in the proof of \eqref{eq:extform}. Beyond $B$ the actual graph on that support has uniformly bounded metric ratios and reciprocal ratios, by the scaled jet and tail estimates. Thus the pullback of a function on $E_B$ has $H^1(W^c)$ norm at most $C_W\norm u_{H^1(E_B)}\le C_W\norm u_\E$; the Jacobians are bounded in both directions. The fixed-domain Sobolev inequality in two dimensions gives $\norm u_{L^p(E_B)}\le C_{W,p}\norm u_\E$ for every finite $p\ge2$. For an outer chart contained there, whose physical area is $O(a^2)$, H\"older's inequality gives
\[
 a^{-1}\norm u_{L^2(B_a^+(p))}\le C_{W,p} a^{-2/p}\norm u_\E.
\]
Charts intersecting the artificial seam $r=B$ are covered instead by the enlarged fixed-radius core estimate. The two chart families thus cover the whole surface including the boundary, and choosing $2/p<\nu$ proves the claimed $a^{-\nu}$ local loss. In particular one need not extend $H^1$ across a vanishing collar by any scale-dependent extension estimate.

Apply the interior or zero-trace boundary Schauder estimate on the nested rescaled charts to the weak solution from Lemma~\ref{lem:inverse}. In these estimates the normalized $L^2$ norm on the outer chart controls the lower solution norm (by the local elliptic $L^2$ estimates and Schauder interpolation). The density on the right is $a^2(f-\mathcal G_\xi(\zeta))$ in these charts. Consequently
\[
 \norm u_{C_a^{2,\alpha}(B_a(p))}\le C\left(a^{-1}\norm u_{L^2(B_a^+(p))}
 +\norm f_{\Y^\infty}+C_R\norm\zeta\right).
\]
The uniform inner-to-outer norm comparison above controls the forcing on the outer charts. The coefficients include the actual zero-order term of the Hessian; its sign need not be favorable for these local estimates. For zero-trace weak solutions these estimates apply up to the boundary by local Dirichlet regularity and approximation; smooth data can also be approximated in weaker H\"older norms with bounded original H\"older norm. The resulting estimates pass to the limit. Taking the supremum and adding the energy estimate proves \eqref{eq:stronginverse}. More precisely $s_a(u)\le C(a^{-\nu}\norm f_{\E^*}+d_a(f))$ by the separate bound on the energy and the absolute bound for $\zeta$. Multiply this last estimate by $a^\nu$ before adding the energy bound to obtain \eqref{eq:strongweighted}. The loss is used only in estimating the local H\"older norm. Here and below constants for the graph component are allowed to depend on the fixed auxiliary choices. The estimate for $\zeta$ is taken directly from the weak inverse, not by using this strong estimate.

There is a separate fixed-$a$ continuity issue. The common abstract domain of \eqref{eq:actualjoin} fixes the boundary and all moment labels. For fixed $a$ use one finite smooth atlas on it and a fixed smooth positive density to identify the forcing densities. Conversion from physical area to this density is multiplication by a positive smooth Jacobian. The parameter-dependent local norms are uniformly equivalent, on this compact fixed-$a$ parameter ball, to the fixed Banach norms (these equivalence constants may depend on $a$). The family of smooth immersions and the frozen model densities is continuous in all fixed finite differentiated norms at fixed $a$, by the exterior Dirichlet implicit function theorem and the chart formulas. Thus $L_\xi$ varies continuously in operator norm $C^{2,\alpha}\to C^{0,\alpha}$ in the fixed atlas, and $G_{a,\xi}$ varies continuously as a map from the fixed finite-dimensional source space to $C^{0,\alpha}$ densities. Here $L_\xi$ is also represented using the common density. No composition continuity of an arbitrary H\"older function with moving coordinate changes is required: the unknown is always a function on the common domain.

Suppose $(\xi_i,f_i)\to(\xi,f)$ in these fixed-$a$ strong spaces, and let $(u_i,\zeta_i)$, $(u,\zeta)$ be the weak right-inverse outputs. The continuity in Lemma~\ref{lem:inverse} gives convergence in $H^1\times\ell^2$ in the common domain. In the strong density equation on that domain,
\[
 L_{\xi_i}(u_i-u)=f_i-f-G_{a,\xi_i}\zeta_i+G_{a,\xi}\zeta
 +(L_\xi-L_{\xi_i})u,
\]
the right side tends to zero in $C^{0,\alpha}$, since $u\in C^{2,\alpha}$ by the estimate just proved. The difference has zero trace on the same boundary. The fixed-$a$ local Schauder estimates with uniform coefficients on a neighborhood of $\xi$ now show $u_i\to u$ in $C^{2,\alpha}$. This establishes the strong continuity, which does not follow from weak continuity alone.
\end{proof}

\subsubsection{The nonlinear area gradient in the two norms}
Fix $a,\xi$ provisionally and let $F_\xi,N_\xi$ be the immersion and chosen unit normal of $M_{a,\xi}$. Write $F_{\xi,u}=F_\xi+uN_\xi$. The area functional $\mathcal F_\xi(u)$ is that of this graph, with zero trace on $\Gamma$. Even though the initial surface is not minimal, the following exact decomposition holds as functionals on zero-trace tests:
\begin{equation}\label{eq:nonlinearexact}
 D\mathcal F_\xi(u)=\mathcal H(M_{a,\xi})+L_{a,\xi}u+
 \mathcal Q_{a,\xi}(u).
\end{equation}
Here $L_{a,\xi}$ denotes the operator represented by $Q_{a,\xi}$, with physical density $-\Delta+H^2-|A|^2$. Both the initial residual and $G_{a,\xi}\zeta$ are functionals against scalar height variations, with densities relative to the \emph{initial} surface area. In particular, we do not linearize the scalar mean curvature with a moving choice of test normal or area measure.

We derive separate weak and strong estimates before combining them. On the initial surface, let $S$ be its shape operator with the sign convention of \eqref{eq:areadensity}. Relative to initial area the area integrand in an orthonormal tangent frame is
\[
\mathcal B(\Xi,p)=\det(I-\Xi)\sqrt{1+|(I-\Xi)^{-1}p|^2},
\qquad \Xi=uS,\quad p=\nabla u .
\]
For small $|\Xi|+|p|$, $I-\Xi$ is positive definite, and the formula follows by computing the tangent map $dF_{\xi,u}=(I-uS)dF_\xi+du\,N_\xi$. Taylor expansion at $(\Xi,p)=(0,0)$ gives
\[
\mathcal B(uS,\nabla u)=1-Hu+
\tfrac12\bigl(|\nabla u|^2+(H^2-|A|^2)u^2\bigr)
+O((|A||u|+|\nabla u|)^3).
\]
In particular $D^2\mathcal F_\xi(0)$ is exactly the form $Q_{a,\xi}$, including the $H^2$ term: no replacement by the Jacobi operator of a minimal reference surface has been made.

Write $k(w)=|A||w|+|\nabla w|$ and $m(w)=\norm{k(w)}_\infty$. The positive curvature-potential bound \eqref{eq:formbound}, and the uniform normalized curvature and metric bounds, imply
\[
\norm{k(w)}_2\le C_W\norm w_\E,
\qquad m(w)\le C a^{-1}s_a(w).
\]
For $z$ with $m(z)$ below a fixed absolute constant $c_0$, the derivatives of $\mathcal B$ through order three are uniformly bounded on the relevant compact matrix and vector set. The map $w\mapsto(wS,\nabla w)$ is linear. Consequently for smooth directions, pointwise differentiation and integration give
\begin{equation}\label{eq:thirdvariation}
\begin{aligned}
|D^3\mathcal F_\xi(z)[w_1,w_2,w_3]|
&\le C\int k(w_1)k(w_2)k(w_3)\dd A\\
&\le C_W m(w_1)\norm{w_2}_\E\norm{w_3}_\E .
\end{aligned}
\end{equation}
The supremum factor may occupy any slot. By density this trilinear pairing extends in the two energy slots when the remaining slot has bounded first jet; we make no claim that area is three times Fr\'echet differentiable on the whole energy space. The same integral formulas apply when the graph and the strong direction are $C^{2,\alpha}$, by boundedness of their jets. In particular, Taylor's integral formula, with the third direction a zero-trace test, gives
\[
\mathcal Q(u)(\phi)=
\int_0^1(1-t)D^3\mathcal F_\xi(tu)[u,u,\phi]\dd t .
\]
For the difference let $z_t=v+t(u-v)$ and use
\[
(\mathcal Q(u)-\mathcal Q(v))(\phi)
=\int_0^1\int_0^1D^3\mathcal F_\xi(qz_t)[z_t,u-v,\phi]\dd q\dd t .
\]
The small-first-jet condition holds along the whole segments if it holds for both endpoints. Applying \eqref{eq:thirdvariation} gives the sharper weak bounds
\begin{align}
\norm{\mathcal Q(u)}_{\E^*}
 &\le C_W a^{-1}s_a(u)\norm u_\E,\notag\\
\norm{\mathcal Q(u)-\mathcal Q(v)}_{\E^*}
 &\le C_W a^{-1}(s_a(u)+s_a(v))\norm{u-v}_\E .
\label{eq:weakquadratic}
\end{align}
There is just one strong factor; in particular no multiplication by the number of half-periods or by a global unweighted surface area is needed.

For the strong density estimate use one of the enlarged normalized coordinate charts. If $\Phi$ is the chart map from its normalized coordinate domain into $M_{a,\xi}$, let $\widehat g=a^{-2}\Phi^*g$, let $\widehat S=a\Phi^*S$ as a tangent endomorphism, and put $w=(u\circ\Phi)/a$. The normalized area functional has integrand $\mathcal B(w\widehat S,\nabla_{\widehat g}w)$ relative to $\dd\widehat A$. Write its Euler--Lagrange density as
\[
\widehat{\mathcal A}(w)
=\partial_w\mathcal B(w\widehat S,\nabla_{\widehat g}w)
-\operatorname{div}_{\widehat g}
       \big(\partial_{\nabla_{\widehat g}w}\mathcal B(w\widehat S,
                        \nabla_{\widehat g}w)\big).
\]
Here the first derivative differentiates the explicit graph-height dependence, keeping its gradient fixed. The chain rule in the divergence expresses this density as a smooth function of $(x,w,Dw,D^2w)$, affine in $D^2w$, with coefficients built from $\widehat g,\widehat S$ and their first derivatives. These coefficient functions have bounded normalized $C^{0,\alpha}$ norms, uniformly in the initial geometry by the differentiated chart estimates. Matrix inversion and the square root in the integrand are smooth on the small-jet neighborhood. On a fixed small ball in normalized $C^{2,\alpha}$, the integral Taylor formula for this density, together with the $C^{0,\alpha}$ product inequality, bounds its nonlinear Taylor remainder by $C\norm w_{C^{2,\alpha}}^2$ and the difference of two such remainders by
$C(\norm w_{C^{2,\alpha}}+\norm{\widetilde w}_{C^{2,\alpha}})
\norm{w-\widetilde w}_{C^{2,\alpha}}$. For precision, this follows by differentiating the smooth coefficient functions in the jet variables twice; their derivatives up to one additional order are bounded on the small-jet set, and the coefficients as functions of $x$ have the uniform H\"older bounds just specified. Integral Taylor remainders are products of two graph jets with these bounded coefficients; the difference is estimated by the product rule and the mean-value formula. Thus the constants in these Banach-norm estimates are uniform on the chosen small ball.

For the physical density relative to the initial area, normalization gives the factor $a^{-1}$: physical area is $a^2\dd\widehat A$, while differentiation of $w$ in a physical test direction $\phi$ gives $\phi/a$. It follows that
\begin{align}
d_a(\mathcal Q(u))&\le C a^{-1}s_a(u)^2,\notag\\
d_a(\mathcal Q(u)-\mathcal Q(v))
&\le C a^{-1}(s_a(u)+s_a(v))s_a(u-v).
\label{eq:strongquadratic}
\end{align}
These estimates apply for $a^{-1}s_a(u),a^{-1}s_a(v)$ below a fixed sufficiently small constant (which can depend on fixed normalized chart constants). Boundary half-charts give the same formulas; the tests have zero trace so there is no boundary term from the integration by parts. Notice that \eqref{eq:weakquadratic}--\eqref{eq:strongquadratic} are stronger than using the unweighted sum norm in both factors.

Combining them in \eqref{eq:weightednonlinearnorms}, for sufficiently small strong graph size we get
\begin{align}
\norm{\mathcal Q(u)}_{\Y_\nu}
 &\le C_Q a^{-1-\nu}\norm u_{\X_\nu}^{2},\notag\\
\norm{\mathcal Q(u)-\mathcal Q(v)}_{\Y_\nu}
 &\le C_Q a^{-1-\nu}
 (\norm u_{\X_\nu}+\norm v_{\X_\nu})\norm{u-v}_{\X_\nu}.
\label{eq:quadratic}
\end{align}
The constants for these nonlinear estimates can depend on the fixed exterior. No uniformity as bridge width tends to zero is needed.

For each fixed $a$, pull all graphs and densities to the common domain and fixed positive density of Lemma~\ref{lem:strong}. The coefficients in the density formula vary continuously in the initial geometry in fixed H\"older norms, and composition with the graph jets is continuous there. In particular $(\xi,u)\mapsto\mathcal Q_{a,\xi}(u)$ is continuous in the strong density norm at fixed $a$, and also in the weak dual (at this fixed $a$ the energy norm is equivalent to the usual $H^1$ norm). The initial residual $E_{a,\xi}$ is continuous in these same norms, since both $D\mathcal F_\xi(0)$ and the density of $G_{a,\xi}\xi$ are continuous in that identification. No parameter derivatives uniform as $a\to0$ are asserted.

\subsubsection{Nonlinear and finite-dimensional fixed points}

\begin{proposition}[Closure of the augmented equation]\label{prop:closure}
Assume the geometric comparison of Proposition~\ref{prop:geometry} and the right inverse of Lemma~\ref{lem:inverse}, with the uniform differentiated chart bounds and the positive potential estimate \eqref{eq:formbound} proved above. Choose the fixed construction parameters in the order specified below, and fix $0<\nu<1/2$. For all sufficiently small $a=\ell/(2\pi m)$ there are an admissible $\xi_*$ and a smooth reflection-even zero-trace normal height $u_*$ on $M_{a,\xi_*}$ such that $F_{\xi_*,u_*}$ is a regular minimal immersion with boundary $\Gamma$. They satisfy
\[
\norm{\xi_*}_{\ell^2}<\tfrac12 M a^{3/2},\qquad
\norm{u_*}_\E\le K a^{3/2},\qquad
s_a(u_*)\le K a^{3/2-\nu}.
\]
The constant $K$ can depend on the fixed choices but not on $m$ or the admissible initial parameters. This implication uses no hypothesis of invertibility of the unaugmented Hessian and no parameter derivative estimates for the right inverse. Embeddedness is a separate geometric conclusion below.
\end{proposition}
\begin{proof}
Let $\mathcal I_\xi=(\mathcal I^u_\xi,\mathcal I^\zeta_\xi)$ be the bounded linear right inverse of Lemmas~\ref{lem:inverse} and \ref{lem:strong}, at the fixed initial surface $M_{a,\xi}$. Work first with reflection-even zero-trace fields. The area functional and initial residual are equivariant, the source map has the specified equivariance, and the right inverse preserves it. Thus the following maps preserve these closed subspaces.

From Proposition~\ref{prop:geometry}, on the entire admissible parameter ball,
\[
\norm{E_{a,\xi}}_{\E^*}\le C_E a^{3/2},\qquad
d_a(E_{a,\xi})\le C_E a^{3/2-\nu},
\qquad \norm{E_{a,\xi}}_{\Y_\nu}\le 2C_E a^{3/2}.
\]
Here $C_E$ is finite after the exterior and auxiliary choices are fixed. In particular we need only this coarse weak bound in the contraction; its much sharper constant from \eqref{eq:geoerror} will be reserved for the balancing parameter. For each $\xi$ set
\[
T_\xi(u)=\mathcal I^u_\xi(-E_{a,\xi}-\mathcal Q_{a,\xi}(u)).
\]
By \eqref{eq:strongweighted}, $\norm{T_\xi(0)}_{\X_\nu}\le 2C_I C_E a^{3/2}$. Choose $K>\max(1,4C_I C_E)$, fixed after all the construction and auxiliary choices. On the closed ball
\[
\mathcal U_{a,\xi}=\{u:\norm u_{\X_\nu}\le r_a\},\qquad
r_a=K a^{3/2},
\]
one has $a^{-1}s_a(u)\le K a^{1/2-\nu}=o(1)$, so the smallness conditions for the nonlinear estimates hold for the entire ball. The underlying strong spaces with zero trace are complete at fixed $a$, and the weighted norms, although dependent on $a,\xi$, are equivalent to their usual Banach norms at each fixed pair. From \eqref{eq:strongweighted} and \eqref{eq:quadratic},
\begin{equation}\label{eq:contractionconstant}
\begin{aligned}
\norm{T_\xi(u)-T_\xi(v)}_{\X_\nu}
&\le C_I C_Q a^{-1-\nu}
 (\norm u_{\X_\nu}+\norm v_{\X_\nu})\norm{u-v}_{\X_\nu}\\
&\le 2 C_I C_Q K a^{1/2-\nu}\norm{u-v}_{\X_\nu}.
\end{aligned}
\end{equation}
Take $a$ sufficiently small to make the coefficient at most $1/2$. With the bound at zero this proves that $T_\xi$ is a contraction of $\mathcal U_{a,\xi}$ into itself, uniformly in $\xi$. Its fixed point $u(\xi)$ therefore satisfies both the strong and the energy estimates in the proposition. Define
\[
\zeta(\xi)=\mathcal I^\zeta_\xi(-E_{a,\xi}-\mathcal Q_{a,\xi}(u(\xi))).
\]
The full right-inverse identity, evaluated at this same fixed point, gives
\begin{equation}\label{eq:augmentednonlinear}
 L_{a,\xi}u(\xi)+G_{a,\xi}\zeta(\xi)
 =-E_{a,\xi}-\mathcal Q_{a,\xi}(u(\xi)).
\end{equation}
Here $G_{a,\xi}$ is still evaluated at the initial geometry $\xi$, with $\zeta(\xi)$ only its source argument. By the separate weak bound,
\begin{equation}\label{eq:nonlinearweaksmall}
 \norm{\mathcal Q_{a,\xi}(u(\xi))}_{\E^*}
 \le C_W K^2 a^{2-\nu}=o(a^{3/2}).
\end{equation}
Thus only one power loss $a^{-\nu}$ occurs in the smallness exponent $1/2-\nu$, both for contraction and for comparison of the nonlinear weak residual with the size of the geometric parameter. The use of the weighted sum is not necessary if $0<\nu<1/4$, but avoids a second, unnecessary loss.

For continuity at fixed $a$, start the Picard iteration at zero in the common-domain strong space. Each iterate is continuous by Lemma~\ref{lem:strong} and the density continuity proved above. Although the balls $\mathcal U_{a,\xi}$ are measured in moving norms, the contraction is uniform: the tail from the $k$th iterate to the fixed point has moving norm at most $2^{-k}r_a$. At this fixed $a$ the norms are uniformly equivalent on the compact parameter ball to one common Banach norm, so the Picard convergence is uniform in that common norm. Consequently $u(\xi)$, and then $\zeta(\xi)$, are continuous; neither uniqueness of a solution of the full unaugmented problem nor a derivative of the inverse with respect to $\xi$ is needed.\\

\paragraph{\bf{Quantifiers and the size of the balancing parameter.}}
Take $M>0$ first, below the absolute bounds needed for the positive scale and the collar-map Jacobians. The balancing constant $C_B$ in Lemma~\ref{lem:inverse} is absolute once $R$ exceeds a fixed model threshold. Choose $L$ so large that $C_B C L^{-1/2}<M/16$. Next choose $R>2L+2$ beyond that model threshold, with $C_B C e^{-cR}<M/16$. Choose the local discrepancy $\delta$ so that $C_B CC_R\delta<M/16$; in Proposition~\ref{prop:bridge} choose the finite differentiability order large enough for all the preceding local estimates and then choose the two fixed bridge widths giving this discrepancy. With this $W$ fixed, take $\eps\in(0,1)$ small enough that
$C_B C_{W,R}(\sqrt\eps+\eps)<1/4$. The auxiliary radii and near-null thresholds in Lemma~\ref{lem:inverse} are then selected for this fixed $W,\eps,L,R$; they require only a subsequent decrease of $a$. In particular these auxiliary choices do not change the geometric force cutoff or its absolute balancing constant. Finally decrease $a=\ell/(2\pi m)$ along the integer sequence so that all smallness, contraction, and uniform remainder conditions hold. There is no choice of bridge width depending on $m$.

Apply exclusively the \emph{weak} bound for the parameter component to \eqref{eq:augmentednonlinear}. Uniformly for $\norm\xi\le Ma^{3/2}$ in $\operatorname{ran}P_\eps$, it gives
\begin{align*}
 \norm{\zeta(\xi)}&\le C_B\left(\norm{E_{a,\xi}}_{\E^*}+\norm{\mathcal Q_{a,\xi}(u(\xi))}_{\E^*}\right)\\
 &\le \left(\frac{3M}{16}+\frac{M}{4}
 +C_B\omega_{W,M,\eps,L,R}(a)
 +C_B C_W K^2 a^{1/2-\nu}\right)a^{3/2}.
\end{align*}
After fixing the exterior and all auxiliary choices, further decrease $a$ so that the geometric remainder and \eqref{eq:nonlinearweaksmall} satisfy
\[
 C_B\omega_{W,M,\eps,L,R}(a)\le M/64,
 \qquad C_B C_W K^2 a^{1/2-\nu}\le M/64.
\]
The right side of the parameter estimate is then at most $(15M/32)a^{3/2}<Ma^{3/2}/2$; the same $a$ is used for the uniform contraction. These are genuine additional smallness conditions only on $a$, after all fixed choices have been made. Thus the continuous map $\xi\mapsto\zeta(\xi)$ takes the closed admissible Euclidean ball in the fixed filtered reflection-equivariant subspace strictly into itself. Brouwer's theorem supplies $\xi_* = \zeta(\xi_*)$. The remaining area gradient equals $G_{a,\xi_*}(\xi_* -\zeta(\xi_*))=0$ on even fields, by the definition $\mathcal H(M_{a,\xi})=G_{a,\xi}\xi+E_{a,\xi}$ and \eqref{eq:augmentednonlinear}. In particular the sign is fixed; the geometry in the two occurrences of the linear source is the same. Brouwer is applied separately for each integer $m$ to its finite-dimensional filtered subspace; its dimension need not be bounded as $m$ increases. No uniform continuity modulus across different values of $m$ is required.

To infer the full equation, not only its even-test restriction, write $\mathfrak r$ for the involution of the common parameter domain. At an even graph $u$ the graph area functional satisfies $\mathcal F(u\circ\mathfrak r)=\mathcal F(u)$ and its first variation has $D\mathcal F(u)[v\circ\mathfrak r]=D\mathcal F(u)[v]$. This follows because the reference normal is transported, not negated, by the ambient reflection. For an arbitrary zero-trace test, the functional therefore has the same value at $v$ and its even part $(v+v\circ\mathfrak r)/2$. Its vanishing on even tests implies vanishing on every test. For clarity about equivalence to the geometric equation, the small first-jet estimate makes $I-uS$ invertible, so the graph map is an immersion. Its oriented normal $N_u$ has positive scalar product with $N_\xi$ (in an orthonormal reference tangent frame it is proportional to $N_\xi-(I-uS)^{-1}\nabla u$). The physical density of $D\mathcal F_\xi(u)$ with respect to the initial area is therefore the signed normal area gradient of the graph multiplied by
\[
 (N_\xi\cdot N_u)\frac{\dd A_{F_{\xi,u}}}{\dd A_{M_{a,\xi}}},
\]
a positive smooth factor. This is obtained by taking the normal component of the displacement $\phi N_\xi$ in the first variation; the tangential contribution vanishes for zero-trace tests. Thus vanishing for all tests gives the ordinary minimal equation in the interior. By continuity it holds up to the boundary. The zero trace fixes every boundary point, not just its image as a set. The graph Euler--Lagrange equation is a smooth quasilinear uniformly elliptic scalar Dirichlet problem in the small first-jet neighborhood (the principal matrix is the gradient Hessian of the area integrand, positive definite there); for each fixed $a$ its coefficients and the reference boundary charts are smooth. Interior and boundary elliptic bootstrapping with zero smooth trace upgrade the $C^{2,\alpha}$ graph to a smooth one. The graph remains an immersion up to that boundary by the same tangent-map inequality. This proves the proposition.
\end{proof}
Embeddedness is proved next.

\subsubsection{Embeddedness and Euler characteristic}
We prove a stronger statement than local immersion or pointwise curvature control: the initial surface, including its fixed boundary, has injective normal coordinates of radius $c_Wa$, uniformly on the parameter ball for sufficiently small $a$. The argument uses the embedding of the straight Scherk model, the ray separation and the fixed exterior.

First, the perturbation of the intersection curve has position $O_W(a)$ and is $C^1$-small by \eqref{eq:g}. The exact exterior supporting immersions have globally $O_W(a)$ position error: as in the proof of \eqref{eq:collar}, use the linear $H^{3/2}$ norm and the nonlinear $C^0$ estimate. Their derivatives are $C^0$-small relative to the original immersion, and the additional thin collar reparametrization has position error $o(a)$. Scaled derivatives on all regions are bounded, and the rescaled core charts converge in $C^2$ to the frozen Scherk embedding. We include the reference correction in these statements; its height is $O_L(a^2)$ and its first scaled displacement derivatives are $O_L(a)$.

Suppose uniform tubular normal injectivity fails. Then along a sequence $a\to0$ and admissible parameters there are distinct normal-coordinate pairs $(p,v),(q,w)$ with $|v|+|w|=o(a)$ and
\[
F(p)+vN_F(p)=F(q)+wN_F(q).
\]
In particular $|F(p)-F(q)|=o(a)$. If $p=q$, equality forces $v=w$, so distinct pairs necessarily have distinct base points. The comparison uses the physical arclength and transverse coordinates on the original collars, not the angular relabeling on the common parameter domain. In these coordinates the distance to $\mathcal C$ is comparable to the collar height, up to $O_W(a)$ near the waist (use the tubular projection, ray separation and the support position estimate). The same contradiction below with $v=w=0$ proves injectivity of $F$ itself. Consider three possibilities:
\begin{enumerate}
\item If either point lies at bounded rescaled distance from $\mathcal C$, both do. Use the fixed embedded curve's tubular projection to its arclength parameter: the model points at bounded rescaled radial distance project within $O_W(a)$ of their respective longitudinal parameters. Thus those parameters differ by $O_W(a)$ modulo $\ell$. After normalizing and choosing one axial lift, both points lie in a bounded collection of adjacent reference patches. A subsequence converges to two points of a single straight $S_{\alpha_*}$, since adjacent normalized scales, angles and frames agree up to $o(1)$. By its embedding, coincident Euclidean limits are the same model point, not just points related by a nonzero period translation. The two points therefore lie in one local graph neighborhood of uniform rescaled radius. Uniform $C^2$ convergence on that neighborhood gives an injective local normal map for sufficiently small rescaled heights, a contradiction.
\item Suppose the rescaled distance tends to infinity but physical distance to $\mathcal C$ tends to zero. Under the fixed tubular projection to $\mathcal C$, the longitudinal drift in each original conormal collar is $O(y_i^2)$; the perturbations add $O_W(a)$. For a chord $o(a)$ the two longitudinal projections differ by $o(a)$, so their collar parameters differ by $O(y_1^2+y_2^2)+O_W(a)$. Compare the four separated ray directions in the resulting common transverse plane. Distinct rays have separation at least $c(y_1+y_2)$ for nonnegative distances $y_i$, up to $O((y_1+y_2)^2)$ from the smooth curvature and varying frame. The supporting perturbations change positions by $O_W(a)$, and the Scherk graph heights are $O(a e^{-cr})$. Since $(y_1+y_2)/a\to\infty$, points with chord $o(a)$ must lie on the same labeled wing. The fixed collar is embedded and its perturbed supporting piece is a single graph over a moved collar, with uniformly small $C^1$ error. Its graph charts are locally bi-Lipschitz in physical coordinates. The wing of the initial surface is itself a single normal graph over that support there (or equals it beyond the cutoff). Thus the two support points of a chord $o(a)$ have parameter distance $o(a)$, since the normal heights here are $o(a)$. Their rescaled local charts have uniformly bounded $C^2$ geometry, converge locally to planes, and give injective normal coordinates for small rescaled heights. This again contradicts the assumed equality.
\item On the complement of any fixed small neighborhood of $\mathcal C$, the limiting projected support is a compact smooth embedding with boundary; distinct nonlocal branches have positive separation. The perturbed exterior is $C^1$-close there, with uniformly bounded $a$-rescaled second derivatives, and equals the supporting graph for small $a$. A chord $o(a)$ implies that the two points lie in the same fixed local chart with parameter distance $o(a)$ by the uniform graph and inverse-metric bounds. Local normal injectivity at scale $a$ follows as in the preceding case. At $\Gamma$ these are boundary half-charts, which extend locally as uniformly controlled graphs across their smooth edges; their injective local normal maps restrict to the closed surface with boundary. No second boundary branch is possible.
\end{enumerate}
We used the elementary local normal-map fact that on a $C^2$-bounded rescaled graph, after shrinking the graph disk by a uniform amount, the derivative of $(x,h)\mapsto F(x)+hN_F(x)$ stays close to one invertible matrix for $|h|$ sufficiently small. The mean-value inequality on the graph-coordinate disk (or its boundary extension) gives injectivity. In the sequential argument all chart neighborhoods and height bounds can be chosen uniformly on the indicated compact model or exterior families. It follows that failure for arbitrarily small ratios to $a$ is impossible, which proves the claimed lower tubular bound. A purely pointwise estimate of curvature would not have excluded different branches approaching one another.

The final graph has $a^{-1}\norm u_{C^0}+\norm{\nabla u}_{C^0}=O(a^{1/2-\nu})$. It is consequently contained in these injective normal coordinates, has invertible tangent derivative and is embedded up to $\Gamma$. Its boundary is exactly the same smooth Jordan curve, and it has no boundary or interior branch point. Since every component of $W^c$ meets one of the cut circles, attaching the connected Scherk region makes the final surface connected. Cutting $W$ along two interior circles does not change $\chi=-1$. The Gauss-map identification in Section~\ref{sec:model} identifies the complete-period quotient with the sphere minus four punctures. Its radial truncation is a sphere with four disjoint disks removed. The $m$-period quotient is the connected $m$-fold cover, since successive hemispheres meet across nonempty arcs; each of its four end circles is the connected $m$-fold axial covering of the corresponding end circle. Thus the truncated replacement has exactly four boundary circles and Euler characteristic $-2m$. The common-domain construction leaves these four attaching circles and the topology of the exterior fixed; gluing along the four circles adds no Euler characteristic. Hence $\chi(\Sigma_m)=-1-2m$.

Finally, the resolution is orientable. By Section~\ref{sec:exterior} the limits of the Scherk normal on the four rays are $+\mathbf e_y$ and $-\mathbf e_y$ on the outer and inner disk rays, and $+\mathbf e_x$ and $-\mathbf e_x$ on the upper and lower catenoid rays. This is exactly the band-compatible orientation of $W^c$ found in the proof of Proposition~\ref{prop:bridge}, so the orientations match across the four attaching circles as well as over both bands. This check concerns the topology of the attachments and persists under the bridge smoothing and the graphical deformations. The surfaces are therefore orientable, and their single boundary yields $g=m+1$. They are distinct because their Euler characteristics are. This completes the proof of Theorem~\ref{thm:target}.\\

\paragraph{\bf{Convergence to the immersed support.}}
The special case also has the varifold convergence in \cite[Theorem 3.1]{Kapouleas11}. Indeed, in the retained cores and the logarithmic wing strips the area per complete period is at most $C a^2(1+L_a)$ by the normalized metric estimates. There are $m=O(a^{-1})$ periods, so their total area is $O(a(1+|\log a|))=o(1)$. Their images lie in a shrinking neighborhood of the double curve, since the transverse coordinates, the moved boundary offsets and the support displacement there are $O_W(a(1+|\log a|))$. Outside these pieces the initial surface is exactly the moved minimal cut support, with the collar of physical width $O(a(1+|\log a|))$ omitted, and the moved support converges in $C^1$ in the fixed abstract coordinates by the moved-domain estimates. The omitted portion of the fixed support has area $o(1)$. Integrating bounded continuous test functions of the position and tangent plane gives the varifold limit of the initial surfaces as the immersed support, with its immersion multiplicity. Finally the graph correction has $|A||u|+|\nabla u|=o(1)$ uniformly, so its area ratio tends uniformly to one and its tangent plane and position differ uniformly by $o(1)$ from those of the initial immersion. This follows directly from the tangent-map formula used in Proposition~\ref{prop:closure}; the initial areas are uniformly bounded. Thus the final minimal surfaces have the same varifold limit. The embeddedness and regularity statements used for the fixed-boundary application are stronger than that convergence.

\newpage

\subsection*{AI declaration}
The key idea was developed by the author who also wrote the introduction and the sections on the Gulliver-Hildebrandt and Luo-Wan examples, but with the numerics and the figures provided by Claude Science. The  new example was constructed in a dialogue between the author and ChatGPT and then cross verified with Claude Science.  The figures were  created by Claude, except for those in the  main section which are due to ChatGPT. The bibtex was first compiled by hand. The references were either already in the author's data base that he has accumulated over many years or taken from Google Scholar, then verified or corrected by hand and finally checked by Claude Science. All crucial references have been consulted. \\
The author assumes responsibility for the results.  

\bibliographystyle{plain}
\bibliography{plateau_references.bib}

\end{document}